\documentclass{article}

\usepackage[margin=1in]{geometry} 
\usepackage{amsmath,amsthm,amssymb,enumitem, bbm, amsthm}
\usepackage{graphics}
\usepackage[dvipsnames]{xcolor}
\usepackage{tikz}
\usepackage[style=alphabetic]{biblatex}
\usepackage{ stmaryrd }
\usepackage{xcolor}
\usepackage{placeins}
\usepackage{graphicx}
\usepackage{epstopdf}
\usepackage{float}
\usepackage{caption}
\usepackage{subcaption}
\usepackage{geometry}
\usepackage{parskip}

\newcommand{\R}{\mathbb{R}}  
\newcommand{\Z}{\mathbb{Z}}
\newcommand{\N}{\mathbb{N}}

\newcommand{\prob}{\mathbb{P}}
\newcommand{\Lag}{\mathcal{L}}

\newcommand{\deq}{\stackrel{d}{=}}

\newcommand{\RSK}{\mathrm{RSK}}
\newcommand{\DtM}{\mathrm{DtM}}

\newcommand{\sh}{\textrm{sh}}

\newcommand{\GT}{\mathrm{GT}}
\newcommand{\Geom}{\mathrm{Geom}}
\newcommand{\dom}{\mathcal{D}}

\newcommand{\bx}{\mathbf{x}}
\newcommand{\by}{\mathbf{y}}
\newcommand{\bz}{\mathbf{z}}
\newcommand{\bp}{\mathbf{p}}
\newcommand{\bq}{\mathbf{q}}

\newcommand{\bu}{\mathbf{u}}

\newcommand{\II}[1]{\llbracket #1 \rrbracket}

\newcommand{\inside}{\mathrm{in}}
\newcommand{\out}{\mathrm{out}}
\newcommand{\bent}{\mathrm{cor}}
\newcommand{\diag}{\mathrm{diag}}
\newcommand{\hor}{\mathrm{hor}}

\usepackage{amsthm}

\newtheoremstyle{noindentplain}
{3pt}
{3pt}
{\itshape}
{0pt}
{\bfseries}
{.}
{ }
{}

\newtheoremstyle{noindentdefinition}
{3pt}
{3pt}
{\normalfont}
{0pt}
{\bfseries}
{.}
{ }
{}

\theoremstyle{noindentplain}
\newtheorem{thm}{Theorem}[section]

\newtheorem{conj}[thm]{Conjecture} 

\newtheorem{lemma}[thm]{Lemma}

\theoremstyle{noindentdefinition}
\newtheorem{defn}[thm]{Definition}
\newtheorem{remark}[thm]{Remark}

\numberwithin{equation}{section}

\newcommand*{\defeq}{\mathrel{\vcenter{\baselineskip0.5ex \lineskiplimit0pt
			\hbox{\scriptsize.}\hbox{\scriptsize.}}}=}

\begin{document}
	
	\begin{center}
		{\Large From the Persymmetric to the Half-Space Airy Sheet}\\[0.5em]
		Fardin Syed
	\end{center}

	\begin{abstract}
		In this work, we show that the half-space Airy sheet at the critical boundary parameter is a measurable function of an extended full-space Airy sheet. Furthermore, we construct a measurable bijection between a coupled pair of half-space Airy line ensembles and an {\it extended half-space Airy sheet} at criticality. This coupling allows us to prove convergence of half-space geometric and exponential last passage percolation (LPP) through their full-space counterparts. Our construction avoids directly analysing exact formulas for the half-space KPZ fixed point or its prelimiting models. Instead, we first prove that a version of this bijection holds for geometric and exponential LPP. Then, using geodesic watermelon estimates, we transfer this coupling to the limit. 
	\end{abstract}
	
	\tableofcontents
	
	\section{Introduction}
	
	The KPZ (Kardar--Parisi--Zhang) universality class is a large family of random growth models and two-dimensional random metric and polymer models whose fluctuations are expected to exhibit the same universal behaviour. All models in this class are expected to converge under KPZ $1:2:3$ scaling to the {\it directed landscape} or one of its marginals. This object was constructed in 2018 in the seminal work \cite{dauvergne2022directed} as the scaling limit of \textit{Brownian last passage percolation} (LPP). Since then, convergence to the directed landscape has been established for geometric, exponential and Poissonian LPP in \cite{dauvergnelongincsubseq}, for the KPZ equation in \cite{wu2023kpz} and for functions of ASEP and the stochastic six-vertex model in \cite{AggarwalCorwinHegde2024}. The directed landscape is an extremely rich object, and there has been an explosion of research in recent years on its various properties.
	
	It is natural to ask whether such universal behaviour appears in random geometries with boundary interactions. These are metrics defined on proper subsets of $\R^2$ whose boundary weights are tuned differently from their bulk weights. As the boundary weights become more favourable, these models can undergo a phase transition from bulk behaviour to a regime where optimizing paths spend a positive proportion of their time on the boundary; see \cite{BaikRains2001Symmetrized,BBCS2018HalfQuadrant}. In the critical scaling window, a parameter $\rho\in\R$ describes the strength of the boundary interaction, with $\rho=0$ corresponding to criticality. We use the convention of \cite{dauvergne_halfspace}; the parameter in \cite{Dimitrov2026} is $\varpi=-\rho$.
	
	One particularly simple domain is the right half-space, whose boundary is a vertical line. Such models are known as {\it half-space} models, in contrast to the {\it full-space} models discussed above. There have been many recent results in half-space KPZ, although much less is known than in the full-space setting. Exact formulas for half-space LPP and related models were derived in \cite{BaikRains2001Symmetrized,BaikRains2001Algebraic,BBCS2018HalfQuadrant}. More recently, \textit{the half-space directed landscape} was constructed in \cite{dauvergne_halfspace} as the scaling limit of half-space exponential LPP.
	
	One of the key techniques for studying full-space models is through their connection to Gibbsian line ensembles. These are random collections of interacting curves which may be coupled to random metrics through the Robinson--Schensted--Knuth (RSK) correspondence. The Airy line ensemble is the edge scaling limit of Dyson Brownian motion and a central example of a Gibbsian line ensemble. It has a natural coupling with the Airy sheet, obtained by fixing the starting and ending times of the directed landscape; this connection was key to the construction in \cite{dauvergne2022directed}. Convergence of the corresponding line ensembles is also a key input in proofs of convergence to the directed landscape. A useful tool for identifying these line-ensemble limits is the work \cite{AggarwalHuang2023}, which characterizes the Airy line ensemble, up to an independent affine shift, through the Brownian Gibbs property and a suitable parabolic shape condition on its top curve.
	
	The half-space Airy line ensemble was recently constructed in \cite{Dimitrov2026}, although its connection to the half-space directed landscape is not established by these constructions. The construction of the half-space directed landscape did not use the line-ensemble approach, but instead used convergence to the half-space KPZ fixed point, established through exact formulas in \cite{Zhang2024HalfSpace}.
	
	In this work, we provide an alternative construction of the half-space Airy sheet at the critical boundary parameter $\rho = 0$. Our construction uses convergence of full-space models and estimates on geodesic watermelons, without directly analysing exact formulas for half-space models. As a byproduct, we obtain a coupling of the critical half-space Airy sheet with a pair of half-space Airy line ensembles at criticality. Furthermore, we show that these objects are measurable functions of an extended full-space Airy sheet.
	
	\subsection{Main Result}
	
	Before stating our main result, we give a few definitions. First, set 
	\begin{align*}
		\R^k_{\leq}&=\{(x_1,\ldots,x_k)\in\R^k:x_1\leq\cdots\leq x_k\},\\
		\mathfrak{X}&=\bigsqcup_{k\geq0}\R^k_{\leq}\times\R^k_{\leq},\\
		\mathfrak{X}_{+}&=\bigsqcup_{k\geq0}[0,\infty)^k_{\leq}\times[0,\infty)^k_{\leq},\\
		\mathfrak{X}_{-}&=\bigsqcup_{k\geq0}(-\infty,0]^k_{\leq}\times(-\infty,0]^k_{\leq}.
	\end{align*}
	We imbue each space with the disjoint-union topology of the $k$ sectors. For $x \in \R$, let $x^k=  (x, \ldots, x) \in \R^k$, and for functions $f \in \mathcal{C} (\mathfrak{X}, \R)$ and $g \in \mathcal{C} (\mathfrak{X}_{+} , \R)$, we set $f(x^0, x^0)  = 0 = g(y^0, y^0)$ for all such sheets and all $x \in \R$, $y \in \R_{\geq 0}$. We will refer to continuous functions defined on $\mathfrak{X}$ as {\it extended sheets} and those on $\mathfrak{X}_{+}$ as {\it extended half-space} sheets.
	
	We next define the space of pairs of half-space line ensembles with common midpoints by
	\begin{align*}
		\mathbb{H}^{2}
		&\defeq\bigl\{(f,g)\in\mathcal{C}(\N\times[0,\infty),\R)^2:
		f_n(0)=g_n(0)\text{ for every }n\in\N\bigr\}.
	\end{align*}

	The following $\RSK$ map allows us to map each (half-space) extended sheet onto a pair of such line ensembles. 
	
	\begin{defn}\label{defn:RSK_cts}
		For a half-space sheet $f \in \mathcal{C}(\mathfrak{X}_{+}, \R)$, define the \emph{Sch\"utzenberger RSK} map $\RSK^{\sh}(f)=(\tilde{A}^{f},A^{f})\in\mathbb{H}^2$ by
		\begin{align*}
			A^{f}_n(x)&=f(0^n,x^n)-f(0^{n-1},x^{n-1}),\\
			\tilde{A}^{f}_n(x)&=f(x^n,0^n)-f(x^{n-1},0^{n-1}),
			\qquad x\geq0,\quad n\in\N.
		\end{align*}
		For a full-space sheet $f\in\mathcal{C}(\mathfrak{X},\R)$, define the \emph{classical RSK} map $\RSK(f)=(\tilde{A}^{f,-},A^f)\in\mathbb{H}^2$, where $A^f$ is defined as above and
		\begin{align*}
			\tilde{A}^{f,-}_n(x)&=f(0^n,(-x)^n)-f(0^{n-1},(-x)^{n-1}),
			\qquad x\geq0,\quad n\in\N.
		\end{align*}
		To define the inverse map which takes pairs of line ensembles to extended sheets, we first recall last passage percolation across a continuous line ensemble $\mathcal{J}=(\mathcal{J}_j)_{j\in\N}$. 
	\end{defn}
	
	\begin{defn} \label{defn:LPP_semidiscrete}
		For $a\leq b$ and $m\geq n$, an up-right path $\pi$ from $(a,m)$ to $(b,n)$ is specified by its ordered jump times
		\begin{align*}
			a=t_m\leq t_{m-1}\leq\cdots\leq t_{n-1}=b,
		\end{align*}
		where the path $\pi$ follows line $j$ between $t_j$ and $t_{j-1}$. We define the weight of such a path $\pi$ by the increments of $\mathcal{J}$ along the path,
		\begin{align*}
			\|\pi\|_{\mathcal{J}}&=\sum_{j=n}^m\bigl(\mathcal{J}_j(t_{j-1})-\mathcal{J}_j(t_j)\bigr).
		\end{align*}
		For ordered endpoint tuples $\mathbf{p}=((a_i,m_i))_{i=1}^k$ and $\mathbf{q}=((b_i,n_i))_{i=1}^k$, with $a_i\leq b_i$, $m_i\geq n_i$, let $Q[\mathbf{p}\to\mathbf{q}]$ be the set of $k$-tuples of upright paths $(\pi_1,\ldots,\pi_k)$ such that $\pi_i$ joins $(a_i,m_i)$ to $(b_i,n_i)$ and the paths $\pi_i$ are disjoint in their interiors:
		\begin{align*}
			\pi_i(t)&<\pi_{i+1}(t),
			\qquad t\in(a_i,b_i)\cap(a_{i+1},b_{i+1}),\quad 1\leq i<k.
		\end{align*}
		If $Q[\mathbf{p}\to\mathbf{q}] \neq \emptyset$, we say that $(\mathbf{p}, \mathbf{q})$ is an admissible endpoint pair. Notice that disjointness is only imposed on the interiors of the time intervals, allowing for common endpoint configurations to be admissible. The multipath last passage value is
		\begin{align*}
			\mathcal{J}[\mathbf{p}\to\mathbf{q}]
			&=\sup_{\boldsymbol{\pi}\in Q[\mathbf{p}\to\mathbf{q}]}
			\sum_{i=1}^k\|\pi_i\|_{\mathcal J},
		\end{align*}
		with the convention $\sup\varnothing=-\infty$.
	\end{defn}
	
	We are now ready to define the $\DtM$ (down-the-middle) map which will play the role of the inverse to $\RSK^{\sh}$ in the main theorem.
	
	\begin{defn} \label{defn:DtM_cts}
		For $(\tilde{A},A)\in\mathbb{H}^2$, define $\DtM(\tilde{A},A):\mathfrak{X}_{+}\to\R\cup\{\infty\}$ pointwise by
		\begin{align*}
			\DtM(\tilde{A},A)(\mathbf{x},\mathbf{y})
			=\sup_{I\in\N^k_{<}}\biggl\{
			\sum_{i\in I}A_i(0)
			&+\tilde{A}[(0,I)\to(\mathbf{x},1)]
			+A[(0,I)\to(\mathbf{y},1)]\biggr\},
		\end{align*}
		where $\N^k_{<}=\{(i_1,\ldots,i_k):1\leq i_1<\cdots<i_k\}$, $(0,I)=((0,i_1),\ldots,(0,i_k))$, and $(\mathbf{x},1)=((x_1,1),\ldots,(x_k,1))$.
	\end{defn}
	
	The following \textit{persymmetric sheet} will play a fundamental role in the main theorem. 
	
	\begin{defn} \label{defn:persymm_sheet}
		Let $\mathcal{L}$ denote the multipath extension of the directed landscape from \cite{dauvergne2021disjoint}, and let $\mathcal{S}$ be the extended full-space Airy sheet over the time interval $[0,\frac12]$,
		\begin{align*}
			\mathcal{S}(\mathbf{x},\mathbf{y})
			&=\mathcal{L}(\mathbf{x},0;\mathbf{y},\tfrac12).
		\end{align*}
		We define the \emph{extended persymmetric Airy sheet} $\mathcal{S}^{ps}$ by composing an extended Airy sheet with its time reflection, 
		\begin{align*}
			\mathcal{S}^{ps}(\mathbf{x},\mathbf{y})
			&=\sup_{\mathbf{z}\in\R^k_{\leq}}
			\bigl\{\mathcal{S}(\mathbf{x},\mathbf{z})+\mathcal{S}(\mathbf{y},\mathbf{z})\bigr\}.
		\end{align*}
	\end{defn}

	\begin{thm}\label{thm:criticality}
		Let $\mathcal{S}^{ps}$ be an extended persymmetric Airy sheet, and let $(\tilde{A},A)=\RSK(\mathcal{S}^{ps})$. The following statements hold almost surely. 
		\begin{enumerate}[label=(\roman*)]
			\item {\it Inversion.} For every $k\geq1$ and $(\mathbf{x},\mathbf{y})\in[0,\infty)^k_{\leq}\times[0,\infty)^k_{\leq}$,
			\begin{align*}
				\mathcal{S}^{ps}(\mathbf{x},\mathbf{y})
				&=\DtM(A,A)(\mathbf{x},\mathbf{y}),\\
				\mathcal{S}^{ps}(r_k\mathbf{x},r_k\mathbf{y})
				&=\DtM(\tilde{A},\tilde{A})(\mathbf{x},\mathbf{y}), \qquad r_k(x_1,\ldots,x_k)=(-x_k,\ldots,-x_1).
			\end{align*}
			\item {\it Half-space Airy line ensemble marginals.} Let $\mathcal{A}^{hs, \rho}$ denote the {\it half-space Airy line ensemble} from \cite{Dimitrov2026}, with their parameter $\varpi=-\rho$. Both $A$ and $\tilde{A}$ are distributed as parabolic half-space Airy line ensembles at $\rho = 0$, 
			\begin{align*}
				\{ \tilde{A}_n(x) \}_{n \in \N , \, x \geq 0}  \stackrel{d}{=} \{ A_n(x) \}_{n \in \N , \, x \geq 0}  \stackrel{d}{=} \{ \mathcal{A}^{hs,0}_n(x) - x^2 \}_{n \in \N , \, x \geq 0}.
			\end{align*}
			\item {\it Half-space Airy sheet coupling.} Let $S=\DtM(\tilde{A},A)\in\mathcal{C}(\mathfrak{X}_{+},\R)$. Then $\RSK^{\sh}(S)=(\tilde{A},A)$. Furthermore, if $\Lag^{\rho}$ is the {\it half-space directed landscape} at parameter $\rho$ from \cite{dauvergne_halfspace}, then 
			\begin{align*} 
				S|_{[0,\infty)\times[0,\infty)} & \stackrel{d}{= } \Lag^{0} (\cdot , 0 ; \cdot , 1). 
			\end{align*}
		\end{enumerate}
	\end{thm}
	
	We call $S$ from Theorem \ref{thm:criticality}(iii) an \emph{extended half-space Airy sheet at criticality}. The theorem gives an explicit map from an extended full-space Airy sheet to an extended half-space Airy sheet at the critical boundary parameter through the persymmetric Airy sheet and the pair of half-space Airy line ensembles. As constructing the half-space landscape from its sheet is straightforward, Theorem \ref{thm:criticality} provides an alternative construction of the half-space landscape for the one boundary parameter.

	\begin{remark}
		As a consequence of Theorem~\ref{thm:criticality}, certain geometric properties of the half-space object may be understood through its full-space counterpart. For example, both $\mathcal{S}^{hs,0}(0,0)$ and $\mathcal{A}^{hs,0}_1(0)$ have the standard GOE Tracy--Widom distribution. This result was previously derived in \cite[Theorem 4.2(iii) and Corollary 2.2]{BaikRains2001Symmetrized} and also in \cite[Theorem 1.3(2)]{BBCS2018HalfQuadrant} through exact formulas appearing in the prelimiting geometric and exponential models.
		Indeed, under the coupling of Theorem \ref{thm:criticality},
		\[
			A_1(0)=S(0,0)=\mathcal{S}^{ps}(0,0)
			=2\sup_{z\in\R}\mathcal{L}(0,0;z,\tfrac12).
		\]
		By scale invariance of the directed landscape, the right-hand side has the same law as
		$2^{2/3}\sup_{u\in\R}\{\mathcal{A}_2(u)-u^2\}$, where $\mathcal{A}_2$ is the stationary Airy$_2$ process. By Johansson's identity \cite{Johansson_2003}, this rescaled maximum has the standard GOE Tracy--Widom distribution.
	\end{remark}
	
	The coupling of the two half-space Airy line ensembles in Theorem \ref{thm:criticality} is given implicitly through the persymmetric Airy sheet. However, we expect that these two line ensembles determine each other.
	
	\begin{conj} \label{conj:airy_coupling}
		Let $\mathcal{S}^{ps}$ be an extended persymmetric Airy sheet and let $(\tilde{A}, A)=\RSK(\mathcal{S}^{ps})$. Let $\mathcal H=\mathcal C(\N\times[0,\infty),\R)$ carry the Borel $\sigma$-algebra of the topology of uniform convergence on compact sets. Then there exists a Borel measurable involution $f:\mathcal H\to\mathcal H$ such that
		\begin{align*}
			\tilde{A} &= f(A) \qquad \text{almost surely}.
		\end{align*}
	\end{conj}	
	
	The map in Conjecture \ref{conj:airy_coupling} should act as a Sch\"utzenberger involution and be definable through infinite parabolic last passage problems across the line ensemble. The normalization needed to define this map is closely related to \cite[Conjecture 14.2]{dauvergne2022directed}. Together with Theorem \ref{thm:criticality}, such a map would give a measurable bijection between the critical half-space Airy line ensemble and the extended half-space Airy sheet at criticality. We also expect that this same bijection should hold for all $\rho \in \R$. 
	
	Theorem \ref{thm:criticality} is proved in Section \ref{sec:geom_LPP} by showing that a prelimiting version holds for symmetric and persymmetric geometric and exponential LPP. As a byproduct, we obtain a new proof of convergence of these models to the critical half-space Airy sheet, without directly analysing exact formulas for half-space models. We reduce the main technical steps in taking the scaling limit to estimates for the geodesic watermelons studied in \cite{basu_interlacing}. We expect that our methods extend to half-space Poissonian LPP, given analogous geodesic watermelon estimates.

	Section \ref{sec:geom_LPP} includes a short extension of part of the theorem to general boundary parameters $\rho$; see Lemma~\ref{lemma:hs_tightness}. Without the coupling to the persymmetric Airy sheet, however, we do not conclude uniqueness of the joint limiting law of $(\tilde{A},A,\mathcal{S}^{\rho})$. We believe that resolving this uniqueness problem is more of a technical challenge and outline how it can be resolved in the following paragraph. 
	
	Since the limiting $\RSK^{\sh}$ and $\DtM$ identities determine $(\tilde{A},A)$ from $\mathcal{S}^{\rho}$ and conversely, it suffices to prove uniqueness of the law of either the pair of line ensembles or the sheet. We expect that the techniques of \cite{dauvergne2021disjoint} should extend to the half-space setting to show that the sheets $\mathcal{S}^{hs, \rho}$ are measurable functions of the half-space directed landscape $\mathcal{L}^{\rho}$ in the following sense. For a continuous path $\pi: [s, t] \to \R$, define the weight of the path $\pi$ under $\Lag^{\rho}$ as 
	\begin{align*}
		|| \pi ||_{\Lag^{\rho}} &=  \inf_{k\geq1,\ s = t_0 < t_1 < \cdots < t_k = t}  \sum_{i= 1}^{k} \Lag^{\rho} \left( |\pi(t_{i - 1})| ,  t_{i - 1} ; |\pi(t_i )  | , t_i       \right)
	\end{align*}
	We say that two paths $\pi: [s, t] \to \R$, $\pi' : [s', t' ] \to \R$ are disjoint if, for all $y \in (s, t) \cap (s' , t')$, we have $\pi(y) \neq \pi'(y)$. If $\pi$ has endpoints $x$ and $y$, we say that $\pi$ is a directed path from $(x, s)$ to $(y, t)$. For endpoint tuples $ \mathbf{p} = (\bx, \mathbf{s}) = ((x_1, s_1), \ldots, (x_k, s_k ))$ and $ \mathbf{q} = (\by, \mathbf{t}) = ((y_1, t_1), \ldots, (y_k, t_k ))$, we say that $(\mathbf{p} ; \mathbf{q})$ is an admissible endpoint pair if there exists a collection of disjoint directed paths $\pi_1, \ldots, \pi_k$ so that for each $i$, $\pi_i$ is a directed path from $p_i = (x_i, s_i)$ to $q_i = (y_i, t_i)$. If we denote the collection of such directed paths as $\mathcal{Q}[\mathbf{p} \to \mathbf{q}]$, we may now define our extended half-space directed landscape as 
	\begin{align*}
		\mathcal{L}^{\rho} (\bx,s;\by,t) &= \sup_{\boldsymbol\pi \in \mathcal Q [(\bx, s) \to (\by, t)]} \sum_{i = 1}^k || \pi_i ||_{\Lag^{\rho}}. 
	\end{align*}
	We then expect that $\mathcal{S}^{hs, \rho}$ corresponds to the following time marginal:
	\begin{align} \label{E:extended_hs_to_landscape}
		\mathcal{S}^{hs, \rho} (\bx, \by) &= \mathcal{L}^{\rho} (\bx, 0 ; \by , 1). 
	\end{align}
	Uniqueness of the law of $\mathcal{S}^{hs, \rho}$ then follows from that of $\mathcal{L}^{\rho}$. At $\rho=0$, the identity is true for tuples of size $1$ by Theorem \ref{thm:criticality}, and the full-space analogue is proven in \cite{dauvergne2021disjoint}. The key technical difficulty in proving \eqref{E:extended_hs_to_landscape} is showing that prelimiting disjoint optimizers in symmetric/persymmetric environments remain disjoint in the limit. We believe that by adapting the methods from \cite{dauvergne2021disjoint} to the half-space setting, it should be possible to show this. We do not follow this approach in this work, however.

	\subsection{Future Work}
	
	In future work, we will extend the ideas here in two directions. 
	
	First, we will adapt these methods to polymer models, where paths are provided with some kinetic energy to sample a range of paths according to a random Gibbs measure. In particular, we will prove a version of Theorem \ref{thm:criticality} for the half-space KPZ equation at criticality and the corresponding half-space KPZ line ensembles. Through this, we will prove convergence of the half-space KPZ equation at criticality to the half-space KPZ fixed point. 
	
	Second, we will extend our results to a general boundary parameter $\rho$ by giving an implicit characterization of the joint coupling of $(\tilde{A}^{\rho}, A^{\rho})$ for all $\rho \in \R$. Through this characterization, we will develop a framework for convergence of half-space models for general boundary parameters $\rho$ which does not rely on analysing exact formulas or stationary structures.

	\subsection{Paper Layout}
	
	In Section \ref{sec:preliminaries}, we discuss all the notation and definitions for discrete lattice models and the discrete versions of $\DtM$ and $\RSK$. Furthermore, we give precise definitions of the directed landscape and Airy line ensemble as scaling limits of integrable lattice LPP.
	
	Section \ref{sec:geodesic_watermelons} contains the main technical estimates regarding geodesic watermelons in symmetric, persymmetric and iid geometric/exponential LPP. More specifically, we show that the rightmost path of any geodesic $k$-watermelon converges to $\infty$ with $k$. This estimate proves tightness of the $\DtM$ map in the later sections and is partly established in \cite{basu_interlacing}, where the authors prove that the width of any such melon converges to $+ \infty$. However, the authors do not rule out the case where the geodesic melons are wide but skewed heavily to one side in such a way that the rightmost path does not blow up sufficiently fast. We resolve this issue with a melon centering argument in Theorem \ref{thm:discrete_melon_width}. 
	
	In Section \ref{sec:extended_sheet_convergence}, we prove convergence of extended geometric/exponential LPP to the extended Airy sheet, all in full space. The version of this convergence for Brownian LPP is proven in \cite{dauvergne2021disjoint} and \cite{Syed_DtM}. Rather than adapt these proofs verbatim, we opt for a slight alteration of the argument in \cite{Syed_DtM} which avoids the need for any technical rigidity estimates. Namely, our proof of convergence relies only on the convergence of the discrete line ensembles to the Airy line ensemble and the geodesic watermelon estimates from Section \ref{sec:geodesic_watermelons}. 
	
	Finally, Section \ref{sec:geom_LPP} contains the proof of the main results. The analogue of Theorem \ref{thm:criticality} for half-space geometric/exponential LPP is given as Lemma \ref{lemma:discrete_criticality}. The process of taking a scaling limit proceeds in a similar fashion to that in Section \ref{sec:extended_sheet_convergence} through estimates on geodesic watermelons in symmetric and persymmetric environments. A partial extension to general boundary parameters $\rho$ is given in Lemma \ref{lemma:hs_tightness}, and the convergence of the prelimiting geometric/exponential models is listed as Theorem \ref{thm:critical_scaling}.

	{\bf Acknowledgments:} I would like to thank Duncan Dauvergne for the project idea and the many helpful discussions throughout this work.
	
	{\bf AI Disclosure:} The main ideas and proof strategies in this paper are due to the author. ChatGPT (Astra) was used to assist with writing and editing, locating references, checking arguments, adapting existing results and discussing proofs of technical steps. ChatGPT provided the initial argument and draft for Appendix A, which is a minor adaptation of the proof of the upper-tail bound
	in \cite[Theorem~3.13]{dauvergne_halfspace} to geometric
	last-passage percolation. In addition, ChatGPT drafted Appendix B using the author's comparison
	argument from Section~\ref{sec:extended_sheet_convergence}. The author takes responsibility for all mathematical claims and references.
	
	\section{Preliminaries} \label{sec:preliminaries}
	
	\subsection{RSK and DtM on Discrete Environments} \label{sec:RSK_Discrete}
	
	In this section, we review the conventions for last passage percolation on discrete environments and define discrete versions of the $\RSK^{\sh}$ and $\DtM$ maps.
	
	\begin{defn}\label{defn:LPP_Partn}
		Let $M: [[1, m]] \times [[1, n]] \to\R$, $x\mapsto M_x$, be a lattice of weights. We use Cartesian coordinates on $M$ and $\Z^2$: the first coordinate increases to the right and the second increases upward. Let $\Z^4_\uparrow=\{u=(p,q)\in\Z^4:p_1\leq q_1,\ p_2\leq q_2\}$. For any $u=(p,q)\in\Z^4_\uparrow$ with $p,q\in [[1, m]] \times [[1, n]]$, we define
		\begin{equation}\label{E:ZMLM}
			L_M(u)=L_M(p,q)=\max_{\pi:p\to q}\sum_{x\in\pi}M_x.
		\end{equation}
		Here, the maximum is over all \textbf{up-right paths} $\pi$ from $p$ to $q$, i.e., lattice paths with step sizes in $\{(1,0),(0,1)\}$. The quantity $L_M$ is called the \textbf{last passage} value in $M$ from $p$ to $q$.
		
		We extend this definition to multi-point last passage values. Let $\bu=(\bp;\bq)$ for vectors $\bp,\bq\in([[1, m]] \times [[1, n]])^k$, and set $u_i=(p_i,q_i)$ for $i=1,\ldots,k$. A \textbf{disjoint $k$-tuple} (or geodesic watermelon) from $\bp$ to $\bq$ is a tuple $\pi=(\pi_1,\ldots,\pi_k)$ of pairwise disjoint up-right paths, where each $\pi_i$ is a path from $p_i$ to $q_i$, and $\pi_i \cap \pi_j = \emptyset$ for $i \neq j$. Define
		\begin{equation}
			L_M(\bu)=\max_{\pi:\bp\to\bq}\sum_{x\in\cup\pi}M_x,
		\end{equation}
		where the maximum is over all disjoint $k$-tuples from $\bp$ to $\bq$, and $\cup\pi\subseteq\Z^2$ is the set of all vertices in one of the constituent paths. We set $L_M(\bp;\bq)=-\infty$ if no such tuple exists. If such a tuple exists, we say the pair $(\mathbf{p}, \mathbf{q})$ is an admissible endpoint pair. 
		
		Certain collections of last passage values for paths that start and end in clusters will be especially relevant to us. Because of this, for $p\in\Z^2$ and $k\in\N$, we define the clusters $p^{k\uparrow},p^{k\downarrow},p^{k\rightarrow},p^{k\leftarrow} , p^{k \searrow} \in(\Z^2)^k$ by
		\begin{align*}
			p^{k\uparrow}&\defeq(p+(0,k-1),\ldots,p+(0,1),p),\\
			p^{k\downarrow}&\defeq(p,p-(0,1),\ldots,p-(0,k-1)),\\
			p^{k\rightarrow}&\defeq(p,p+(1,0),\ldots,p+(k-1,0)),\\
			p^{k\leftarrow}&\defeq(p-(k-1,0),\ldots,p-(1,0),p),  \\
			p^{k \searrow} &\defeq  (p, p + (1, -1), \ldots, p + (k - 1, 1 - k)). 
		\end{align*}
		In addition, for $u=(p;q)\in\Z^4_\uparrow$, we define
		\begin{align*}
			u^k&\defeq(p^{k\rightarrow};q^{k\leftarrow}).
		\end{align*}
		For an admissible endpoint pair $u = (p; q) \in \Z^{4}_{\uparrow}$, we use the convention
		\begin{align*}
			0 &= L_M(u^0) = L_M(p^{0} ; q^{0}). 
		\end{align*}
	\end{defn}
	
	Write $o=(1,1)$. We now define the classical RSK correspondence.
	
	\begin{defn}[The RSK correspondence]\label{D:LPRSK}
		Let $M:[[1, m]] \times [[1, n]] \to\R_{\geq 0}$, and set
		\begin{align*}
			\Gamma_{m,n}&=\{(i,j):1\leq i\leq m,\ 1\leq j\leq n,\ n+1-j\leq i\}, \qquad
			u_i=((1,1);(i,n)).
		\end{align*}
		Define the map $\Psi:\R_{\geq 0}^{\II{1,m}\times\II{1,n}}\to\R^{\Gamma_{m,n}}$ as follows. For $(i,j)\in\Gamma_{m,n}$, put $k=n+1-j$ and set
		\begin{equation}\label{eq:discrete_Psi}
			\Psi(M)(i,j)=\begin{cases}
				L_M(u_i^k)-L_M(u_i^{k-1}),&k=i,\\
				L_M(u_i^k)+L_M(u_{i-1}^{k-1})-L_M(u_{i-1}^k)-L_M(u_i^{k-1}),&k<i,
			\end{cases}
		\end{equation}
		where we use the convention that $L_M(u_i^0)=0$. Define the reflected environment on $[[1, n]] \times [[1, m]]$ by reflection across $x=y$,
		\begin{align*}
			M^F(i,j)&=M(j,i),
		\end{align*}
		and set $P=\Psi(M)$ and $Q=\Psi(M^F)$. We refer to $P,Q$ as \textbf{Young tableaux}. The RSK correspondence is defined to be the map which takes a matrix $M$ to the pair of Young tableaux $P, Q$.
		\begin{align*}
			M \mapsto (P , Q) .
		\end{align*}
		It is known classically that the RSK map is a bijection onto pairs of tableaux of the same shape; see \cite[Sections~5.2--5.3 and Theorem~5.7]{Romik2015} for the classical correspondence on integer weights. The piecewise-linear RSK map and its inverse extend this bijection to nonnegative real weights.
		
		\begin{defn}
			Define the {\bf Gelfand--Tsetlin patterns} $\mu=(\mu_{ij})_{(i,j)\in\Gamma_{m,n}}$ and $\nu=(\nu_{ij})_{(i,j)\in\Gamma_{n,m}}$ corresponding to $P$ and $Q$, respectively, by taking partial sums along each row:
			\begin{align}\label{eq:discrete_GT_patterns}
				\mu_{ij}&=\sum_{r=n+1-j}^i P_{rj}, \qquad
				\nu_{ij}=\sum_{r=m+1-j}^i Q_{rj}.
			\end{align}
			For a Gelfand--Tsetlin pattern $\rho$ on $\Gamma_{m,n}$, define its horizontal increments by
			\begin{align}\label{eq:discrete_GT_increments}
				(\Delta\rho)_{ij}&=\rho_{ij}-\rho_{i-1,j},\qquad \rho_{n-j,j}=0.
			\end{align}
			Then $\Delta\mu=P$ and $\Delta\nu=Q$, so passing between the patterns and their increment tableaux is invertible. We will use patterns and tableaux interchangeably throughout this paper.
		\end{defn}
		
		These nonnegative arrays satisfy the interlacing constraints 
		\begin{align} \label{E:interlacing_GT_Patterns}
			\mu_{i+1,j-1}\leq\mu_{ij}\leq\mu_{i+1,j},
		\end{align}
		and similarly for $\nu$. We often view a pattern $\rho$ on $\Gamma_{a,b}$ as a discrete line ensemble through the following reparametrization:
		\begin{align*}
			\rho_k(r)=\rho_{r,b+1-k} , \qquad k\leq r\leq a,  \quad  1\leq k\leq a\wedge b.
		\end{align*}
		Thus, when viewed as a line ensemble, line $1$ is the top row, and the line index increases downward.
		
		Since $L_M(\cdot;(m, n)^{k\leftarrow})=L_M(\cdot;(m, n)^{k\downarrow})$, the last columns of the Gelfand--Tsetlin patterns agree when read from top to bottom. We call this common sequence the \textbf{shape},
		\begin{align*}
			\sh(\mu)=\sh(\nu)=(\lambda_1,\ldots,\lambda_{m\wedge n}), \qquad
			\lambda_j=\mu_{m,n+1-j}=\nu_{n,m+1-j}.
		\end{align*}
		
	\end{defn}
	
	The RSK isometry states that last passage values across opposite edges of the environment are the same in both the tableaux and the original environment.
	
	\begin{lemma}[\cite{dauvergne2022hidden}]\label{lemma:discrete_RSK_isometry}
		Let $M:[[1,m]]\times[[1,n]]\to\R_{\geq0}$, with tableaux $(P, Q) = \RSK(M)$ as above. For $p=(a,1)$ on the bottom edge, put $\overline p=(a,n+1-(a\wedge n))$ and apply this operation componentwise to tuples. For $k$-tuples of endpoints $\mathbf p = ((p_1, 1) , \ldots, (p_k, 1))$ on the bottom edge and $\mathbf q = ((q_1, n) , \ldots, (q_k, n))$ on the top edge, the following identity holds whenever the endpoint pairs are admissible:
		\begin{align*}
			L_M(\mathbf p;\mathbf q)=L_{P}(\overline{\mathbf p};\mathbf q).
		\end{align*}
		Applying the same identity to $M^F$ gives the isometry for $Q$, with $m$ and $n$ interchanged.
	\end{lemma}
	
	We next define the Schützenberger involution of a tableau and its corresponding pattern.
	
	\begin{defn} \label{defn:Schutzenberger_LPP}
		Fix a tableau $P$ on $\Gamma_{m,n}$ and its pattern $\mu_{ij}=\sum_{r=n+1-j}^i P_{rj}$. For $1\leq i\leq j\wedge n$ and $1\leq j\leq m$, let
		\begin{align*}
			\sigma_j^i&=L_P\left(\overline{(m-j+1,1)^{i\rightarrow}};(m,n)^{i\leftarrow}\right).
		\end{align*}
		Set $\sigma_j^0=0$ for $0\leq j\leq m$. The Sch\"utzenberger involution $P^s$ is the tableau on $\Gamma_{m,n}$ given by
		\begin{align*}
			P^s_{i,n+1-i}&=\sigma_i^i-\sigma_i^{i-1},\\
			P^s_{j,n+1-i}&=\sigma_j^i+\sigma_{j-1}^{i-1}-\sigma_{j-1}^i-\sigma_j^{i-1},\qquad i<j.
		\end{align*}
		Its pattern is
		\begin{align*}
			\mu^s_{ij}&=\sum_{r=n+1-j}^i P^s_{rj}.
		\end{align*}
		By definition, $\sh(P)=\sh(P^s)$.
	\end{defn}
	
	\begin{remark}
		The Sch\"utzenberger involution may equivalently be defined by the unique map satisfying
		\begin{align*}
			\RSK(M^{R}) = (P^s, Q^s) \iff \RSK(M) = (P, Q) , 
		\end{align*}
		for all matrices $M$ with nonnegative entries, where $M^R(i, j) = M(m - i + 1, n - j  + 1)$ corresponds to a $180^{\circ}$ rotation of the matrix. 
	\end{remark}
	
	We will next define the discrete analogues of extended sheets and extend the definition of $\RSK$ to these sheets.
	
	\begin{defn}\label{defn:discrete_extended_sheets}
		Fix a discrete environment $M: [[1, m]] \times [[1, n]] \to \R_{\geq0}$ and define the domain
		\begin{align*}
			\mathcal X^{m,n}_{+}&= \bigcup_{k= 0}^{m \wedge n} ([[1, m]])^{k}_{<} \times ([[1, n]])^{k}_{<} \\
			\mathcal X^{m,n}&= \bigcup_{k= 0}^{m \wedge n} \bigl(\II{1-n,-1}\cup\II{1,m}\bigr)^k_{<} \times \bigl(\II{1-m,-1}\cup\II{1,n}\bigr)^k_{<}
		\end{align*}
		Define the boundary parametrizations
		\begin{align*}
			p_{m,n}(x)&=\begin{cases}(x,1),&x>0,\\(1,1-x),&x<0,\end{cases}&
			q_{m,n}(y)&=\begin{cases}(m,n+1-y),&y>0,\\(m+y,n),&y<0.\end{cases}
		\end{align*}
		Extend $p_{m,n}$ and $q_{m,n}$ to $	\mathcal X^{m,n}$ coordinatewise. We omit the subscripts $m,n$ when clear from context. Define the discrete full-space sheet $S_M:\mathcal X^{m,n}\to\R\cup\{-\infty\}$ and discrete half-space sheet $S_M^{+}:\mathcal X^{m,n}_+\to\R$ by
		\begin{align*}
			S_M(\mathbf x,\mathbf y)&= L_M\bigl(p_{m,n}(\mathbf x);q_{m,n}(\mathbf y)\bigr),\\
			S_M^{+} &=S_M|_{\mathcal X^{m,n}_+}.
		\end{align*}
		We use the convention that both sheets have value $0$ for empty tuples and that $S_M=-\infty$ for inadmissible endpoint pairs.
	\end{defn}
	
	\begin{remark}
		Note that one may retrieve the original discrete environment $M: [[1, m]] \times [[1, n]] \to \R_{\geq0}$ from just the half-space sheet $S_M^{+}$. For any $i \in [[1, m]]$, $j \in [[1, n]]$,
		\begin{align*}
			&M(i,n+1-j)= S_M^{+}\bigl((i,\ldots,i+\min(m-i,n-j));(j,\ldots,j+\min(m-i,n-j))\bigr)\\
			&+S_M^{+}\bigl((i+1,\ldots,i+1+\min(m-i-1,n-j-1));(j+1,\ldots,j+1+\min(m-i-1,n-j-1))\bigr)\\
			&-S_M^{+}\bigl((i,\ldots,i+\min(m-i,n-j-1));(j+1,\ldots,j+1+\min(m-i,n-j-1))\bigr)\\
			&-S_M^{+}\bigl((i+1,\ldots,i+1+\min(m-i-1,n-j));(j,\ldots,j+\min(m-i-1,n-j))\bigr).
		\end{align*}
	\end{remark}
	
	We are now ready to define the discrete versions of the maps $\RSK^{\sh}$ and $\RSK$ on extended sheets.
	
	\begin{defn} \label{defn:RSK_defn}
		Fix a matrix environment $M: [[1, m]] \times [[1, n]] \to \R_{\geq0}$ with full-space and half-space sheets $S_M$, $S_M^{+}$. Define the RSK maps 
		\begin{align}\label{eq:discrete_sheet_RSK}
			\RSK_{m,n}^{\sh}(M) = \RSK_{m,n}^{\sh}(S_M^{+}) &=(\mu^s,\nu), \qquad 
			\RSK_{m,n}(M) = \RSK_{m,n}(S_M)=(\mu,\nu).
		\end{align}
	\end{defn}
	Thus $\RSK(M)_{m, n}=(\mu,\nu)$ is the usual RSK correspondence, while $\RSK^{\sh}_{m, n}(M)=(\mu^s,\nu)$ applies the Sch\"utzenberger involution to the first pattern. We use these maps interchangeably on environments and their corresponding sheets. In the case of square matrices, we set $\RSK_{n} = \RSK_{n, n}$.
	
	Notice that if $M$ is symmetric, i.e. if $M(i , j) = M(j, i)$, then $\RSK(M)=(\nu,\nu)$ and $\RSK^{\sh}(M)  = (\nu^s, \nu)$ for some pattern $\nu$. If instead $M$ is persymmetric, i.e. $M(i,j)=M(n-j+1,n-i+1)$, then $\RSK(M)=(\nu^s,\nu)$ and $\RSK^{\sh}(M)=(\nu,\nu)$.
	
	To define the inverse $(\RSK^{\sh})^{-1}$, which we will call the $\DtM$ map, we must first define the concept of a \emph{shadow path}.
	
	\begin{defn}
		Consider $p=(m,n)$ and $q=(m',n')$ with $m\leq m'$ and $n\geq n'$, and assume that $m'-m\geq n-n'$. A {\bf shadow path} from $p$ to $q$ is a sequence of boxes $\tau=(\tau_0,\ldots,\tau_{m'-m})$ where $\tau_0=p$, $\tau_{m'-m}=q$, and
		\begin{align*}
			\tau_i-\tau_{i-1}&\in\{(1,0),(1,-1)\},\qquad i\in\II{1,m'-m}.
		\end{align*}
		For a shadow path $\tau$, define its \textbf{core} by
		\begin{align*}
			C(\tau)&=\{\tau_i:i\in\II{1,m'-m},\ \tau_i-\tau_{i-1}=(1,0)\}.
		\end{align*}
		Note that the core always omits the starting point $p$. Moreover, the core contains exactly $m'-m-(n-n')$ boxes. Observe also that we can reconstruct a shadow path from its core alone, given the starting and ending vertices $p$ and $q$.
	\end{defn}
	
	Fix a real array $\rho$ on $\Gamma_{a,b}$. We define the weight of a shadow path $\tau$ with respect to $\rho$ as
	\begin{align}\label{eq:discrete_GT_shadow_weight}
		\|\tau\|^{\mathrm{sh}}_{\rho}&=\sum_{(a,b)\in C(\tau)}\bigl(\rho_{a,b}-\rho_{a-1,b}\bigr)
		=\sum_{(a,b)\in C(\tau)}(\Delta\rho)_{a,b}.
	\end{align}
	
	We can also define multi-point shadow last passage. For $k$-tuples $\bp,\bq$, define
	\begin{equation}\label{E:ZMLMZ-multi}
		\check L_{\rho}(\bp;\bq)=\max_{\tau:\bp\to\bq}\sum_{r=1}^k\|\tau_r\|^{\mathrm{sh}}_{\rho},
	\end{equation}
	where the maximum is over all pairwise vertex-disjoint $k$-tuples of shadow paths $\tau=(\tau_1,\ldots,\tau_k)$, with each $\tau_r$ a shadow path from $p_r$ to $q_r$. We set $\check L_{\rho}(\bp;\bq)=-\infty$ if no such tuple exists. If a tuple exists but its union of cores is empty, its weight is $0$; the value on the empty tuples is also $0$ by convention.
	
	To specify the domains of the $\DtM$ maps, denote the spaces of lattice environments and pairs of Gelfand--Tsetlin patterns as follows:
	\begin{align*}
		\mathcal S_{m,n}&=\{S_M^{+} :  \mathcal X^{m,n}_{+} \to \R_{\geq0}  \, | \, M\in\R_{\geq 0}^{\II{1,m}\times\II{1,n}}\},\\
		\mathcal T_{m,n}&=\{(\xi,\zeta):\xi \in \GT(\Gamma_{m,n}),\, \zeta \in \GT (\Gamma_{n,m}),\, \xi_{m,n+1-j}=\zeta_{n,m+1-j}\text{ for }1\leq j\leq m\wedge n\}.
	\end{align*}
	
	\begin{defn}\label{cor:RSK_discrete_LPP}
		Let $(\xi,\zeta)\in\mathcal T_{m,n}$, with common shape $\lambda=(\lambda_1,\ldots,\lambda_{m\wedge n})$. For $(\mathbf x,\mathbf y)\in\II{1,m}^k_<\times\II{1,n}^k_<$, $k\geq1$, set $\ell=x_k\wedge y_k$. Then
		\begin{align} \label{E:DtM_Discrete}
			\DtM_{m,n}(\xi,\zeta)(\mathbf x,\mathbf y)
			=\max_{I\in\II{1,\ell}^k_<}\biggl\{\sum_{a=1}^k\lambda_{i_a}
			&+\check L_{-\xi}\bigl((m-\mathbf x+1,n);(m,n+1-I)\bigr)\\
			&+\check L_{-\zeta}\bigl((n-\mathbf y+1,m);(n,m+1-I)\bigr)\biggr\}.
		\end{align}
		Here $n+1-I=(n+1-i_1,\ldots,n+1-i_k)$, and similarly for $m+1-I$. The arrays $-\xi,-\zeta$ are the entrywise negatives of the patterns, and the shadow paths stay in $\Gamma_{m,n}$ on the $\xi$ side and $\Gamma_{n,m}$ on the $\zeta$ side. Infeasible shadow-path tuples contribute $-\infty$ to the maximum. Set $\DtM_{m,n}(\xi,\zeta)(x^0, y^0)=0$ in the zero sector. We call the entries of $I$ in a DtM optimizer its {\bf turnaround indices}.
		
		Let $I \in [[1, \ell]]^{k}_{<}$ be an optimizing multi-index on the right-hand side of \eqref{E:DtM_Discrete}, and let $\tilde{\tau}$ and $\tau$ be two disjoint shadow-path tuples optimizing the respective $\check{L}$ terms.  We refer to such a triplet $(I, \tilde{\mathbf{\tau}} , \mathbf{\tau})$ as a {\bf DtM optimizer} for the endpoint pair $(\bx, \by)$. We also say that two triplets $(I, \tilde{\mathbf{\tau}} , \mathbf{\tau})$ and $(I', \tilde{\mathbf{\tau}} ', \mathbf{\tau}')$ are disjoint if $I \cap I' = \emptyset$, $\mathbf{\tau} \cap \mathbf{\tau}'  = \emptyset$ and $\tilde{\mathbf{\tau}} \cap \tilde{\mathbf{\tau}}' = \emptyset$. 
	\end{defn}
	
	In Section 2 of \cite{Syed_DtM}, it is shown that $\DtM_{m,n}$ and $\RSK_{m,n}^{\sh}$ are inverses of each other. With the domains above, the statement is the following.
	
	\begin{lemma}[\cite{Syed_DtM}, Corollary 2.18]\label{lemma:discrete_RSK_DtM}
		The maps $\RSK_{m,n}^{\sh}:\mathcal S_{m,n}\to\mathcal T_{m,n}$ and $\DtM_{m,n}:\mathcal T_{m,n}\to\mathcal S_{m,n}$ are inverse bijections. That is,
		\begin{align*}
			\DtM_{m,n}(\RSK_{m,n}^{\sh}(S))&=S,\qquad S \in\mathcal S_{m,n},\\
			\RSK_{m,n}^{\sh}(\DtM_{m,n}(\xi,\zeta))&=(\xi,\zeta),\qquad(\xi,\zeta)\in\mathcal T_{m,n}.
		\end{align*}
	\end{lemma}	
	
	\subsection{Coalescence of Discrete Optimizers}
	
	We next show that disjointness of optimizers in $M$ can be studied through the DtM representation. The corresponding Airy results are proved in Section 5.1 of \cite{Syed_DtM}. The following is the discrete analogue of \cite[Lemma 5.2]{Syed_DtM}.

	\begin{lemma}[Disjointness of optimizers]\label{lemma:discrete_optimizer_disjointness}
		Let $(\mathbf x,\mathbf y)\in\mathcal X^{m,n}_+$ and $(\mathbf x',\mathbf y')\in\mathcal X^{m,n}_+$ have lengths $k$ and $\ell$, with $x_k<x'_1$ and $y_k<y'_1$. The following are equivalent:
		\begin{enumerate}[label=(\roman*)]
			\item There exists a pair of disjoint optimizers in $M$ for the two endpoint pairs.
			\item There exists a pair of disjoint DtM optimizers for the two endpoint pairs.
		\end{enumerate}
	\end{lemma}
	\begin{proof}
		Both statements are equivalent to
		\begin{align}\label{eq:discrete_disjoint_additivity}
			S_M^{+}(\mathbf x,\mathbf y)+S_M^{+}(\mathbf x',\mathbf y')
			&=S_M^{+}\bigl((\mathbf x,\mathbf x'),(\mathbf y,\mathbf y')\bigr).
		\end{align}
	\end{proof}
	
	We next give a geometric characterization of the turnaround index in the single-path DtM representation. For paths with the same endpoints, we say that $\pi'$ is to the right of $\pi$ if the graph of $\pi'$ lies to the right of the graph of $\pi$ in $\R^2$ (see Definition \ref{defn:centered_paths} for a more precise definition). We define leftmost paths similarly. We say that an optimizer $\mathbf{\pi}$ is rightmost/leftmost if for all optimizers $\mathbf{\pi}'$, the graphs $\mathfrak{g}(\pi_k)$ lie to the right/left of the graphs $\mathfrak{g}(\pi_k')$. 
	
	Let $M\in\R_{\geq 0}^{\II{1,m}\times\II{1,n}}$, write $(\xi,\zeta)=\RSK_{m,n}^{\sh}(M)=(\mu^s,\nu)$, and let $\lambda$ be the common shape. For $x\in\II{1,m}$, $y\in\II{1,n}$, and $1\leq j\leq x\wedge y$, set
	\begin{align}\label{eq:discrete_turnaround_weight}
		w_j(x,y)=\lambda_j
		&+\check L_{-\xi}\bigl((m-x+1,n);(m,n+1-j)\bigr)\notag\\
		&+\check L_{-\zeta}\bigl((n-y+1,m);(n,m+1-j)\bigr).
	\end{align}
	The single-path DtM formula gives $S_M^{+}(x,y)=\max_{1\leq j\leq x\wedge y}w_j(x,y)$. We define the {\bf turnaround index} as the largest such $j$ for which $w_j(x,y)=S_M^{+}(x,y)$,
	\begin{align}\label{eq:discrete_turnaround_index}
		k_M(x,y)&=\max\{j\in\II{1,x\wedge y}:w_j(x,y)=S_M^{+}(x,y)\}.
	\end{align}
	
	The following shows that the turnaround index can instead be studied through the coalescence of geodesic watermelons. 
	
	\begin{thm}\label{thm:discrete_turnaround}
		For $1\leq\ell\leq m\wedge n$, let $\mathbf o_\ell=(1,\ldots,\ell)$ and let $\tau^\ell=(\tau^\ell_1,\ldots,\tau^\ell_\ell)$ be the leftmost optimizing $\ell$-tuple in $M$ from $(\mathbf o_\ell,1)$ to $(m,n+1-\mathbf o_\ell)$. For $x\in\II{1,m}$ and $y\in\II{1,n}$, let $\pi_x^y$ be the rightmost geodesic from $(x,1)$ to $(m,n+1-y)$. Then
		\begin{align}\label{eq:discrete_turnaround_first_intersection}
			k_M(x,y)
			&=\min\{1\leq\ell\leq x\wedge y:\tau^\ell_\ell\cap\pi_x^y\neq\emptyset\}.
		\end{align}
	\end{thm}
	
	\begin{proof}
		For $\ell<x\wedge y$, the extremal optimizers are disjoint if and only if
		\begin{align}\label{eq:discrete_melon_additivity}
			S_M^{+}(\mathbf o_\ell,\mathbf o_\ell)+S_M^{+}(x,y)
			&=S_M^{+}\bigl((\mathbf o_\ell,x),(\mathbf o_\ell,y)\bigr),
		\end{align}
		by planarity and Lemma \ref{lemma:discrete_optimizer_disjointness}. The DtM formula makes this equivalent to $\ell<k_M(x,y)$. At $\ell=x\wedge y$, the paths share an endpoint.
	\end{proof}
	
	\begin{remark}
		
		In \cite{Syed_DtM}, the turnaround index for the Airy line ensemble is controlled through rigidity estimates obtained from its determinantal structure. Theorem \ref{thm:discrete_turnaround} gives an alternative approach to controlling the turnaround index, as estimates on geodesic watermelons may be obtained through softer methods (see \cite{basu_interlacing}). 
		
	\end{remark}

	\subsection{The Airy Line Ensemble and Extended Airy Sheet}\label{subsec:scaling_limits}
	
	Let $M=(M_z)_{z\in\Z^2}$ have iid $\Geom(p^2)$ weights, for $p\in(0,1)$, or iid $\exp(\lambda)$ weights, for $\lambda>0$. That is, either $\prob (M_z = r) = (1  - p^2)p^{2r}$ for $r \in \Z_{\geq0}$, or $\prob(M_z =  dx) = \lambda e^{- \lambda x} \, dx$ for $x \geq 0$. Define
	\begin{align}\label{eq:lpp_scaling_constants}
		(v,\sigma,\kappa)
		&=\begin{cases}
			\left(\dfrac{p}{1-p},\dfrac{p^{1/3}(1+p)^{1/3}}{1-p},\dfrac{2(1+p)^{2/3}}{p^{1/3}}\right),&\text{for geometric weights},\\[1ex]
			\left(\dfrac{2}{\lambda},\dfrac{2^{4/3}}{\lambda},2^{5/3}\right),&\text{for exponential weights},
		\end{cases}
	\end{align}
	and set $\mu=2v$ and $\delta_n=(\kappa n^{2/3})^{-1}$. We use these constants throughout the paper.
	
	\begin{defn}[Airy line ensemble]\label{defn:Airy_line_ensemble}
		For $m,n\in\N$, let $\mu^n$ be the first Gelfand--Tsetlin pattern in
		\begin{align*}
			(\mu^n,\nu)=\RSK_{m,n}\bigl(M|_{[[1,m]]\times[[1,n]]}\bigr).
		\end{align*}
		Using the line-ensemble coordinates from Definition~\ref{D:LPRSK}, write
		$\mu_k^n(r)=\mu^n_{r,n+1-k}$. Equivalently,
		\begin{align*}
			\sum_{i=1}^k\mu_i^n(r)&=L_M\bigl(o^{k\rightarrow};(r,n)^{k\leftarrow}\bigr),
			\qquad 1\leq k\leq r\wedge n.
		\end{align*}
		For $x\in\R$ with $n+\lfloor\delta_n^{-1}x\rfloor\geq k$, define
		\begin{align*}
			A_k^n(x)&=\frac{\mu_k^n(n+\lfloor\delta_n^{-1}x\rfloor)-\mu n-v\delta_n^{-1}x}{\sigma n^{1/3}}.
		\end{align*}
		The \emph{parabolic Airy line ensemble} $\mathcal A=(\mathcal A_k)_{k\in\N}$ is the unique distributional limit of $A^n$ in the topology of uniform convergence on compact sets in $\R \times \N$. This limit exists and has the same law in the geometric and exponential cases by \cite[Theorem~1.1 and Corollary~1.4]{dauvergne2023uniform}.
	\end{defn}
	
	\begin{defn}\label{defn:directed_landscape}
		For $x,t\in\R$, put $z_n(x,t)=(\lfloor nt+\delta_n^{-1}x \rfloor , \lfloor nt \rfloor)$. For $s<t$ and admissible rounded endpoint pairs, define
		\begin{align*}
			\mathcal L_n(x,s;y,t)
			&=\frac{L_M\bigl(z_n(x,s);z_n(y,t)\bigr)-\mu n(t-s)-v\delta_n^{-1}(y-x)}{\sigma n^{1/3}}.
		\end{align*}
		The \emph{directed landscape} $\mathcal L:\R^4_\uparrow\to\R$, where $\R^4_\uparrow=\{(x,s;y,t):s<t\}$, is the unique distributional limit of $\mathcal L_n$ uniformly on compact subsets of $\R^4_\uparrow$. The limit is continuous and has the same law in both cases by \cite[Theorem~1.7]{dauvergnelongincsubseq}.
		
		Following \cite[Definition~1.1]{dauvergne2021disjoint}, for a continuous path $\pi:[s,t]\to\R$, define its length by
		\begin{align*}
			\|\pi\|_{\mathcal L}&=\inf_{m\geq1}\inf_{s=t_0<\cdots<t_m=t}
			\sum_{i=1}^m\mathcal L(\pi(t_{i-1}),t_{i-1};\pi(t_i),t_i).
		\end{align*}
		For $\mathbf x,\mathbf y\in\R^k_{\leq}$ and $s<t$, define the \emph{extended directed landscape} by
		\begin{align*}
			\mathcal L(\mathbf x,s;\mathbf y,t)&=\sup_{\pi}\sum_{i=1}^k\|\pi_i\|_{\mathcal L},
		\end{align*}
		where the supremum is over continuous paths $\pi_i:[s,t]\to\R$ with $\pi_i(s)=x_i$, $\pi_i(t)=y_i$, and $\pi_i(r)<\pi_{i+1}(r)$ for $s<r<t$. Thus, repeated endpoints are allowed, but the paths are disjoint in their interiors. The \emph{extended Airy sheet} is the time-one marginal
		\begin{align*}
			\mathcal S(\mathbf x,\mathbf y)&=\mathcal L(\mathbf x,0;\mathbf y,1),
			\qquad (\mathbf x,\mathbf y)\in\mathfrak X.
		\end{align*}
	\end{defn}
	
	We finish this section with the characterization of the extended Airy sheet from \cite{Syed_DtM}.
	\begin{thm}[{\cite[Theorem~4.1]{Syed_DtM}}]\label{lemma:Airy_sheet_DtM_characterization}
		The law of the extended Airy sheet is uniquely characterized by the following two properties of a random continuous function $S:\mathfrak X\to\R$:
		\begin{enumerate}
			\item For every $c\in\R$, $S(\mathbf x+c,\mathbf y+c)\stackrel d=S(\mathbf x,\mathbf y)$ jointly in $(\mathbf x,\mathbf y)$.
			\item There is a coupling with a parabolic Airy line ensemble $\mathcal A$, with $\tilde{\mathcal A}_i(x)=\mathcal A_i(-x)$ for $x\geq0$, such that almost surely
			\begin{align*}
				S|_{\mathfrak X_+}&=\DtM(\tilde{\mathcal A},\mathcal A|_{[0,\infty)}),\\
				\RSK^{\sh}(S|_{\mathfrak X_+})&=(\tilde{\mathcal A},\mathcal A|_{[0,\infty)}).
			\end{align*}
			Here we use the definitions of $\RSK^{\sh}$ and $\DtM$ from Definitions \ref{defn:RSK_cts} and \ref{defn:DtM_cts}, respectively. 
		\end{enumerate}
	\end{thm}

	\section{Geodesic Watermelon Estimates}\label{sec:geodesic_watermelons}
	
	This section collects the geodesic estimates and extended sheet convergence used in Sections \ref{sec:extended_sheet_convergence} and
	\ref{sec:geom_LPP}. Throughout this section, let $\{ M_x\}_{x \in \Z^2}$ be a field of weights with $M_x \geq 0$. We use the coordinate convention of Section \ref{sec:RSK_Discrete}, where an up-right path takes steps $(1,0)$ and $(0,1)$.
	
	\subsection{Basic Properties of Geodesic Watermelons}
	
	For a path $\pi$, write $\|\pi\|_M=\sum_{z\in\pi}M_z$. It will be convenient to use the following parameterization of upright paths in terms of the longitudinal coordinate $t = x + y$.
	
	\begin{defn}\label{defn:centered_paths}
		For an up-right path $\pi=(\pi_1,\ldots,\pi_N)$
		in $\Z^2$, define the time domain of $\pi$ as
		\begin{align*}
			\dom(\pi)=[t_1,t_N],\qquad t_j=(\pi_j)_x+(\pi_j)_y.
		\end{align*}
		Let $\Gamma(\pi)$ denote its graph in the rotated
		coordinates parameterized by $t$, 
		\begin{align*}
			\Gamma(\pi)(t_j)&=(\pi_j)_x-(\pi_j)_y.
		\end{align*}
		Extend $\Gamma(\pi)$ linearly to the interval $[t_1,t_N]$. Write $\pi\preceq\pi'$ if $\Gamma(\pi)(t)\leq \Gamma(\pi')(t)$ for all $t \in \dom(\pi) \cap \dom(\pi')$.
		For two $k$-tuples $\pi = (\pi_1, \ldots, \pi_k)$ and $\tau = (\tau_1, \ldots, \tau_k)$, we say that $\pi \preceq \tau$ if $\pi_i \preceq \tau_i$ for all $i = 1, \ldots, k$.
	\end{defn}
	
	For an admissible ordered endpoint pair $(\mathbf{p}, \mathbf{q}) \in ((\Z^2)^{k})^2$, we say that $\pi$ is the rightmost disjoint optimizer from $\mathbf{p}$ to $\mathbf{q}$ if, for any other disjoint optimizer $\tau$ with common endpoints, $\tau \preceq \pi$. We define leftmost optimizers similarly.
	
	A lattice path $\Lambda=(\Lambda_\ell)_{\ell \in \Z} \subset \Z^2$ is a {\bf down-right boundary} if its steps belong to $\{(1,0),(0,-1),(1,-1)\}$. For points $p,q$ on such a boundary, write $p\preceq q$ if $p_x\leq q_x$ and $p_y\geq q_y$. 
	
	We say that a disjoint $k$-tuple of paths $\pi=(\pi_1,\ldots,\pi_k)$ is
	a point-to-line optimizer from $o^{k\rightarrow}$ to a down-right boundary $\Lambda_n$ if each path has the prescribed starting point and an ending point in
	$\Lambda_n$, and $\|\pi\|_M$ is maximal among all such tuples. We define
	leftmost and rightmost point-to-line optimizers as before.
	
	\begin{lemma} \label{lemma:leftmost_pt2pt}\label{lemma:leftmost_pt2line}
		Let $(\mathbf{p} ; \mathbf{q})$ be an admissible ordered endpoint pair. Then there exists a rightmost/leftmost disjoint optimizer $\pi$ from $\mathbf{p}$ to $\mathbf{q}$.
		Furthermore, if $\Lambda_n\cap\Z_{\geq0}^2$ is finite and a disjoint tuple from $o^{k\rightarrow}$ to $\Lambda_n$ exists, then there exist leftmost and rightmost point-to-line optimizers.
	\end{lemma}
	
	\begin{proof}
		As there are only finitely many disjoint optimizers for any admissible endpoint pair, it suffices to show that for any two optimizers $\tau, \pi$ from $\mathbf{p}$ to $\mathbf{q}$, there exist optimizers $\pi \vee \tau, \pi \wedge \tau$ so that $\pi \wedge \tau \preceq \pi \preceq \pi \vee \tau$ and $\pi \wedge \tau \preceq \tau \preceq \pi \vee \tau$, given by
		\begin{align*}
			\Gamma ((\pi \wedge \tau)_i)(t) &= \min \left(  \Gamma(\pi_i)(t) , \, \Gamma(\tau_i)(t) \right) , \qquad t \in \dom(\pi_i), \\
			\Gamma ((\pi \vee \tau)_i)(t) &= \max \left(  \Gamma(\pi_i)(t) , \, \Gamma(\tau_i)(t) \right) , \qquad t \in \dom(\pi_i).
		\end{align*} 
		It is straightforward to check that $\pi \wedge \tau, \pi \vee \tau$ are disjoint path tuples with the same endpoints and the desired ordering. Since their combined weight is $\|\pi\|_M+\|\tau\|_M=2L_M(\mathbf p;\mathbf q)$, both must also be optimizers. The same argument applies in the point-to-line case, since there are only finitely many admissible ending tuples.
	\end{proof}
	
	\begin{lemma}[Endpoint monotonicity]\label{lemma:mon_endpts_geod_watermelons}
		Let $\Gamma_{\mathrm{in}}$ and $\Gamma_{\mathrm{out}}$ be down-right boundaries. Let $(\mathbf p,\mathbf q)$ and
		$(\mathbf p',\mathbf q')$ be admissible ordered endpoint pairs of
		size $k$ satisfying:
		\begin{itemize}
			\item $\mathbf{p}, \mathbf{p}' \in \Gamma_{\inside}$ and $\mathbf{q}$, $\mathbf{q'} \in \Gamma_{\out}$, \item $p_i\preceq p_i'$ and $q_i\preceq q_i'$ for every $i$.
		\end{itemize} 
		If $\pi$ is the leftmost optimizer for $(\mathbf{p}; \mathbf{q})$ and $\pi'$ is the leftmost optimizer for $(\mathbf{p}' ; \mathbf{q}')$, then $\pi\preceq\pi'$. The same holds for their rightmost optimizers.
	\end{lemma}
	
	\begin{proof}
		Suppose otherwise. Then taking $\pi \vee \pi', \pi \wedge \pi'$ as in the proof of Lemma \ref{lemma:leftmost_pt2pt} yields a contradiction. 
	\end{proof}
	
	The proof of the next lemma is straightforward, and we omit it. 
	
	\begin{lemma}[Triangle inequality for multi-path LPP]\label{lemma:multi_path_triangle}
		Let $(\mathbf{p};\mathbf{q})$ be an admissible endpoint pair of size $k$, and let $\Gamma=\{(x,y)\in\Z^2:x+y=t\}$ separate the starting and ending points. Then for any ordered $k$-tuple $\mathbf z\subset\Gamma$ for which both endpoint pairs are admissible,
		\begin{align*}
			L_M(\mathbf p;\mathbf q)
			&=\max_{\mathbf z\subset\Gamma}\left\{L_M(\mathbf p;\mathbf z)+L_M(\mathbf z;\mathbf q)-\sum_{i=1}^k M_{z_i}\right\}.
		\end{align*}
	\end{lemma}

	The next two lemmas allow us to bound the weights of disjoint optimizers in terms of those with repeated/staggered endpoints.
	
	\begin{lemma}\label{lemma:melon_path_weight}
		Let $\pi=(\pi_1,\ldots,\pi_k)$ be a disjoint optimizer for the endpoint pair
		$(\mathbf p;\mathbf q)$. Let $\mathbf p_{\widehat i}$ and $\mathbf q_{\widehat i}$ be obtained by deleting the $i$-th coordinate of $\mathbf{p}$ and $\mathbf{q}$, respectively. Then
		\begin{align*}
			\|\pi_i\|_M
			&\geq L_M(\mathbf p;\mathbf q)
			-L_M(\mathbf p_{\widehat i};\mathbf q_{\widehat i}),
			\qquad 1\leq i\leq k.
		\end{align*}
	\end{lemma}
	
	\begin{proof}
		Deleting $\pi_i$ leaves an admissible $(k-1)$-tuple, so $\|\pi\|_M-\|\pi_i\|_M\leq L_M(\mathbf p_{\widehat i};\mathbf q_{\widehat i})$.
	\end{proof}
	
	The following lemma is the fully discrete version of \cite[Lemma 2.8]{dauvergne2021disjoint}. The statement of the fully discrete version requires extra care due to the staggering of endpoints, but its proof is essentially the same. 
	
	\begin{lemma} \label{lemma:melon_comparison}
		\label{lem:critical-short-connectors}
		Let $(\mathbf p,\mathbf q)$ be an admissible endpoint pair of size $k$. Then
		\begin{equation}
			L_M(\mathbf p;\mathbf q)
			\leq\sum_{i=1}^k L_M(p_i;q_i) .
		\end{equation}
		Now let $e_1=(1,0)$ and $e_2=(0,1)$ be the unit vectors in $\Z^2$. For $i=1,\ldots,k$, define
		\begin{align*}
			\mathbf p_i^{k\rightarrow}
			&=(p_i-(i-1)e_1)^{k\rightarrow},
			&\widehat{\mathbf p}_i^{k\rightarrow}
			&=(p_i-(i-1)e_1)^{(k-1)\rightarrow},\\
			\mathbf p_i^{k\downarrow}
			&=(p_i+(i-1)e_2)^{k\downarrow},
			&\widehat{\mathbf p}_i^{k\downarrow}
			&=(p_i+(i-2)e_2)^{(k-1)\downarrow},\\
			\mathbf p_i^{k\searrow}
			&=(p_i-(i-1)(e_1-e_2))^{k\searrow},
			&\widehat{\mathbf p}_i^{k\searrow}
			&=(p_i-(i-1)(e_1-e_2)-e_2)^{(k-1)\searrow}.
		\end{align*}
		Define $\mathbf q_i^{k\rightarrow}$, $\mathbf q_i^{k\downarrow}$ and $\mathbf q_i^{k\searrow}$ similarly. For the ending tuples, put
		\begin{align*}
			\widehat{\mathbf q}_i^{k\rightarrow}
			&=(q_i-(i-2)e_1)^{(k-1)\rightarrow},\\
			\widehat{\mathbf q}_i^{k\downarrow}
			&=(q_i+(i-1)e_2)^{(k-1)\downarrow},\\
			\widehat{\mathbf q}_i^{k\searrow}
			&=(q_i-(i-1)(e_1-e_2)+e_1)^{(k-1)\searrow}.
		\end{align*}
		Suppose there exist vectors $v_1, v_2 \in  \{ e_1, -e_2 , e_1 - e_2\}$ (parallel to the directions $\rightarrow$, $\downarrow$, $\searrow$) so that
		\begin{itemize}
			\item For each $1 \leq i < j \leq k $, there exists some $b_{ij} \in \N$ so that $p_j - p_i = b_{ij} v_1$.
			\item For each $1 \leq i < j \leq k$, there exists some
			$c_{ij}\in\N$ so that $q_j-q_i=c_{ij}v_2$.
			\item Let $\circ, \diamond \in \{ \rightarrow, \downarrow, \searrow\}$ be the directions parallel to $v_1$ and $v_2$, respectively. Then for each $i = 1, \ldots, k$, the endpoint pair $(\mathbf{p}_i^{k \circ} ; \mathbf{q}_i^{k \diamond})$ is admissible.
		\end{itemize}
		Then
		\begin{equation}\label{eq:critical-melon-comparison}
			\sum_{i=1}^k\left[
			L_M(\mathbf p_i^{k \circ}; \mathbf q_i^{k \diamond})
			-L_M(\widehat{\mathbf p}_i^{k\circ};\widehat{\mathbf q}_i^{k\diamond})\right]
			\leq L_M(\mathbf p;\mathbf q),
		\end{equation}
		with the subtracted term taken to be zero when $k=1$.
	\end{lemma}
	
	\begin{proof}
		The upper bound is immediate. For the lower bound, let $\pi^i$ be the leftmost optimizer from $\mathbf{p}^{k \circ}_{i}$ to $\mathbf{q}^{k \diamond}_i$. It follows by endpoint monotonicity that the tuple $(\pi^1_1 , \pi^2_2, \ldots, \pi^k_k)$ is a disjoint tuple from $\mathbf{p}$ to $\mathbf{q}$. Hence, by Lemma \ref{lemma:melon_path_weight},
		\begin{align*}
			L_M (\mathbf{p} ; \mathbf{q}) 
			\geq  \sum_{i = 1}^k || \pi_i^i  ||_M 
			& \geq \sum_{i = 1}^k L_M ( \mathbf p_i^{k\circ};\mathbf q_i^{k\diamond})
			-L_M((\mathbf p_i^{k\circ})_{\widehat i};(\mathbf q_i^{k\diamond})_{\widehat i} ) \\
			& \geq \sum_{i = 1}^k L_M(\mathbf p_i^{k \circ}; \mathbf q_i^{k \diamond})
			-L_M(\widehat{\mathbf p}_i^{k\circ};\widehat{\mathbf q}_i^{k\diamond}),
		\end{align*}
		where the last inequality follows from the reverse triangle inequality and nonnegativity of the weights.
	\end{proof}
	
	We will now consider last passage values restricted to one side of a curve. 
	
	\begin{lemma} \label{lemma:restricted_melons}
		Fix a lattice region $D\subseteq\Z^2$ and a function
		$h:\Z\to\Z$, and define
		\begin{align*}
			D^+&=\{(x,y)\in D:x-y\geq h(x+y)\}.
		\end{align*}
		Fix an ordered endpoint pair $(\mathbf{p},\mathbf{q})$ of size $k$ and assume there exists a $k$-tuple of disjoint paths in $D^{+}$ with these endpoints. Let $\pi$ be the rightmost disjoint optimizer for this endpoint pair
		in $D$, and let $\tilde{\pi}$ be the rightmost disjoint optimizer
		when the paths are restricted to lie in $D^+$.
		Then $\pi\preceq\tilde{\pi}$.
	\end{lemma}
	
	\begin{proof}
		The tuples $\pi\wedge\tilde\pi$ and $\pi\vee\tilde\pi$ are admissible in $D$ and $D^+$, respectively, and preserve the combined weight, so each is an optimizer in its region. Rightmostness in $D^+$ therefore gives $\pi\vee\tilde\pi=\tilde\pi$.
	\end{proof}
	
	\subsection{Weight and Width Estimates for Integrable Lattice LPP} \label{subsec:weight_width_laticeLPP}
	
	Throughout this subsection, let $M$ be either of the iid environments from Subsection~\ref{subsec:scaling_limits}, with the constants $v,\mu,\sigma,\kappa$ defined there. For ordered lattice points $u,v$, write $\ell_{u,v}$ for the affine function on $[u_x+u_y,v_x+v_y]$ joining $u_x-u_y$ to $v_x-v_y$.
	
	Define the shape function
	\begin{align*}
		g(a,b)&=\begin{cases}
			\dfrac{p^2(a+b)+2p\sqrt{ab}}{1-p^2},&\text{for geometric weights},\\[1ex]
			\dfrac{a+b+2\sqrt{ab}}{\lambda},&\text{for exponential weights},
		\end{cases}\qquad a,b>0.
	\end{align*}
	The next lemma is a collection of results from \cite{basu_interlacing} bounding the weight of geodesic melons/disjoint optimizers in geometric and exponential environments. The versions stated in \cite{basu_interlacing} are for the diagonal endpoint case of $m = n$, but their proofs carry over to the $m \neq n$ case stated below.
	
	\begin{lemma}[{\cite[Theorem~I(1), Proposition~2.7, and Theorem~A.2]{basu_interlacing}}]\label{lemma:iid_melon_weights}\leavevmode\newline
		Let $X_{m,n}^k=L_M((1,1)^{k\rightarrow};(m,n)^{k\downarrow})$. There exist constants $0<b<B$ and $c,c_0,d>0$ such that, for $m,n\in\N$ with $1/2\leq m/n\leq2$ and $1\leq k\leq c_0n$,
		\begin{align*}
			\prob\bigl(X_{m,n}^k-kg(m,n)\notin k^{5/3}n^{1/3}[-B,-b]\bigr)&\leq ce^{-dk^2}.
		\end{align*}
		For each fixed $k\geq1$, there exist $c_k,d_k,s_0,c_1,n_0>0$ such that, for $n\geq n_0$, $1/2\leq m/n\leq2$ and $s_0\leq s\leq c_1n^{2/3}$,
		\begin{align*}
			\prob\bigl(|X_{m,n}^k-kg(m,n)|>sn^{1/3}\bigr)&\leq c_ke^{-d_ks^{3/2}}.
		\end{align*}
		The same estimates hold for diagonal endpoint clusters, after adjusting the constants.
	\end{lemma}
	
	Corollary~6.4 of \cite{basu_interlacing} gives the following transversal bound for geodesics from $(1,1)$ to $(n,n)$. Its proof applies uniformly over compact sets of directions, after centering about the affine chord.
	
	\begin{lemma}[{cf. \cite[Corollary~6.4]{basu_interlacing}}]
		\label{lemma:iid_geod_fluctuations}
		Let $u,v\in\Z^2$ satisfy $v_x>u_x$, $v_y>u_y$, and
		\begin{align*}
			\frac12\leq\frac{v_x-u_x}{v_y-u_y}\leq2,
			\qquad r=\frac{v_x+v_y-u_x-u_y}{2}.
		\end{align*}
		Let $\pi$ be any geodesic from $u$ to $v$. There exist constants $c,d>0$, depending only on $p$ (or $\lambda$), such that for all $s>0$,
		\begin{align*}
			\prob\left(
			\sup_{t\in\dom(\pi)}
			|\Gamma(\pi)(t)-\ell_{u,v}(t)|>sr^{2/3}\right)
			\leq ce^{-ds^3}.
		\end{align*}
	\end{lemma}

	The next lemma acts as a shape estimate for our integrable LPP models and bounds the weight of geodesics whose endpoints have large transversal differences.
	
	\begin{lemma}[{\cite[Proposition~3.6]{basu_interlacing}}]\label{lemma:shape_estimate}
		For $r\in\N$ and $s,m\geq0$, let $X$ be the maximum weight of an upright path $\tau$ satisfying
		\begin{align*}
			\dom(\tau)&=[0,2r],&
			|\Gamma(\tau)(0)|&\leq mr^{2/3},&
			|\Gamma(\tau)(2r)|&>2(s+m)r^{2/3},
		\end{align*}
		with $X=-\infty$ if no such path exists. There exist constants $a,c,d,r_0,s_0,\theta_0>0$, depending only on the weight distribution, so that for $r\geq r_0$, $s\geq s_0$, and $0\leq m\leq s^2$,
		\begin{align*}
			\prob\left(X-\mu r\geq-as^2r^{1/3}\right)
			&\leq c\exp\left(-ds^3\right).
		\end{align*}
	\end{lemma}
	
	We next give a constrained-weight estimate in the iid environment.
	For $w>0$, define the strip
	\begin{align*}
		U_{n,w}=\{(x,y)\in\Z^2:2\leq x+y\leq 2n,\ |x-y|\leq w\}.
	\end{align*}
	Let $L_M^{U_{n,w}}$ denote the LPP values when paths are restricted to this strip. The next lemma bounds these restricted LPP values from above. Its proof essentially follows from a straightforward application of \cite[Theorem~3.2]{basu_interlacing}, which bounds the number of high-weight paths confined in a narrow strip. 
	
	\begin{lemma}\label{lemma:thin_strip}
		Let $\mathbf p,\mathbf q$ range over admissible endpoint pairs of size $k$ in $[[1,n]]^2$, with the $p_i$ on a common anti-diagonal and the $q_i$ on a common anti-diagonal. For every $B>0$, there exist $a,c,C,c_0>0$ such that, for $n\in\N$ and $1\leq k\leq c_0n$,
		\begin{align*}
			\prob\left(
			\sup_{\mathbf p,\mathbf q}L_M^{U_{n,ak^{1/3}n^{2/3}}}(\mathbf p;\mathbf q)
			\geq\mu nk-Bk^{5/3}n^{1/3}\right)
			\leq Ce^{-ck^2}.
		\end{align*}
	\end{lemma}
	
	\begin{proof}
		Enlarging $C$ handles $k=1$, so assume $k\geq2$ and put $j=\lfloor k/2\rfloor$. Choose a maximizing endpoint pair and a constrained optimizer $w$, and list its paths in order of their weights, $w_1, \ldots, w_k$, so that $||w_i ||_M \geq || w_{i + 1}||_M$. By reassigning the corner pieces and using nonnegative weights, any $j$ of these disjoint paths have total weight at most $X_n^j = L_M((1,1)^{j\rightarrow};(n,n)^{j\downarrow}) $. Thus, by Lemma~\ref{lemma:melon_path_weight}, on the event in the statement,
		\begin{align*}
			\mu nk-Bk^{5/3}n^{1/3}
			\leq\sum_{i=1}^k\|w_i\|_M
			\leq X_n^j+(k-j)\|w_{j+1}\|_M.
		\end{align*}
		On $\{X_n^j\leq\mu nj\}$, this implies
		$\|w_{j+1}\|_M\geq\mu n-2Bk^{2/3}n^{1/3}$, so at least $j+1$
		paths in the strip have this weight. Since $j+1\geq k/2$, \cite[Theorem~3.2]{basu_interlacing} bounds the probability of this event by $ce^{-dk^2}$ when $a,c_0$ are sufficiently small. By Lemma~\ref{lemma:iid_melon_weights}, $\prob(X_n^j>\mu nj)\leq Ce^{-ck^2}$ for $j\geq1$. Combining the two bounds proves the claim.
	\end{proof}
	
	\subsection{Geodesic Melon Centering}\label{subsec:melon_centering}
	
	In this section, let $M$ be either of the iid environments in
	Subsection~\ref{subsec:scaling_limits}, with the same constants
	$v,\mu,\sigma,\kappa$. All other constants appearing in this section will depend implicitly on $v$, $\sigma$ and $\kappa$. Consider the following down-right boundary:
	\begin{align*}
		\Lambda_n^{\diag} = \{(x,y)\in\Z^2:x+y=2n\}.
	\end{align*}
	
	The following theorem is the main result of this section.
	
	\begin{thm}\label{thm:discrete_melon_width}
		Let $m=m(n)\in\N$ satisfy $m/n\to1$, and let
		$W^{n,k}=(W_1^{n,k},\ldots,W_k^{n,k})$ be any disjoint optimizer
		from $(1,1)^{k\rightarrow}$ to $\Lambda_n^{\diag}$, or to $(m,n)^{k\downarrow}$. Put $\ell=0$ in the open case and $\ell=\ell_{(1,1),(m,n)}$ in the closed case. There exist constants $c,d,\delta_0>0$ so that for
		$0<\delta\leq\delta_0$, $k\in\N$, and $n\geq n_0(k)$,
		\begin{align*}
			\prob\left(
			\max_{t\in\dom(W_k^{n,k})} \bigl[\Gamma(W_k^{n,k})(t)-\ell(t)\bigr]
			\leq\delta k^{1/3}n^{2/3}\right)
			\leq ce^{-dk}.
		\end{align*}
	\end{thm}
	
	To prove Theorem~\ref{thm:discrete_melon_width}, we will need a few definitions and lemmas. First, for $m\in\N$, let $\mu^m$ be the Gelfand--Tsetlin pattern defined by
	\begin{align*}
		\sum_{i=1}^j\mu_i^m(r)
		&=L_M\bigl(o^{j\rightarrow};(r,m)^{j\leftarrow}\bigr), \qquad 1\leq j\leq\min\{r,m\},
	\end{align*}
	and write $\Delta \mu^m_i(r) = \mu^m_i(r)  - \mu^m_i(r - 1)$ for its corresponding tableau. Define the scaled line ensemble $A^m$ by
	\begin{align*}
		A_i^m(z)
		&=\frac{\mu_i^m(m+\lfloor\kappa m^{2/3}z\rfloor)
			-\mu m-v\kappa m^{2/3}z}{\sigma m^{1/3}},
		\qquad z\in\R,\quad m+\lfloor\kappa m^{2/3}z\rfloor\geq i.
	\end{align*}
	By \cite[Theorem~1.1 and Corollary~1.4]{dauvergne2023uniform}, the discrete line ensembles $A^m$ converge to the parabolic Airy line ensemble as $m \to \infty$. Through this convergence, we are able to extract the following shape estimate on $A^m$ for large enough $m$.
	
	\begin{lemma} \label{lemma:discrete_le_parabolic}
		\label{lemma:approx_parabolic_discrete}
		There exist constants $a_0,c,d>0$ so that for every $k\in\N$, $a\geq a_0k$, and any sequence $z_m\to z$, there exists $m_0$, depending on $k$, $a$, and the sequence, so that for all $m>m_0$,
		\begin{align} \label{E:parabolic_shape}
			\prob\bigl(A_k^m(z_m)+ z_m^2  <- a k^{-1/3}\bigr)
			\leq ce^{-da }.
		\end{align}
	\end{lemma}
	
	\begin{proof}
		By \cite[Theorem~1.1 and Corollary~1.4]{dauvergne2023uniform},
		\[
		A_k^m(z_m)
		\Rightarrow \mathcal A_k(z)
		\stackrel{d}{=}\mathcal A_k(0) - z^2.
		\]
		Using \cite[Corollary~5.3]{dauvergne2021bulk}, we then conclude that, for $a_0$ large enough and $a\geq a_0k$,
		\[
		\limsup_{m\to\infty}
		\prob\bigl(A_k^m(z_m )+ z_m^2 \leq - a k^{-1/3}\bigr) \leq\prob \left(  \mathcal{A}_k(0) \leq - a k^{-1/3} \right)
		\leq ce^{-da}.
		\]
		Increasing the constant $c$ completes the proof.
	\end{proof}
	The same estimate holds for the line ensemble centered at $(r_m,m)$ with $r_m/m\to1$, after subtracting the tangent to the shape function there and using the corresponding local spatial coordinate. This follows from the same uniform line-ensemble convergence theorem; the scaling constants converge to $\sigma,\kappa$ as $r_m/m\to1$.
	
	The next lemma gives a lower bound on the cost of adding a disjoint path
	to the right of a $k$-optimizer in terms of the pattern $\mu$. Its proof is a straightforward application of the RSK isometry. 
	
	\begin{lemma}\label{lemma:adding_right_path_penalty}
		Let $m,k\in\N$ with $k<m$, and let $a,b\in\Z$ with $b>a$. Let
		$\mathbf z=((z_1,m),\ldots,(z_k,m))$ satisfy
		$z_1<\cdots<z_k\leq a$. Whenever the endpoint pairs below are
		admissible,
		\begin{align}\label{E:right_path_penality}
			L_M\bigl(o^{(k+1)\rightarrow};(\mathbf z,(b,m))\bigr)
			-L_M(o^{k\rightarrow};\mathbf z)
			&
			\geq \mu^m_{k + 1}(b). 
		\end{align}
	\end{lemma}
	
	\begin{proof}
		Admissibility implies $a\geq k$. We use the convention
		$\mu^m_{k+1}(k)=0$ when $a=k$.
		In the line-ensemble coordinates, write
		$\overline{o^{j\rightarrow}}=((1,1),\ldots,(j,j))$.
		By the RSK isometry (Lemma \ref{lemma:discrete_RSK_isometry}), the left-hand side of \eqref{E:right_path_penality} becomes
		\begin{align*}
			&L_{\Delta\mu^m}\bigl(\overline{o^{(k+1)\rightarrow}};
			((z_i,1)_{i=1}^k,(b,1))\bigr)
			-L_{\Delta\mu^m}\bigl(\overline{o^{k\rightarrow}};
			(z_i,1)_{i=1}^k\bigr).
		\end{align*}
		Now let $\pi$ be a discrete optimizer
		from $\overline{o^{k\rightarrow}}$ to $(z_i,1)_{i=1}^k$ in
		$\Delta\mu^m$, and let $\gamma$ be a geodesic from $(a+1,k+1)$
		to $(b,1)$. Define $\widetilde\gamma$ by following row $k+1$
		from $(k+1,k+1)$ through $(a,k+1)$, and then following
		$\gamma$. Notice that since $z_k\leq a$ and $\pi$ uses only
		the top $k$ rows, $\widetilde\gamma$ is disjoint from $\pi$.
		Hence, $\widetilde\pi=(\pi,\widetilde\gamma)$ is an admissible
		$(k+1)$-tuple, and the left-hand side of \eqref{E:right_path_penality} is bounded below by
		\begin{align*}
			\|\widetilde\pi\|_{\Delta\mu^m}-\|\pi\|_{\Delta\mu^m}
			&=\|\widetilde\gamma\|_{\Delta\mu^m} =\mu_{k+1}^m(a)
			+L_{\Delta\mu^m}\bigl((a+1,k+1);(b,1)\bigr).
		\end{align*}
		The last passage value above may be bounded below by considering the path that follows row $k+1$ until time $b$ and then moves up to row $1$, giving
		\begin{align*}
			L_{\Delta\mu^m}\bigl((a+1,k + 1);(b,1)\bigr)
			& \geq \mu_{k+1}^m(b) - \mu_{k + 1}^m(a)   + \sum_{j = 1}^k \Delta \mu_j^m(b)    \geq\mu_{k+1}^m(b) - \mu_{k + 1}^m(a).
		\end{align*}
		Here each $\Delta\mu_j^m(b)\geq0$, since $\Delta\mu^m$ is the nonnegative RSK tableau of $M$. Equivalently, this follows from $\mu_j^m(b-1)\leq\mu_j^m(b)$ in the Gelfand--Tsetlin interlacing inequalities.
	\end{proof}
	
	\begin{proof}[Proof of Theorem~\ref{thm:discrete_melon_width}]
		We first prove the point-to-line case and then the closed cases. Let $W=(W_1,\ldots,W_k)$ be any disjoint optimizer from $o^{k\rightarrow}$ to $\Lambda_n^{\diag}$.
		For $k\geq2$, fix
		$\epsilon\in(0,1/4)$, to be chosen later, and define the events
		\begin{align*}
			A&=\left\{\max_t\Gamma(W_k)(t)
			\leq\tfrac14\epsilon\delta\kappa k^{1/3}n^{2/3}\right\},&
			B&=\left\{\min_t\Gamma(W_1)(t)
			\leq-\delta\kappa k^{1/3}n^{2/3}\right\}.
		\end{align*}
		First, by \cite[Theorem~III]{basu_interlacing}, we may pick $\delta > 0$ sufficiently small so that
		\begin{align*}
			\prob(A\cap B^c)\leq ce^{-dk}. 
		\end{align*}
		Here and below, $n_0(k)$ is increased when necessary so that the endpoints are admissible. Let
		\begin{align*}
			r&=\lfloor\epsilon n\rfloor,&
			\eta&=\epsilon\delta k^{1/3}/4,&
			a&=\lfloor\kappa\eta n^{2/3}\rfloor,&
			b&=2\left\lfloor\frac{\kappa}{2}(\eta+1)n^{2/3}\right\rfloor.
		\end{align*}		
		Define the following objects:
		\begin{itemize}
			\item Let $\mathbf z=(z_1,\ldots,z_k)$ be the last vertices
			where $W_1,\ldots,W_k$ meet the horizontal line $y=r$,
			and put $\overline{\mathbf z}=(z_2,\ldots,z_k)$ and
			$\widetilde{\mathbf z}=(z_2,\ldots,z_k,(r+b,r))$.
			\item Let $\gamma$ be a highest-weight path from $(r+b,r)$
			to $(n+b/2,n-b/2)$ satisfying
			\begin{align*}
				\max_t|\Gamma(\gamma)(t)-b|
				\leq\tfrac12\kappa n^{2/3}.
			\end{align*}
			\item On $A\cap B$, let $R^k=(R_1^k,\ldots,R_k^k)$ be a
			disjoint optimizer from $o^{k\rightarrow}$ to
			$\widetilde{\mathbf z}$, and let $t_j=\max\dom(R_j^k)$ be the ending time of each path.
			\item On $A\cap B$, let
			$\widetilde W^k=(\widetilde W_1^k,\ldots,\widetilde W_k^k)$
			be given by
			\begin{align*}
				\Gamma(\widetilde W_j^k)(t)
				&=\begin{cases}
					\Gamma(R_j^k)(t),
					&t\in\dom(R_j^k),\\
					\Gamma(W_{j+1})(t),
					&j=1,\ldots,k-1,\quad t\in[t_j,2n],\\
					\Gamma(\gamma)(t),
					&j=k,\quad t\in[t_k,2n].
				\end{cases}
			\end{align*}
		\end{itemize}
		In the following weight comparisons, $\gamma$ omits its initial vertex, so that the joining vertex is counted only once. On $A\cap B$, $\widetilde W^k$ is a disjoint melon
		from $o^{k\rightarrow}$ to $\Lambda_n^{\diag}$, since the tube
		containing $\gamma$ lies strictly to the right of $W_k$.
		Comparing the weights gives
		\begin{align*}
			\|\widetilde W^k\|_M-\|W\|_M
			&\geq\|\gamma\|_M-\|W_1\|_M
			+L_M(o^{k\rightarrow};\widetilde{\mathbf z})
			-L_M(o^{(k-1)\rightarrow};\overline{\mathbf z}).
		\end{align*}
		Since every point of $\overline{\mathbf z}$ is to the left of
		$(r+a,r)$ on $A$, we may apply Lemma~\ref{lemma:adding_right_path_penalty} to conclude that, on $A \cap B$,
		\begin{align}\label{E:weight_diff_lwrbound}
			\|\widetilde W^k\|_M-\|W\|_M
			&\geq\|\gamma\|_M+\mu_k^r(r+b)-\|W_1\|_M.
		\end{align}
		
		Let $c_*>0$ be sufficiently small, depending only on the weight
		distribution, and consider the events
		\begin{align*}
			C&=\left\{\|W_1\|_M
			\leq\mu n-c_*\delta^2\sigma k^{2/3}n^{1/3}\right\},\\
			D&=\left\{\|\gamma\|_M
			\geq\mu(n-r)-vb-\tfrac14c_*\delta^2\sigma k^{2/3}n^{1/3}
			\right\},\\
			E&=\left\{\begin{aligned}
				\mu_k^r(r+b) \geq
				\mu r+vb-\tfrac14c_*\delta^2\sigma k^{2/3}n^{1/3}
			\end{aligned}\right\}.
		\end{align*}
		Thus, on $A\cap B\cap C\cap D\cap E$, \eqref{E:weight_diff_lwrbound} gives
		\begin{align}\label{E:prob_bound}
			\|\widetilde W^k\|_M-\|W\|_M
			&\geq\tfrac12c_*\delta^2\sigma k^{2/3}n^{1/3}.
		\end{align}
		This contradicts the optimality of $W$, and therefore $A \cap B \subset B \cap (C \cap D \cap E)^{c}$. By a union bound,
		\begin{align*}
			\prob (A \cap B) & \leq \prob (B \cap C^c) + \prob (D^c) + \prob(E^c).
		\end{align*}
		Thus it remains to bound the three probabilities on the right-hand side. First, on the event $B$, $W_1$ is a path from $(1, 1)$ to $\Lambda_n^{\diag}$ with transversal fluctuation at least
		$\delta\kappa k^{1/3}n^{2/3}$. Thus, by
		\cite[Theorem~6.5]{basu_interlacing}, choosing $c_*$ sufficiently
		small gives
		\begin{align*}
			\prob(C^c\cap B)\leq ce^{-d\delta^3k}.
		\end{align*}
		
		Now, to bound $\prob(D^c)$, we will construct a path
		$\widetilde\gamma$ which stays in the tube
		$\{(x,y):|x-y-b|\leq\kappa n^{2/3}/2\}$ with high
		probability and whose weight satisfies
		$\|\widetilde\gamma\|_M\geq
		\mu(n-r)-vb-\tfrac14c_*\delta^2\sigma k^{2/3}n^{1/3}$,
		also with high probability.
		
		For $q\in\N$, let
		$t_j=2r+b+2\lfloor(n-r-b/2)j/q\rfloor$ for
		$j=0,\ldots,q$, and let $\gamma_j^q$ be a geodesic from
		$((t_j+b)/2,(t_j-b)/2)$ to
		$((t_{j+1}+b)/2,(t_{j+1}-b)/2)$. Define the path
		$\widetilde\gamma$ by
		\begin{align*}
			\Gamma(\widetilde\gamma)(t)
			&=\Gamma(\gamma_j^q)(t)\quad\textrm{if }t\in[t_j,t_{j+1}],
			\qquad j=0,\ldots,q-1.
		\end{align*}
		Notice that
		\begin{align*}
			\prob\left(\max_t
			|\Gamma(\widetilde\gamma)(t)-b|>\tfrac12\kappa n^{2/3}\right)
			&\leq\sum_{j=0}^{q-1}\prob\left(
			\max_{t\in[t_j,t_{j+1}]}
			|\Gamma(\gamma_j^q)(t)-b|>\tfrac12\kappa n^{2/3}\right)\\
			&\leq cq e^{-dq^2},
		\end{align*}
		where the last inequality follows from
		\cite[Corollary~6.4]{basu_interlacing}. Furthermore,
		\begin{align*}
			\prob\left(\|\widetilde\gamma\|_M
			<\mu(n-r)-vb-\tfrac14c_*\delta^2\sigma k^{2/3}n^{1/3}\right)
			&=\prob\left(\sum_{j=0}^{q-1}
			\left(\|\gamma_j^q\|_M-\mu\frac{t_{j+1}-t_j}{2}\right)
			<-\tfrac14c_*\delta^2\sigma k^{2/3}n^{1/3}\right)\\
			&\leq\sum_{j=0}^{q-1}\prob\left(
			\|\gamma_j^q\|_M<\mu\frac{t_{j+1}-t_j}{2}
			-\frac{c_*\delta^2\sigma k^{2/3}n^{1/3}}{4q}\right)\\
			&\leq cq\exp\left(-\frac{dk^2}{q^2}\right).
		\end{align*}
		In the previous calculation, $\|\gamma_j^q\|_M$ omits the initial vertex, so that the joining vertices are not double counted. Here the last inequality follows from
		\cite[Theorem~A.2]{basu_interlacing}; the omitted initial
		vertices are absorbed using their exponential tails. Setting $q=\lfloor k^{1/2}\rfloor$ shows
		that $\prob(D^c)\leq ce^{-dk}$, since $\gamma$ has at least the weight of
		$\widetilde\gamma$ whenever the latter stays in the tube.
		
		Now it remains to bound $\prob(E^c)$. First, we rewrite the event in terms of the scaled line ensemble $A^r$:
		\begin{align*}
			\prob (E^c) &= \prob \left(  (\frac{r}{n})^{1/3} A^r_k (\frac{b}{\kappa r^{2/3}}) < - \frac{1}{4} c_{*} \delta^2 k^{2/3}  \right). 
		\end{align*}
		Fix $C_0$ sufficiently large, and then take $\epsilon$ sufficiently small depending on $\delta$ and $C_0$. For $k$ sufficiently large and then $n>n_0(k)$, Lemma~\ref{lemma:approx_parabolic_discrete}, with $a=C_0k$, gives
		\begin{align*}
			\prob(E^c)
			&\leq\prob\left(
			A_k^r\left(\frac{b}{\kappa r^{2/3}}   \right)
			+\frac{b^2}{\kappa^2r^{4/3}}<-C_0k^{2/3}\right)
			\leq c e^{-dk}.
		\end{align*}
		Combining these bounds gives $\prob(A)\leq ce^{-dk}$, proving the open case after modifying constants. For the closed square melon, also cut at $x=n-r+b$ and take $\gamma$ from $(r+b,r)$ to $(n-r+b,n-r)$ in the same tube, omitting both joining vertices. Apply the same replacement at the entrance and, after rotation and transposition, at the exit. Reassigning the corner pieces preserves disjointness and gives
		\begin{align*}
			\|\widetilde W^k\|_M-\|W\|_M
			&\geq\|\gamma\|_M-\|W_1\|_M
			+\mu_k^r(r+b)+\widehat\mu_k^{r-b+1}(r+1)-\mathcal O_k(1),
		\end{align*}
		where $\widehat\mu$ is the pattern in the rotated and transposed exit corner. The last term consists of the weights of $\mathcal O(k^2)$ corner vertices and is bounded in probability for fixed $k$. The entrance and exit increments have affine centerings $\mu r+vb$ and $\mu r-vb+\mathcal O(1)$, while $\gamma$ has centering $\mu(n-2r)$. Thus the linear terms cancel. Taking $1/8$ in place of $1/4$ in the events $D,E$ and adding the exit copy of $E$ gives the same positive weight gain; the corner correction is absorbed by increasing $n_0(k)$.
		
		For a rectangular endpoint $(m(n),n)$, the same proof applies with every transverse coordinate centered about $\ell_{(1,1),(m(n),n)}$ and with the cuts and tubes following this chord. The deterministic path replacement is unchanged. The shape and geodesic estimates are uniform as $m(n)/n\to1$, and the varying-direction version of Lemma~\ref{lemma:approx_parabolic_discrete} gives the same bounds at the two cuts. Thus the estimates for $C,D,E$, and hence the conclusion, hold with the same constants after increasing $n_0(k)$.
	\end{proof}

	\subsection{Symmetric Geodesic Melons}\label{subsec:symmetric_geodesic_estimates}
	
	The goal of this section is to obtain a lower bound on the width of geodesic melons in symmetric environments. The proof follows a similar structure to that in the fully iid case. First, we will show that at least one of the two sides of the watermelon must have transversal fluctuations of order $k^{1/3}n^{2/3}$ by a folding argument and a comparison to the iid setting. Next, we apply the same melon-centering argument as in Theorem \ref{thm:discrete_melon_width}. The only change in the argument is in the last step, when bounding the prelimiting line ensemble $A^{n}_k$ from below at a point of order $\mathcal{O}(k^{1/3})$.  In the iid case, this estimate is obtained in Lemma \ref{lemma:approx_parabolic_discrete} using a comparison to the full-space Airy line ensemble.  We obtain the required estimate by directly bounding the weights of geodesic watermelons in symmetric environments.
	
	\begin{remark}
		During the preparation of this manuscript, concentration estimates for the half-space Airy line ensemble were obtained in \cite{HuangYang2026Concentration}. The proofs in this section do not use these estimates, but, given the corresponding line ensemble convergence in the exponential case, their introduction would slightly shorten this section.
	\end{remark}
	
	Throughout this subsection, fix $\rho\in\R$ and let $n\in\N$ be sufficiently large that the parameters below are valid. Use the constants $v,\mu,\sigma,\kappa$ and the scale $\delta_n$ from Subsection~\ref{subsec:scaling_limits}.
	
	Consider a symmetric environment $M^{sym}:\Z^2\to\R_{\geq0}$ satisfying
	\begin{align*}
		M^{sym}(x,y)&=M^{sym}(y,x).
	\end{align*}
	Aside from the weights related by the above symmetry, all other weights are independent and given by one of the following two cases:
	\begin{enumerate}
		\item \textbf{Geometric weights.}
		Fix $p\in(0,1)$ and set
		\begin{align*}
			\alpha_n&=1+\frac{\rho}{\sigma n^{1/3}}.
		\end{align*}
		Then let
		\begin{align*}
			\{M^{sym}(x,y)\}_{x<y}&\stackrel{\mathrm{iid}}{\sim}\Geom(p^2),&
			\{M^{sym}(x,x)\}_{x\in\Z}&\stackrel{\mathrm{iid}}{\sim}\Geom(\alpha_n p).
		\end{align*}
		We write $M^{sym}=M^{sym}_{n,\alpha_n}$, with law $\prob^{sym}_{n,\alpha_n,p}$.
		
		\item \textbf{Exponential weights.}
		Fix $\lambda>0$ and let
		\begin{align*}
			\{M^{sym}(x,y)\}_{x<y}
			&\stackrel{\mathrm{iid}}{\sim}\operatorname{Exp}(\lambda),\\
			\{M^{sym}(x,x)\}_{x\in\Z}
			&\stackrel{\mathrm{iid}}{\sim}\operatorname{Exp}\left(\frac{\lambda}{2}-\frac{\rho}{\sigma n^{1/3}}\right).
		\end{align*}
	\end{enumerate}
	
	In addition, let $\{M_z\}_{z\in\Z^2}$ be an iid environment with the bulk weight distribution, coupled so that $M(x,y)=M^{sym}(x,y)$ for all $x>y$. Consider the one-sided restriction
	\begin{align*}
		U_{+} &= \{(x,y)\in\Z^2:x>y\},
	\end{align*}
	and let $L_M^{U_{+}}$ and $L_{M^{sym}}^{U_{+}}$ denote LPP values when paths are restricted to lie in $U_{+}$.
	
	We first record the following upper bound on geodesic weights in symmetric/half-space environments.
	\begin{lemma}[{\cite[Theorem~3.13]{dauvergne_halfspace}}]\label{lemma:halfspace_geodesic_weight}
		Let $p\leq q$ lie in the same closed half-plane determined by $x=y$, and put $N=q_x-p_x+1$ and $M=q_y-p_y+1$. For each fixed $\rho\in\R$, there exist $c,d,s_0,c_1,n_0>0$ such that, whenever $n\geq n_0$, $n/2\leq N,M\leq2n$ and $s_0\leq s\leq c_1n^{1/3}$,
		\begin{align*}
			\prob\bigl(L_{M^{sym}}(p;q)-v(N+M)>sn^{1/3}\bigr)&\leq ce^{-ds^{3/2}}.
		\end{align*}
		This holds for both weight distributions, uniformly for $\rho$ in compact sets.
	\end{lemma}
	
	\begin{proof}
		Fold into the lower half-space and apply \cite[Theorem~3.13]{dauvergne_halfspace}, using that the bulk shape is at most $v(N+M)$ and the boundary correction is $O(n^{1/3})$. The geometric case follows by a similar argument and is given in Appendix~\ref{app:geom_halfspace_tail}.
	\end{proof}
	
	\begin{lemma}
		\label{lemma:symm_geod_fluctuations}
		Let $a>0$ and $n\in\N$ satisfy $1\leq b:=\lfloor an^{2/3}\rfloor\leq n$, put $r=n-b$, and let $\pi$ be any geodesic in $M^{sym}$ from $(b,1)$ to $(n,n+1-b)$. There exist constants $c,C>0$, depending only on $\rho$ and the weight distribution, so that for all $s>0$,
		\begin{align*}
			\prob\left(
			\max_{t\in\dom(\pi)}\bigl(\Gamma(\pi)(t)-(b-1)\bigr)
			>sr^{2/3}\right)
			&\leq Ce^{-cs^3}.
		\end{align*}
		Furthermore, there exists $a_0>0$ so that for $a\geq a_0$ and $n\geq n_0(a)$,
		\begin{align*}
			\prob\left(\pi\not\subset U_{+}\right)
			&\leq Ce^{-ca^3},\\
			\prob\left(\min_{t\in\dom(\pi)}\Gamma(\pi)(t)\leq\frac{b-1}{2}\right)
			&\leq Ce^{-ca^3}.
		\end{align*}
	\end{lemma}
	
	\begin{proof}
		It suffices to consider $r>0$ and $s<r^{1/3}$, since otherwise the event is empty. Let $M$ be the coupled iid environment above, put $h=\lfloor sr^{2/3}/2\rfloor$, and let $\gamma$ be the rightmost geodesic in $M$ from $(b+h,1)$ to $(n,n+1-b-h)$. Let $A$ be the event
		\begin{align*}
			A&=\left\{\max_{t\in\dom(\gamma)}|\Gamma(\gamma)(t)-(b+h-1)|\leq sr^{2/3}/4\right\}.
		\end{align*}
		Notice that, for $s$ sufficiently large, by Lemma \ref{lemma:iid_geod_fluctuations}, $\prob(A^c)\leq Ce^{-cs^3}$. On the event $A$, $\gamma$ lies in $U_{+}$ and is therefore the rightmost $U_{+}$-restricted geodesic between its endpoints; by Lemmas \ref{lemma:mon_endpts_geod_watermelons} and \ref{lemma:restricted_melons}, it lies to the right of $\pi$ on their common time interval. On the remaining initial and final intervals, $\Gamma(\pi)-(b-1)\leq h$ deterministically. Hence, on $A$,
		\begin{align*}
			\max_{t\in\dom(\pi)}\Gamma(\pi)(t)-(b-1)
			&\leq \frac34sr^{2/3}.
		\end{align*}
		Increasing $C$ to cover the remaining values of $s$ proves the first statement.
		
		For the second statement, put $x=b-1$, $y=\lfloor x/2\rfloor$, and set
		\begin{align*}
			L^{sym}(z)&=L_{M^{sym}}((z+1,1);(n,n-z)),&
			L^{+}(z)&=L_M^{U_{+}}((z+1,1);(n,n-z)).
		\end{align*}
		Let $\gamma$ be the rightmost iid geodesic from $(y+1,1)$ to $(n,n-y)$. For $c_0>0$ sufficiently small, consider the events
		\begin{align*}
			A&=\left\{L^{sym}(x)\geq\mu(n-x)-c_0a^2n^{1/3}\right\},\\
			B&=\left\{\sup_{\substack{\tau:(x+1,1)\to(n,n-x)\\\min_t\Gamma(\tau)(t)\leq3x/4}}\|\tau\|_M
			\leq\mu(n-x)-3c_0a^2n^{1/3}\right\},\\
			C&=\left\{\max_{t\in\dom(\gamma)}|\Gamma(\gamma)(t)-\lfloor x / 2 \rfloor|\leq x/4\right\}.
		\end{align*}
		Using Lemma \ref{lemma:iid_geod_fluctuations} and \cite[Theorems~3.3 and A.2]{basu_interlacing}, for $a\geq a_0$ and $n\geq n_0(a)$, we have
		\begin{align*}
			\prob(A^c\cup B^c\cup C^c)&\leq Ce^{-ca^3}.
		\end{align*}
		On $C$, if $\pi$ reaches the diagonal, planarity implies that $\pi$ and $\gamma$ intersect before and after the diagonal visit. Swap the two paths between their first and last intersections, obtaining a path $\widetilde\pi$ from $(\lfloor x/2 \rfloor +1,1)$ to $(n,n-\lfloor x/2 \rfloor)$ and a path $\tau$ from $(x+1,1)$ to $(n,n-x)$. Then $\tau$ lies in $U_{+}$ and satisfies $\min_t\Gamma(\tau)(t)\leq3x/4$. Hence, on this event,
		\begin{align*}
			L^{sym}(x)+L^{+}(\lfloor x/2 \rfloor)
			&=\|\widetilde\pi\|_{M^{sym}}+\|\tau\|_M
			\leq L^{sym}(\lfloor x/2 \rfloor )+\|\tau\|_M.
		\end{align*}
		Thus, on $A\cap B\cap C$, if $\pi$ reaches the diagonal, then
		\begin{align*}
			L^{sym}(y)-L^{+}(y)
			&\geq L^{sym}(x)-\|\tau\|_M
			\geq2c_0a^2n^{1/3}.
		\end{align*}
		However, Lemma \ref{lemma:halfspace_geodesic_weight} bounds $L^{sym}(y)$ from above, while on the event $C$, $L^{+}(y)=\|\gamma\|_M$, so \cite[Theorem~A.2]{basu_interlacing} bounds $L^{+}(y)$ from below. Applying these bounds at distance $c_0a^2n^{1/3}$ from $\mu(n-y)$ gives
		\begin{align*}
			\prob\left(C\cap\left\{L^{sym}(y)-L^{+}(y)\geq2c_0a^2n^{1/3}\right\}\right)
			&\leq Ce^{-ca^3}.
		\end{align*}
		Combining these estimates proves the diagonal-avoidance bound. By Lemma~\ref{lemma:iid_geod_fluctuations}, except on an event of probability $Ce^{-ca^3}$, the extremal iid geodesics with these endpoints lie strictly to the right of $(b-1)/2$. On this event, they lie in $U_{+}$, and any symmetric optimizer contained in $U_{+}$ is also an iid optimizer. Combining this observation with the diagonal-avoidance bound proves the final assertion.
		
	\end{proof}
	
	For $x\geq0$, define the following melon weights:
	\begin{align*}
		X_{n,k}^{+}(x) &= L_M^{U_{+}}\left((2, 1)^{k\searrow};(n+\lfloor xn^{2/3}\rfloor,n)^{k\searrow}\right),\\
		X_{n,k}^{sym}(x) &= L_{M^{sym}}\left((1,1)^{k\searrow};(n+\lfloor xn^{2/3}\rfloor,n)^{k\searrow}\right),\\
		X_{n,k}(x) &= L_M\left((1,1)^{k\searrow};(n+\lfloor xn^{2/3}\rfloor,n)^{k\searrow}\right).
	\end{align*}
	When $\lfloor xn^{2/3}\rfloor=0$, the terminal vertex $(n,n)$ is allowed in $X_{n,k}^{+}(x)$ but its weight is omitted; every other vertex must lie in $U_+$. The argument from \cite[Theorem~3.1]{basu_interlacing} provides a lower bound on $X_{n,k}^{+}(x)$.
	
	\begin{lemma}\label{lemma:onesided_melon_lwrbound}
		There exist constants $c,d,C>0$ so that for $k\in\N$, $0\leq x\leq k^{1/3}$ and $n>n_0(k)$,
		\begin{align*}
			\prob\left(X_{n,k}^{+}(x)\leq\mu nk+vk\lfloor xn^{2/3}\rfloor-Ckx^2n^{1/3}-Ck^{5/3}n^{1/3}\right)&\leq ce^{-dk^2}.
		\end{align*}
	\end{lemma}
	
	\begin{proof}
		\cite[Theorem~3.1]{basu_interlacing} shows that, with probability greater than $1-ce^{-dk^2}$, there exists a disjoint set of $k$ paths starting near $(1,1)$ and ending near $(n,n)$ whose total weight is at least $\mu nk-Ck^{5/3}n^{1/3}$. In their construction, each path follows a sequence of narrow corridors defined on a time interval $[a k^{2/3}n^{1/3},2n-a k^{2/3}n^{1/3}]$, for some constant $a>0$, where time is measured by $x+y$ for a lattice point $(x,y)\in\Z^2$. The corridors spread apart near the starting point, remain separated in the middle, and come together near the endpoint.
		
		We apply this construction with $4k$ paths and retain the rightmost $k$ paths. The estimates in \cite[Section~8.4, equations~(34)--(35)]{basu_interlacing}, with the sums restricted to these $k$ paths, give the same total-weight lower bound after adjusting constants. Now shear the corridors so that they end near $(n-k+1+\lfloor xn^{2/3}\rfloor,n-k)$. Since $x\leq k^{1/3}$, for a corridor of longitudinal length $r\lesssim n/k$, the shear of each corridor is at most $Cxn^{-1/3}r\leq Cr^{2/3}$. Hence, all the hypotheses of \cite[Proposition~3.7]{basu_interlacing} hold uniformly. Summing the resulting quadratic penalties as in \cite[equation~(30)]{basu_interlacing} and applying the same concentration argument, we find that, for $n>n_0(k)$, the rightmost $k$ paths have total weight greater than
		\begin{align*}
			\mu nk+vk\lfloor xn^{2/3}\rfloor-Ckx^2n^{1/3}-Ck^{5/3}n^{1/3}
		\end{align*}
		with the same probability bound. Here the longitudinal scale is $n+\lfloor xn^{2/3}\rfloor/2+\mathcal O(k)$, which gives the additional linear term up to an $\mathcal O(k^2)$ correction.
		
		By \cite[equations~(24)--(28)]{basu_interlacing}, the rightmost $k$ tubes lie in $U_{+}$ on this time interval. Since the direction of the shear is nonnegative, this property continues to hold for the sheared corridors. Connecting these paths to the endpoints $(2, 1)^{k \searrow}$ and $(n + \lfloor  x n^{2/3} \rfloor , n )^{k\searrow}$ only involves $\mathcal{O}(k^{5/3} n^{1/3})$ lattice points, as there are only $\mathcal{O}(k^{2/3} n^{1/3})$ lattice points to be added to each of the $k$ paths. Since the weights are nonnegative, this only induces a penalty of at most $\mathcal O(k^{5/3}n^{1/3})$, which may be absorbed by increasing $C$. These connections stay in $U_+$, apart from the permitted zero-weight terminal vertex when $\lfloor xn^{2/3}\rfloor=0$.
	\end{proof}
	
	The next lemma relates $M^{sym}$ to $M$ via a simple folding observation.
	
	\begin{lemma}\label{lemma:symmetric_folding}
		Let $k\geq2$, and let $W$ be a disjoint $k$-optimizer in $M^{sym}$ with starting points on $\Lambda_0^{\diag} = \{ (x , y) \in \Z^2 \, : \, x + y = 1 \textrm{ and } x \geq y\}$ and ending points on $\Lambda_n^{\diag} = \{ (x, y) \in \Z^2 \, : \, x + y = n + 1 \textrm{ and } x \geq y\}$. Write $\mathbf p,\mathbf q$ for the corresponding starting and ending points of $W$. 
		\begin{enumerate}
			\item If $k$ is odd, there exist two families $Y^1,Y^2$, each consisting of $\lfloor k/2\rfloor$ disjoint upright paths in $U_{+}$, and an upright path $\gamma$ in $\{(a,b)\in\Z^2:a\geq b\}$. Together, their starting points form $\mathbf p$ and their ending points form $\mathbf q$, and
			\begin{align*}
				\|W\|_{M^{sym}}&=\|Y^1\|_M+\|Y^2\|_M+\|\gamma\|_{M^{sym}}.
			\end{align*}
			\item If $k$ is even, the same statement holds except that now $Y^2$ has $k/2 -  1$ paths.
			
		\end{enumerate}
		Furthermore, in both cases,
		\begin{align*}
			\max_{i = 1, \ldots, k} |\Gamma(W_i)(t)|
			&=\max_{s=1,2}\max_{1\leq i\leq |Y^s|}\Gamma(Y^s_i)(t), \qquad t\in\dom(W_1).
		\end{align*}
	\end{lemma}

	\begin{proof}
		Fold each path of $W$ over the diagonal $x = y$ by setting
		\begin{align*}
			\Gamma(\tilde{W}_i)(t)&=\max\bigl(\Gamma(W_i)(t),-\Gamma(W_i)(t)\bigr).
		\end{align*}
		First assume that $k$ is odd. Now $\tilde{W}$ is a collection of $k$ paths which may intersect at certain points. However, since $W$ is a disjoint set of paths, any off-diagonal vertex $(x,y)$ with $x>y$ may be occupied by $\tilde{W}$ at most twice, while any diagonal vertex $(x,x)$ is occupied at most once.
		
		For each $t$ in the common time domain of the paths, let $(\sigma_1(t),\ldots,\sigma_k(t))$ be the order statistics of $$
		(\Gamma(\tilde{W}_1)(t),\ldots,\Gamma(\tilde{W}_k)(t))$$
		in increasing order. We may now define $\gamma , Y^1,Y^2$ on the time slice $t$ by setting
		\begin{align*}
			\Gamma(\gamma)(t) &= \sigma_1(t) ,  & 
			\Gamma(Y^1_i)(t)&=\sigma_{2i}(t),\quad i=1,\ldots,\lfloor k/2 \rfloor , \qquad 
			\Gamma(Y^2_i)(t)=\sigma_{2i + 1}(t),\quad i=1,\ldots,\lfloor k/2 \rfloor.
		\end{align*}
		Since each vertex is occupied at most twice, it follows that $Y^1$ and $Y^2$ are two sets of $\lfloor k/2\rfloor$ disjoint upright paths. Furthermore, the union of their occupied vertices, counted with multiplicity, matches that of $\tilde{W}$. Since the diagonal vertices may be occupied at most once, these vertices may only be reached by $\gamma$. The weight identity follows from the symmetry of $M^{sym}$ and the agreement of $M$ and $M^{sym}$ on $U_{+}$. This proves the odd case. The even case is the same except that $Y^2$ contains one fewer path. The final identity follows since folding and reordering preserve the maximum absolute fluctuation at each time; the maximum over an empty family is $-\infty$.
	\end{proof}
	
	The previous lemmas allow us to obtain the following crude upper bound on $X_{n, k}^{sym}$. 
	
	\begin{lemma} \label{lemma:symm_melon_crude_uppbnd}
		There exist constants $c,d,t_0,c_1>0$ so that for $k\in\N$, $0\leq x\leq k^{1/3}$, $n\geq n_0(k)$ and $t_0\leq t\leq c_1k^{-2/3}n^{1/3}$,
		\begin{align*}
			\prob\left(X_{n,k}^{sym}(x)-\mu nk-vk\lfloor xn^{2/3}\rfloor>vkx^2n^{1/3}+tk^{5/3}n^{1/3}\right)&\leq ce^{-dt^{3/2}k}.
		\end{align*}
	\end{lemma}
	
	\begin{proof}
		Write $a=\lfloor xn^{2/3}\rfloor$ and set $p=(2-k,2-k)$ and $q=(n+a+k-1,n)$. Folding as in Lemma \ref{lemma:symmetric_folding} and extending the paths to these endpoints, we have that
		\begin{align*}
			X_{n,k}^{sym}(x)&\leq(k-1)L_M(p;q)+L_{M^{sym}}(p;q).
		\end{align*}
		Both single-path values have affine centering $\mu n+va+\mathcal O(k)$. Applying \cite[Theorem~A.2]{basu_interlacing} to the $L_M$ term and Lemma \ref{lemma:halfspace_geodesic_weight} to the $L_{M^{sym}}$ term, with $s=\tfrac12tk^{2/3}$, and absorbing the $\mathcal O(k^2)$ correction by increasing $n_0(k)$ completes the proof.
	\end{proof}
	
	We now combine our estimates on the melon weights to obtain the following estimate on their differences.
	
	\begin{lemma} \label{lemma:sym_airpt_lwrbnd}
		Suppose $x\in[0,R]$ for some $R>0$. Let $a=\lfloor xn^{2/3}\rfloor$ and, for $k\in\N$, define
		\begin{align*}
			Y^{sym}_{n,k}(x)
			&=L_{M^{sym}}\bigl((1,1)^{k\rightarrow};(n+a,n)^{k\leftarrow}\bigr)\\
			&\qquad-L_{M^{sym}}\bigl((1,1)^{(k-1)\rightarrow};(n+a,n)^{(k-1)\leftarrow}\bigr).
		\end{align*}
		There exist constants $C,c,d>0$, depending only on $\rho$ and the weight distribution, so that for all $n\geq n_0(k,R)$ and $x \leq k^{1/3}$,
		\begin{align*}
			\prob\left(Y^{sym}_{n,k}(x)<\mu n+va-C(k^{2/3}+x^2)n^{1/3}\right)&\leq ce^{-dk}.
		\end{align*}
	\end{lemma}
	
	\begin{proof}
		The path-switching argument from \cite[Proposition~2.7]{basu_interlacing} shows that the increments are decreasing,
		\begin{align*}
			Y^{sym}_{n,k}(x)&\geq Y^{sym}_{n,k+1}(x).
		\end{align*}
		Hence,
		\begin{align}\label{E:Y_upperbound}
			&\prob\left(Y^{sym}_{n,k}(x)<\mu n+va-C(k^{2/3}+x^2)n^{1/3}\right)\notag\\
			&\qquad\leq\prob\left(\sum_{i=k+1}^{2k}Y^{sym}_{n,i}(x)<k(\mu n+va)-C(k^{5/3}+kx^2)n^{1/3}\right).
		\end{align}
		Let $Z_{n,k}(x)=L_{M^{sym}}\bigl((1,1)^{k\rightarrow};(n+a,n)^{k\leftarrow}\bigr)$. Then $\sum_{i=k+1}^{2k}Y^{sym}_{n,i}(x)=Z_{n,2k}(x)-Z_{n,k}(x)$. Hence, by a union bound, the probability on the right-hand side of \eqref{E:Y_upperbound} is bounded above by
		\begin{align*}
			&\prob\left(Z_{n,2k}(x)<2k(\mu n+va)-\tfrac12C(k^{5/3}+kx^2)n^{1/3}\right)\\
			&\qquad+\prob\left(Z_{n,k}(x)>k(\mu n+va)+\tfrac12C(k^{5/3}+kx^2)n^{1/3}\right).
		\end{align*}
		The corridor construction of Lemma~\ref{lemma:onesided_melon_lwrbound} also gives the first bound for $Z_{n,2k}(x)$ as switching from diagonal or horizontal endpoints only affects $\mathcal O(k^2)$ corner vertices. Applying the folding comparison in Lemma~\ref{lemma:symm_melon_crude_uppbnd} to the second term gives the required bound for $C$ sufficiently large. 
	\end{proof}
	
	We are finally ready to bound the width of our symmetric melons.
	
	\begin{lemma}
		\label{lemma:geod_centering_symm}
		Let $W^{n,k}$ be any disjoint $k$-optimizer in $M^{sym}$ from $(1,1)^{k\rightarrow}$ to $(n,n)^{k\downarrow}$. There exist constants $\delta,c,d>0$, depending only on $\rho$ and the weight distribution, so that for $k\in\N$ and $n\geq n_0(k)$,
		\begin{align*}
			\prob\left(\max_{t\in\dom(W_k^{n,k})}\Gamma(W_k^{n,k})(t)\leq\delta k^{1/3}n^{2/3}\right)&\leq ce^{-dk}.
		\end{align*}
	\end{lemma}
	
	\begin{proof}
		It suffices to consider the case where $W=W^{n,k}$ is the leftmost disjoint optimizer and $k$ is sufficiently large. First, fix $\delta>0$ and $\epsilon\in(0,1/4)$, to be determined later, and define the events
		\begin{align*}
			A&=\left\{\max_{t\in\dom(W_k)}\Gamma(W_k)(t)\leq\tfrac14\epsilon\delta\kappa k^{1/3}n^{2/3}\right\},\\
			B&=\left\{\min_{t\in\dom(W_1)}\Gamma(W_1)(t)\leq-\delta\kappa k^{1/3}n^{2/3}\right\}.
		\end{align*}
		First, we will bound $\prob(A\cap B^c)$. By the construction in Lemma \ref{lemma:onesided_melon_lwrbound}, with endpoint connections, and a union bound,
		\begin{align*}
			\prob(A\cap B^c)&\leq\prob\left(A\cap B^c\cap\{\|W\|_{M^{sym}}\geq\mu nk-Ck^{5/3}n^{1/3}\}\right)+ce^{-dk}.
		\end{align*}
		On the event inside this probability, apply the folding construction from Lemma \ref{lemma:symmetric_folding} after cutting every path at the common time slices $x+y=k+1$ and $x+y=2n-k+1$. Lemma \ref{lemma:halfspace_geodesic_weight} bounds the one path carrying diagonal weights. Hence, except on an event of probability $ce^{-dk}$, one of the remaining families in $M$ consists of $j = \lfloor k / 2 \rfloor$ (or $j = \lfloor k / 2 \rfloor  - 1$) disjoint paths $Y=(Y_1,\ldots,Y_j)$ satisfying
		\begin{align*}
			0\leq\min_t\Gamma(Y_1)(t)\leq\max_t\Gamma(Y_j)(t)&\leq\delta\kappa k^{1/3}n^{2/3},\\
			\|Y\|_M&\geq\mu nj-Cj^{5/3}n^{1/3}.
		\end{align*}
		The entrance and exit pieces contain only $\mathcal O(k^2)$ vertices, whose weights are absorbed by increasing $n_0(k)$. For $\delta$ sufficiently small, Lemma~\ref{lemma:thin_strip} bounds the probability of such a high-weight, narrow family by $ce^{-dk}$. Hence, $\prob(A\cap B^c)\leq ce^{-dk}$.
		
		Now the bound on $\prob(A\cap B)$ follows by the same argument as in the closed case of Theorem \ref{thm:discrete_melon_width}. Let $r=\lfloor\epsilon n\rfloor$ be as in that proof, and make cuts at $y=r$ and $x=n-r+b$. The curve $\gamma$ stays in $U_{+}$, so the estimate for the event $D$ is unchanged. Consider the reflection of $W$ across the diagonal, with its endpoint pieces reassigned,
		\begin{align*}
			\Gamma(\tilde{W}_i)(t)
			&=\begin{cases}
				2i-t, & t\in[i+1,k+1],\\
				-\Gamma(W_{k-i+1})(t), & t\in[k+1,2n-k+1],\\
				t-2(n+1-i), & t\in[2n-k+1,2n-i+1].
			\end{cases}
		\end{align*}
		Notice that, due to the symmetry of $M^{sym}$, $\tilde{W}$ is another disjoint optimizer with the same endpoints as $W$. Since $W$ is the leftmost disjoint optimizer, disjointness and reflection give
		\begin{align*}
			\Gamma(W_1)(t)<\Gamma(W_k)(t),\qquad \Gamma(W_1)(t)\leq-\Gamma(W_k)(t),\qquad t\in[k+1,2n-k+1].
		\end{align*}
		Thus $W_1$ stays strictly to the left of the diagonal, except possibly at its first and last $k$ vertices. Hence, the bound on $\prob(C^c\cap B)$ is also unchanged after absorbing these endpoint weights.
		
		The argument for the event $E$ is exactly the same as in Theorem \ref{thm:discrete_melon_width} except that now we use Lemma \ref{lemma:sym_airpt_lwrbnd} to obtain the bound
		\begin{align*}
			\prob\left(\mu_k^r(r+b)<\mu r+vb-Ck^{2/3}r^{1/3}-C\frac{b^2}{r}\right)&\leq ce^{-dk}.
		\end{align*}
	\end{proof}
	
	We conclide this subsection with an upper bound for melons with endpoints shifted to the right.
	
	\begin{lemma}\label{lemma:geod_upper_symm}
		Fix $a\geq0$ and an integer $h\in[[0,\lfloor an^{2/3}\rfloor]]$. Let $W^{n,k}$ be any disjoint $k$-optimizer in $M^{sym}$ from $(h+1,1)^{k\rightarrow}$ to $(n,n-h)^{k\downarrow}$. There exist constants $c,d,D>0$, depending only on $\rho$ and the weight distribution, so that for $1\leq k\leq j$ and $n\geq n_0(a,j)$,
		\begin{align*}
			\prob\left(\max_{t\in\dom(W_k^{n,k})}\Gamma(W_k^{n,k})(t)>h+D j^{1/3}n^{2/3}\right)&\leq ce^{-dj}.
		\end{align*}
	\end{lemma}
	
	\begin{proof}
		Let $A$ be the upper-width constant in \cite[Theorem~I(2a)]{basu_interlacing}, put $b=h+\lceil2A j^{1/3}n^{2/3}\rceil$, and let $V$ be the rightmost disjoint $k$-optimizer in the coupled iid environment from $(b+1,1)^{k\rightarrow}$ to $(n,n-b)^{k\downarrow}$. By \cite[Theorem~I(2a) and Proposition~2.6]{basu_interlacing}, applied after translation to the square of side $n-b$, except on an event of probability $ce^{-dj}$,
		\begin{align*}
			\max_{1\leq i\leq k}\sup_{t\in\dom(V_i)}|\Gamma(V_i)(t)-b|
			&\leq A j^{1/3}n^{2/3}.
		\end{align*}
		On this event, $V$ lies in $U_{+}$ and is therefore the rightmost $U_{+}$-restricted optimizer for $M^{sym}$ with its endpoints. Lemmas~\ref{lemma:mon_endpts_geod_watermelons} and \ref{lemma:restricted_melons} imply that $W_k^{n,k}$ lies to the left of $V_k$ on their common time interval. On the remaining initial and final intervals, $\Gamma(W_k^{n,k})\leq b+k-1$ deterministically. Increasing $D$ gives the upper bound.
	\end{proof}

	\subsection{Persymmetric Geodesic Melons}\label{subsec:persymmetric_geodesic_estimates}
	
	In this section, we will bound the widths of geodesic melons in persymmetric environments. Let $M^{ps}=M_n^{ps}: [[1,n]]^2\to\R_{\geq0}$ satisfy
	\begin{align*}
		M^{ps}(x,y)&=M^{ps}(n+1-y,n+1-x).
	\end{align*}
	All weights not related by the above symmetry are independent and given by one of the following two cases:
	\begin{enumerate}
		\item \textbf{Geometric weights.}
		Fix $p\in(0,1)$ and let
		\begin{align*}
			\{M^{ps}(x,y)\}_{x+y<n+1}&\stackrel{\mathrm{iid}}{\sim}\Geom(p^2),\\
			\{M^{ps}(x,n+1-x)\}_{x=1}^{n}&\stackrel{\mathrm{iid}}{\sim}\Geom( p).
		\end{align*}
		\item \textbf{Exponential weights.}
		Fix a rate $\lambda>0$, and let
		\begin{align*}
			\{M^{ps}(x,y)\}_{x+y<n+1}&\stackrel{\mathrm{iid}}{\sim}\operatorname{Exp}(\lambda),\\
			\{M^{ps}(x,n+1-x)\}_{x=1}^{n}&\stackrel{\mathrm{iid}}{\sim}\operatorname{Exp}(\lambda/2).
		\end{align*}
	\end{enumerate}
	
	The proof follows from the open-melon estimates of Theorem \ref{thm:discrete_melon_width}. However, an extra step is required due to the different weight distribution along the anti-diagonal. As each upright path crosses the anti-diagonal only once, the anti-diagonal contribution is negligible on the $n^{1/3}$ scale for fixed $k$.
	
	The first lemma compares point-to-point melon weights in persymmetric environments with point-to-line melon weights on each half. Define the anti-diagonal and the line immediately below it by
	\begin{align*}
		\Lambda_n&=\{(x,y)\in[[1,n]]^2:x+y=n+1\},\\
		\Lambda_n^{\diag}&=\{(x,y)\in[[1,n]]^2:x+y=n\}.
	\end{align*}
	Furthermore, define the lower-left triangle
	\begin{align*}
		V_-&=\{(x,y)\in[[1,n]]^2:x+y\leq n\},
	\end{align*}
	on which the weights are iid with the bulk distribution. 
	
	\begin{lemma}\label{lemma:persymmetric_folding}
		Let $\bx\in[[1,n-1]]^k_{<}$. Then
		\begin{align*}
			2L_{M^{ps}}\bigl((\bx,1);\Lambda_n^{\diag}\bigr)
			&\leq L_{M^{ps}}\bigl((\bx,1);(n,n+1-\bx)\bigr)\\
			&\leq 2L_{M^{ps}}\bigl((\bx,1);\Lambda_n^{\diag}\bigr)
			+k\max_{z\in\Lambda_n}M^{ps}(z).
		\end{align*}
	\end{lemma}
	
	\begin{proof}
		For the upper bound, split the paths at $\Lambda_n$, remove their anti-diagonal vertices, and reflect the upper half. For the lower bound, extend an optimizer to $\Lambda_n^{\diag}$ by one right step per path and concatenate it with its reflection.
	\end{proof}
	
	From the above reflection, we can obtain the corresponding melon-width bound for persymmetric environments.
	
	\begin{lemma}\label{lemma:geod_centering_ps}
		Let $W^k$ be any disjoint $k$-optimizer in $M_n^{ps}$ from $(1,1)^{k\rightarrow}$ to $(n,n)^{k\downarrow}$. There exist constants $\delta,c,d>0$, depending only on the weight parameters, so that for $k\in\N$ and $n\geq n_0(k)$,
		\begin{align*}
			\prob\left(\max_{t\in\dom(W_k^k)}\Gamma(W_k^k)(t)
			\leq\delta k^{1/3}n^{2/3}\right)&\leq ce^{-dk}.
		\end{align*}
	\end{lemma}
	
	\begin{proof}
		Let $W^k$ be a disjoint $k$-tuple of paths from $(1,1)^{k\rightarrow}$ to $(n,n)^{k\downarrow}$ satisfying
		\begin{align}\label{E:persymm_low_right}
			\max_{t\in\dom(W_k^k)}\Gamma(W_k^k)(t)&\leq\delta k^{1/3}n^{2/3}.
		\end{align}
		
		Split $W^k$ at $\Lambda_n$, remove the anti-diagonal vertices, and reflect the upper half. Let $\tilde W^k$ be the heavier of the resulting two point-to-line families ending on $\Lambda_n^{\diag}$. Since reflection preserves the transverse coordinate, its rightmost path also stays to the left of $\delta k^{1/3}n^{2/3}$.
		
		Although Theorem~\ref{thm:discrete_melon_width} is stated for optimizers, its point-to-line proof gives the following comparison for arbitrary tuples. For $\delta$ sufficiently small, with probability at least $1-ce^{-dk}$, every such $\tilde W^k$ admits a disjoint $k$-tuple $W'$ from $(1,1)^{k\rightarrow}$ to $\Lambda_n^{\diag}$ satisfying
		\begin{align*}
			\|W'\|_{M^{ps}}-\|\tilde W^k\|_{M^{ps}}&\geq a k^{2/3}n^{1/3},
		\end{align*}
		for some $a>0$. If the leftmost path makes the excursion in the proof of Theorem~\ref{thm:discrete_melon_width}, the competitor in \eqref{E:prob_bound} gives this gain. Otherwise all paths lie in a narrow strip, and the argument of Lemma~\ref{lemma:thin_strip} with the open melon bounds of \cite[Theorem~III]{basu_interlacing} gives a deficit of at least $a k^{5/3}n^{1/3}$ from the open optimum. Since the anti-diagonal weights have exponential tails, after increasing $n_0(k)$, we have $k\max_{z\in\Lambda_n}M^{ps}(z)\leq Ck\log n$ with probability at least $1-ce^{-dk}$. For $n\geq n_0(k)$, this is smaller than $2ak^{2/3}n^{1/3}$. Extending $W'$ by one right step per path and concatenating it with its reflection therefore gives a melon of weight at least
		\begin{align*}
			2\|W'\|_{M^{ps}}
			&>2\|\tilde W^k\|_{M^{ps}}+k\max_{z\in\Lambda_n}M^{ps}(z)
			\geq\|W^k\|_{M^{ps}}.
		\end{align*}
		Hence, by a union bound, with probability at least $1-ce^{-dk}$, no disjoint optimizer from $(1,1)^{k\rightarrow}$ to $(n,n)^{k\downarrow}$ can satisfy \eqref{E:persymm_low_right}.
	\end{proof}
	
	\begin{lemma}\label{lemma:geod_upper_ps}
		Fix $a\geq0$ and an integer $h\in[[0,\lfloor an^{2/3}\rfloor]]$. Let $W^k$ be any disjoint $k$-optimizer in $M_n^{ps}$ from $(h+1,1)^{k\rightarrow}$ to $(n,n-h)^{k\downarrow}$. There exist constants $c,d,D>0$, depending only on the weight parameters, so that for $1\leq k\leq j$ and $n\geq n_0(a,j)$,
		\begin{align*}
			\prob\left(\max_{t\in\dom(W_k^k)}\Gamma(W_k^k)(t)
			>h+D j^{1/3}n^{2/3}\right)&\leq ce^{-dj}.
		\end{align*}
	\end{lemma}
	
	\begin{proof}
		Reduce to $h=0$ and $j=k$ by translation and interlacing, fold as in Lemma~\ref{lemma:persymmetric_folding}, and write $F_\ell$ for the optimal open $\ell$-melon weight on either half. The increment argument in \cite[Propositions~2.7 and 10.1]{basu_interlacing}, with the open weight bounds of their Theorem~III and equation~(44), together with their Theorem~6.5 (see equation~(47)), shows by deleting the rightmost path that every sufficiently wide $k$-family has weight at most $F_k-ck^{2/3}n^{1/3}$, except on an event of probability $ce^{-dk}$. Applying this to the wide folded half and bounding the other by $F_k$ gives total weight at most $2F_k-ck^{2/3}n^{1/3}+\mathcal O_k(\log n)<2F_k$, contradicting optimality by comparison with the reflected competitor.
	\end{proof}
	
	We end this section with a bound on the transversal fluctuations of persymmetric geodesics.

	\begin{lemma}\label{lemma:ps_geod_trans_fluct}
		Fix $x,y\geq0$, and let $\gamma_n$ be any geodesic in $M_n^{ps}$ from
		\begin{align*}
			p_n&=(1+\lfloor2xn^{2/3}\rfloor,1)
			\quad\text{to}\quad q_n=(n,n-\lfloor2yn^{2/3}\rfloor).
		\end{align*}
		There exist $c,C,s_0,n_0>0$, depending only on $x,y$ and the weight distribution, such that, for $n\geq n_0$ and $s\geq s_0$,
		\begin{equation}\label{eq:ps_geod_fluct_tight}
			\prob\left(\max_{t\in\dom(\gamma_n)}
			|\Gamma(\gamma_n)(t)-\ell_{p_n,q_n}(t)|>sn^{2/3}\right)\leq Ce^{-cs^3}.
		\end{equation}
		For endpoints $(h+1,1)$ and $(n,n-h)$, translation by $(-h,0)$ gives the same bound with $n$ replaced by $n-h$ and the constants from the case $x=y=0$.
	\end{lemma}
	
	\begin{proof}
		Cut at $\Lambda_n$ and reflect the upper half. The shape estimates in \cite[Theorem~6.5, Proposition~3.6, and Theorem~A.2]{basu_interlacing} give a penalty of order $s^2n^{1/3}$ relative to a competitor through a fixed central cut point, except with probability $Ce^{-cs^3}$; the $O(\log n)$ maximum anti-diagonal weight, whose exponential tail is absorbed into this error, cannot offset this penalty.
	\end{proof}

	\section{Convergence to the Extended Airy Sheet Using Geodesic Watermelons}\label{sec:extended_sheet_convergence}
	
	In this section, we use the geodesic watermelon estimates from Section \ref{sec:geodesic_watermelons} to prove convergence to the extended Airy sheet. Let $M=(M_z)_{z\in\Z^2}$ be an iid environment with weights $\Geom(p^2)$, for $p\in(0,1)$, or $\exp(\lambda)$, for $\lambda>0$. Use the constants $v,\mu,\sigma,\kappa$ and the scale $\delta_n$ from Subsection~\ref{subsec:scaling_limits}. The horizontal derivative of the shape function is
	\begin{align*}
		\partial_1g(m,n)&=\begin{cases}
			\dfrac{p^2+p\sqrt{n/m}}{1-p^2},&\text{for geometric weights},\\[1ex]
			\dfrac{1+\sqrt{n/m}}{\lambda},&\text{for exponential weights}.
		\end{cases}
	\end{align*}
	For $z\in\R$, define the horizontal, corner, diagonal and vertical boundary maps by
	\begin{align*}
		p_n^{\hor}(z)&=(1+\lfloor z\rfloor,1),&
		q_{n,m}^{\hor}(z)&=(m+\lfloor z\rfloor,n),\\
		p_n^{\bent}(z)&=
		\begin{cases}
			(1+\lfloor z\rfloor,1),&z\geq0,\\
			(1,1-\lfloor z\rfloor),&z<0,
		\end{cases}&
		q_{n,m}^{\bent}(z)&=
		\begin{cases}
			(m,n-\lfloor z\rfloor),&z\geq0,\\
			(m+\lfloor z\rfloor,n),&z<0,
		\end{cases}\\
		p_n^{\diag}(z)&=\left(1+\left\lfloor\frac z2\right\rfloor,1-\left\lfloor\frac z2\right\rfloor\right),&
		q_{n,m}^{\diag}(z)&=\left(m+\left\lfloor\frac z2\right\rfloor,n-\left\lfloor\frac z2\right\rfloor\right),\\
		p_n^{\mathrm{ver}}(z)&=(1,1-\lfloor z\rfloor),&
		q_{n,m}^{\mathrm{ver}}(z)&=(m,n-\lfloor z\rfloor).
	\end{align*}
	For repeated coordinates $z^k=(z,\ldots,z)$, use the cluster notation of Definition~\ref{defn:LPP_Partn} and set
	\begin{align*}
		p_n^{\hor}(z^k)&=p_n^{\hor}(z)^{k\rightarrow},&
		q_{n,m}^{\hor}(z^k)&=q_{n,m}^{\hor}(z)^{k\rightarrow},\\
		p_n^{\bent}(z^k)&=
		\begin{cases}
			p_n^{\bent}(z)^{k\rightarrow},&z\geq0,\\
			p_n^{\bent}(z)^{k\uparrow},&z<0,
		\end{cases}&
		q_{n,m}^{\bent}(z^k)&=
		\begin{cases}
			q_{n,m}^{\bent}(z)^{k\downarrow},&z\geq0,\\
			q_{n,m}^{\bent}(z)^{k\leftarrow},&z<0,
		\end{cases}\\
		p_n^{\diag}(z^k)&=p_n^{\diag}(z)^{k\searrow},&
		q_{n,m}^{\diag}(z^k)&=q_{n,m}^{\diag}(z)^{k\searrow},\\
		p_n^{\mathrm{ver}}(z^k)&=p_n^{\mathrm{ver}}(z)^{k\downarrow},&
		q_{n,m}^{\mathrm{ver}}(z^k)&=q_{n,m}^{\mathrm{ver}}(z)^{k\downarrow}.
	\end{align*}
	
	For any of these maps and an ordered tuple $\mathbf z=(z_1^{\ell_1},\ldots,z_r^{\ell_r})\in\R^k_{\leq}$, where $z_1<\cdots<z_r$ and $\sum_j\ell_j=k$, concatenate the clusters:
	\begin{align}
		p_n^\diamond(\mathbf z)&=\bigl(p_n^\diamond(z_1^{\ell_1}),\ldots,p_n^\diamond(z_r^{\ell_r})\bigr), \label{E:input_bdary}\\
		q_{n,m}^\diamond(\mathbf z)&=\bigl(q_{n,m}^\diamond(z_1^{\ell_1}),\ldots,q_{n,m}^\diamond(z_r^{\ell_r})\bigr). \label{E:exist_bdary}
	\end{align}
	Resolve overlaps by moving points only as far as necessary to the right for horizontal maps, down for vertical maps, and southeast for diagonal maps. For corner maps, resolve overlaps in $p_n^{\bent}$ by moving overlapping points to the right for $z\geq0$ and upwards for $z<0$, and in $q_{n,m}^{\bent}$ by moving them downwards for $z\geq0$ and to the left for $z<0$. If $\mathbf z$ contains both negative and nonnegative coordinates, move each endpoint a further $k$ steps in its respective direction. This ensures that endpoint clusters do not straddle the corner, which could otherwise lead to inadmissible endpoint pairs. When $m=n$, write $q_n^\diamond=q_{n,n}^\diamond$.
	
	The following theorem shows that the extended geometric/exponential sheets converge to the extended Airy sheet and is the main result of the section.
	
	\begin{thm}\label{thm:ESheet_hor_boundary}
		Let $m=m(n)\in\N$ satisfy $m/n\to1$. For each choice of $p_n$ and $q_{n,m}$ from the horizontal, corner, diagonal and vertical boundary maps above, write $p_{n,j}$ and $q_{n,m,j}$ for their coordinate functions. For $k\geq1$ and $\mathbf x,\mathbf y\in\R^k_{\leq}$, define
		\begin{align*}
			S_n^{p,q}(\mathbf x,\mathbf y)
			&=\frac{1}{\sigma n^{1/3}}\Biggl[L_M\bigl(p_n(\delta_n^{-1}\mathbf x);q_{n,m}(\delta_n^{-1}\mathbf y)\bigr)\\
			&\qquad-\sum_{i=1}^k\sum_{j=1}^2\partial_jg(m,n)\Bigl(q_{n,m,j}(\delta_n^{-1}y_i)
			-p_{n,j}(\delta_n^{-1}x_i)+1\Bigr)\Biggr].
		\end{align*}
		Construct all these fields from the same environment $M$. Jointly over all choices of boundary maps $p_n,q_{n,m}$,
		\begin{align*}
			S_n^{p,q}&\Rightarrow\mathcal S
		\end{align*}
		in the topology of uniform convergence on compact sets. Here $\mathcal S(\mathbf x,\mathbf y)=\mathcal L(\mathbf x,0;\mathbf y,1)$.
	\end{thm}

	The analogue of Theorem~\ref{thm:ESheet_hor_boundary} for Brownian LPP is proven in \cite{Syed_DtM} and \cite{dauvergne2021disjoint}. Our proof will closely follow that of \cite[Theorem~4.1]{Syed_DtM} with one key simplification: control of the turnaround index will be obtained through the geometric watermelon estimates proved above.
	
	For $1\leq r\leq m\wedge n$, let $\DtM_{m,n,\leq r}$ denote the map in \eqref{E:DtM_Discrete} with the maximum restricted to turnaround indices in $[[1,r]]$. For a nonnegative environment $M$ on $[[1,m]]\times[[1,n]]$, write
	\begin{align*}
		S_{M,\leq r}^{+}&=\DtM_{m,n,\leq r}\bigl(\RSK_{m,n}^{\sh}(M)\bigr).
	\end{align*}
	The following lemma controls this truncation through geodesics and watermelons.
	
	\begin{lemma} \label{lemma:DtM_truncation}
		Let $M:[[1,m]]\times[[1,n]]\to\R_{\geq0}$ be a random environment. Fix integers $k\leq T<z\leq m\wedge n$ and a set
		$K\subset [[1,T]]^k_<\times[[1,T]]^k_<$. Let $\pi=(\pi_1,\ldots,\pi_k)$ be the rightmost disjoint optimizer from
		$(T-k+1,1)^{k\rightarrow}$ to $(m,n+1-T)^{k\uparrow}$, and let $\gamma_z^{-},\gamma_z^{+}$ be the leftmost and rightmost geodesics from $(z,1)$ to $(m,n+1-z)$, respectively. For $k\leq r<z$, let $\tau^r$ be the leftmost disjoint optimizer from $(1,1)^{r\rightarrow}$ to $(m,n)^{r\downarrow}$. Then
		\begin{align}\label{eq:DtM_truncation_intersections}
			\prob\bigl(S_M^{+}|_K\neq S_{M,\leq r}^{+}|_K\bigr)
			&\leq\prob(\pi_k\cap\gamma_z^{-}\neq\emptyset)
			+\prob(\tau_r^r\cap\gamma_z^{+}=\emptyset).
		\end{align}
		In particular, let $\ell_{o,(m,n)}$ be the affine function on $[2,m+n]$ joining $0$ to $m-n$. For every $a\geq2z$,
		\begin{align}\label{eq:DtM_truncation_bound}
			\prob\bigl(S_M^{+}|_K\neq S_{M,\leq r}^{+}|_K\bigr)
			&\leq\prob(\pi_k\cap\gamma_z^{-}\neq\emptyset)\notag\\
			&\quad+\prob\left(\max_{t\in\dom(\tau_r^r)}
			\bigl[\Gamma(\tau_r^r)(t)-\ell_{o,(m,n)}(t)\bigr]\leq a\right)\notag\\
			&\quad+\prob\left(\max_{t\in\dom(\gamma_z^{+})}
			\bigl[\Gamma(\gamma_z^{+})(t)-\ell_{o,(m,n)}(t)\bigr]\geq a\right).
		\end{align}
	\end{lemma}
	
	\begin{proof}
		On $\{\pi_k\cap\gamma_z^{-}=\emptyset\}$, endpoint monotonicity gives disjoint optimizers for every $(\mathbf x,\mathbf y)\in K$ and $(z,z)$ since $x_i,y_i\leq T-k+i$. Hence, by Lemma~\ref{lemma:discrete_optimizer_disjointness}, there are corresponding disjoint DtM optimizers for the endpoint pairs $(\bx  , \by)$ and $(z, z)$. If $I=(i_1,\ldots,i_k)$ and $j$ are their turnaround indices, planarity gives
		\begin{align*}
			i_k<j\leq k_M(z,z).
		\end{align*}
		Thus $k_M(z,z)\leq r$ implies $S_M^{+}|_K=S_{M,\leq r}^{+}|_K$. Theorem~\ref{thm:discrete_turnaround} now gives \eqref{eq:DtM_truncation_intersections}.
		
		If $\tau_r^r$ and $\gamma_z^{+}$ are disjoint, then $\tau_r^r$ lies strictly to the left of $\gamma_z^{+}$ on their common time interval. Outside $\dom(\gamma_z^{+})=[z+1,m+n+1-z]$, the boundary of the rectangle gives
		\begin{align*}
			\Gamma(\tau_r^r)(t)-\ell_{o,(m,n)}(t)&\leq2(z-1).
		\end{align*}
		Hence, if the second event on the right of \eqref{eq:DtM_truncation_bound} fails, the third must hold. This proves the bound.
	\end{proof}
	
	We now prove the convergence of the extended sheets on rectangles $[[1, m]] \times [[1, n]]$, where $m / n \to 1$.
	
	\begin{lemma} \label{lemma:conv_rect_sheet_iid}
		For $(\bx, \by) \in \mathfrak{X}_{+}$, let
		\begin{align} \label{E:vert_sheet_iid}
			\tilde S_{n}(\mathbf x,\mathbf y)
			&=\frac{ L_M\bigl(p_n^{\hor}(\delta_n^{-1}\mathbf x);q_{n,m}^{\mathrm{ver}}(\delta_n^{-1}\mathbf y)\bigr)-kg(m,n) + \kappa n^{2/3}\sum_{i=1}^k\bigl(\partial_1g(m,n)x_i+\partial_2g(m,n)y_i\bigr)  }{\sigma n^{1/3}}.
		\end{align}
		Then, as $n\to\infty$ and $m/n\to1$, $\tilde S_n\Rightarrow\tilde S$, where $\tilde S\stackrel d=\mathcal S|_{\mathfrak X_+}$, in the topology of uniform convergence on compact sets. The analogous convergence holds for $(\bx, \by) \in \mathfrak X_-$. 
	\end{lemma}
	\begin{proof}
		Define the patterns $\xi,\eta$ as follows:
		\begin{align*}
			\sum_{i = 1}^j {\xi}_i(x)
			&=L_M\left( (1, 1)^{j \rightarrow}   ;  (m, n - x)^{j \downarrow} \right),
			\qquad x\in[[0,n-j]],\\
			\sum_{i = 1}^j {\eta}_i(x)
			&=L_M\left(  ( 1 + x,1)^{j \rightarrow} ;( m ,n)^{j \leftarrow} \right),
			\qquad x\in[[0,m-j]],
		\end{align*}
		where $1\leq j\leq m\wedge n$. Define the discrete line ensemble $A^n$ by
		\begin{align*}
			A_i^n(x)
			&=\begin{cases}
				\displaystyle\frac{\eta_i(\lfloor-\kappa n^{2/3}x\rfloor)-g(m,n)-\kappa n^{2/3}\partial_1g(m,n)x}{\sigma n^{1/3}},&x\leq0,\\[1.2ex]
				\displaystyle\frac{\xi_i(\lfloor\kappa n^{2/3}x\rfloor)-g(m,n)+\kappa n^{2/3}\partial_2g(m,n)x}{\sigma n^{1/3}},&x\geq0.
			\end{cases}
		\end{align*}
		By \cite[Theorem~1.1 and Corollary~1.4]{dauvergne2023uniform}, using rotation or transposition of the environment and time reversal, each half of $A^n$ converges to the corresponding half of $\mathcal A$. Hence $A^n$ is tight and every subsequential limit has the one-point marginals of $\mathcal A$.
		
		As in the pushforward calculation of Lemma~\ref{lemma:geom_LE_distrib}, the joint mass/density of $(\eta,\xi)$ is proportional to $p^{2\sum_i\eta_i(0)}$ in the geometric case and $\exp(-\lambda\sum_i\eta_i(0))$ in the exponential case, on admissible pairs of patterns. Put $a_n=\partial_1g(m,n)$ and $b_n=\partial_2g(m,n)$. Conditional on the exterior of a rectangle $R=[a,b]\times\{\ell,\ldots,\ell+k\}$, with $a,b\in\delta_n\Z$, the law of $A^n|_R$ is that of independent random-walk bridges on $\delta_n \Z$ from $(a,A_i^n(a))$ to $(b,A_i^n(b))$, conditioned on the rescaled Gelfand--Tsetlin interlacing constraints from \eqref{E:interlacing_GT_Patterns}. Over a time step $\delta_n$, the reference increments have laws
		\begin{align*}
			\begin{cases}
				\displaystyle\frac{G_n^- -a_n}{\sigma n^{1/3}},&x<0,\\[1.2ex]
				\displaystyle\frac{b_n-G_n^+}{\sigma n^{1/3}},&x\geq0,
			\end{cases}
		\end{align*}
		where $G_n^-,G_n^+$ are geometric or exponential variables with means $a_n,b_n$, respectively, according to the environment. Since $m/n\to1$, these centered bridges converge to variance-$2$ Brownian bridges, also across $0$ by conditioning on the midpoint and applying the local central limit theorem. The convergence of each half to the strictly ordered ensemble $\mathcal A$ implies that the interlacing constraints pass to nonintersection constraints. Hence every subsequential limit of $A^n$ satisfies the {\it Brownian Gibbs property} from \cite{corwin2013browniangibbspropertyairy}. The known one-point marginals for the top curve also show that any subsequential limit must have a parabolic shape. The characterization in \cite[Theorem~2.9]{AggarwalHuang2023} therefore identifies each limit up to an independent affine shift. Its known top-line marginals at $0$ and $1$ force this shift to vanish. Hence
		\begin{align*}
			A^n\Rightarrow\mathcal A.
		\end{align*}
		For $(\mathbf x,\mathbf y)\in\mathfrak X_+$, write
		\begin{align*}
			p_n^{\hor}(\delta_n^{-1}\mathbf x)&=(\mathbf x^{(n)},1),&
			q_{n,m}^{\mathrm{ver}}(\delta_n^{-1}\mathbf y)&=(m,n+1-\mathbf y^{(n)}).
		\end{align*}
		The tuples $\mathbf x^{(n)},\mathbf y^{(n)}$ include the rounding and staggering above. Identifying $\eta,\xi$ with their Gelfand--Tsetlin parametrizations, we have
		$(\eta,\xi)=\RSK_{m,n}^{\sh}(M|_{[[1,m]]\times[[1,n]]})$. Thus Lemma~\ref{lemma:discrete_RSK_DtM} gives
		\begin{align*}
			S_M^+(\mathbf x^{(n)},\mathbf y^{(n)})
			&=\DtM_{m,n}(\eta,\xi)(\mathbf x^{(n)},\mathbf y^{(n)})\\
			&=L_M\bigl(p_n^{\hor}(\delta_n^{-1}\mathbf x);q_{n,m}^{\mathrm{ver}}(\delta_n^{-1}\mathbf y)\bigr),
		\end{align*}
		where $S_M^+$ refers to the half-space sheet obtained from the restricted rectangle $M \, |_{[[1, m]] \times [[1, n]]}$. For $k\leq r\leq m\wedge n$, define its rescaled truncation by the same centering as in \eqref{E:vert_sheet_iid}:
		\begin{align}\label{E:truncated_DtM_map}
			\tilde S_{n,\leq r}(\mathbf x,\mathbf y)
			&=\frac{1}{\sigma n^{1/3}}\Biggl[S_{M,\leq r}^{+}(\mathbf x^{(n)},\mathbf y^{(n)})-kg(m,n)
			+\kappa n^{2/3}\sum_{i=1}^k\bigl(\partial_1g(m,n)x_i+\partial_2g(m,n)y_i\bigr)\Biggr].
		\end{align}
		For fixed $r$, this depends only on the first $r$ lines of $A^n$. Continuity of last passage across finitely many lines therefore gives, jointly with $A^n$,
		\begin{align*}
			\tilde S_{n,\leq r}
			&\Rightarrow\DtM_{\leq r}\bigl(\mathcal A(-\cdot)|_{\R_{\geq0}},\mathcal A|_{\R_{\geq0}}\bigr)
		\end{align*}
		uniformly on compact sets. Here $\DtM_{\leq r}$ restricts the supremum in Definition~\ref{defn:DtM_cts} to $I\in[[1,r]]^k_<$; the deterministic centering corrections are $O_{k,r}(n^{-1/3})$, while the random increments from rounding, staggering and diagonal steps are $o_{\prob}(1)$ by locally uniform convergence of the first $r$ lines to continuous limits.
		
		It remains to control the truncation uniformly on a compact set $K$ in the $k$-th sector. Fix $\epsilon>0$, choose $T$ larger than all coordinates in $K$, and put $T_n=\lceil\delta_n^{-1}T\rceil$. The melon in Lemma~\ref{lemma:DtM_truncation} has endpoints $(h_n+1,1)^{k\rightarrow}$ and $(m,n-h_n)^{k\downarrow}$ with $h_n=T_n-k$. Choose $j\geq k$ large and then $z>T$ sufficiently large. The upper-width bound and interlacing in \cite[Theorem~I(2a) and Proposition~2.6]{basu_interlacing}, whose proofs apply uniformly to the translated $(m-h_n)\times(n-h_n)$ rectangles with aspect ratio tending to $1$, together with Lemma~\ref{lemma:iid_geod_fluctuations} then show that, with $z_n=\lceil\delta_n^{-1}z\rceil$, the first probability in \eqref{eq:DtM_truncation_bound} is at most $\epsilon$ for all sufficiently large $n$. For $\delta>0$ sufficiently small and then $r$ sufficiently large depending on $z$, take
		\begin{align*}
			a=\delta\kappa r^{1/3}n^{2/3}\geq4z_n.
		\end{align*}
		Applying Theorem~\ref{thm:discrete_melon_width} and Lemma~\ref{lemma:iid_geod_fluctuations} with these parameters bounds the remaining two probabilities, giving
		\begin{align*}
			\limsup_{n\to\infty}\prob\bigl(\tilde S_n|_K\neq\tilde S_{n,\leq r}|_K\bigr)
			&\leq\epsilon+c_z e^{-d_zr}.
		\end{align*}
		Letting $r\to\infty$ and then $\epsilon\downarrow0$ yields
		\begin{align}\label{eq:full_sheet_DtM_truncation}
			\lim_{r\to\infty}\limsup_{n\to\infty}
			\prob\bigl(\tilde S_n|_K\neq\tilde S_{n,\leq r}|_K\bigr)&=0.
		\end{align}
		Together with the fixed-$r$ convergence, this proves tightness and identifies every joint subsequential limit as
		\begin{align*}
			\tilde S&=  \lim_{r \to \infty}   \DtM_{\leq r} \bigl(\mathcal A(-\cdot)|_{\R_{\geq0}},\mathcal A|_{\R_{\geq0}}\bigr)  =    \DtM\bigl(\mathcal A(-\cdot)|_{\R_{\geq0}},\mathcal A|_{\R_{\geq0}}\bigr).
		\end{align*}
		This proves the convergence of $\tilde S_n$ jointly with $A^n$. The discrete RSK identities also pass to the limit. The known DtM representation in Theorem~\ref{lemma:Airy_sheet_DtM_characterization} identifies $\tilde S$ with $\mathcal S|_{\mathfrak X_+}$ in law.
		
	\end{proof}
	
	\begin{lemma}\label{lemma:ESheet_diag_boundary}
		Let $m/n\to1$, and construct the fields $S_n^{p,q}$ from Theorem~\ref{thm:ESheet_hor_boundary} and $\tilde S_n$ from Lemma~\ref{lemma:conv_rect_sheet_iid} using the same environment $M$. Then, jointly over all boundary choices,
		\begin{align*}
			\bigl(\tilde S_n,S_n^{p,q}|_{\mathfrak X_+}\bigr)
			&\Rightarrow\bigl(\tilde S, \tilde S\bigr)
		\end{align*}
		uniformly on compact sets. The analogous statement holds on $\mathfrak X_-$.
	\end{lemma}
	
	\begin{proof}
		We give the details for horizontal entrance and exit boundaries, comparing with the rectangular corner data from Lemma~\ref{lemma:conv_rect_sheet_iid}. The other boundary choices follow by the same argument at one or both ends, and the negative half by transposition.
		
		Fix $k\geq1$ and a compact endpoint set $K=K_x\times K_y\subset([0,\infty)^k_{\leq})^2$. For $\alpha\in(2/3,1)$, let $r_n=\lfloor n^\alpha\rfloor$ and $m^\pm=m\pm r_n$, $n^\pm=\lfloor n(1\pm r_n/m)\rfloor$. For $(\bx, \by) \in K$, write
		\begin{align*}
			\mathbf x_n&=p_n^{\hor}(\delta_n^{-1}\mathbf x),&
			\mathbf y_n&=q_{n,m}^{\hor}(\delta_n^{-1}\mathbf y)=(y_{n,1},\ldots,y_{n,k}),
		\end{align*}
		and project the exit points along $(m,n)$ to the vertical edges of the inner and outer rectangles $[[1,m^\pm]]\times[[1,n^\pm]]$:
		\begin{align*}
			y_{n,i}^\pm&=\left(m^\pm,\left\lfloor n+\frac nm\bigl(m^\pm-(y_{n,i})_x\bigr)\right\rfloor\right),
			\qquad \mathbf y_n^\pm=(y_{n,i}^\pm)_{i=1}^k.
		\end{align*}
		If projected points overlap, move them down as above. Define
		\begin{align*}
			\tilde S_n^\pm(\mathbf x,\mathbf y)
			&=\frac{1}{\sigma n^{1/3}}\Biggl[L_M(\mathbf x_n;\mathbf y_n^\pm)-k\left(1\pm\frac{r_n}{m}\right)g(m,n)\\
			&\hspace{5em}+\kappa n^{2/3}\sum_{i=1}^k\left(\partial_1g(m,n)x_i+\frac nm\partial_2g(m,n)y_i\right)\Biggr].
		\end{align*}
		Now, with $e_1=(1,0)$ and $e_2=(0,1)$, set
		\begin{align*}
			C_n^-(\mathbf y)&=L_M(\mathbf y_n^-+e_1;\mathbf y_n),&
			C_n^+(\mathbf y)&=L_M(\mathbf y_n+e_2;\mathbf y_n^+).
		\end{align*}
		The triangle inequality in Lemma~\ref{lemma:multi_path_triangle} gives
		\begin{align*}
			L_M(\mathbf x_n;\mathbf y_n^-)+C_n^-(\mathbf y)
			&\leq L_M(\mathbf x_n;\mathbf y_n)
			\leq L_M(\mathbf x_n;\mathbf y_n^+)-C_n^+(\mathbf y).
		\end{align*}
		Consequently, setting
		\begin{align*}
			B_n^\pm(\mathbf y)
			&=\frac{C_n^\pm(\mathbf y)-\frac{kr_n}{m}g(m,n)
				\pm\frac{\kappa n^{2/3}}m g(m,n)\sum_{i=1}^k y_i}{\sigma n^{1/3}},
		\end{align*}
		and using $g(m,n)=m\partial_1g(m,n)+n\partial_2g(m,n)$, we obtain
		\begin{equation}\label{eq:hor_vertical_boundary_sandwich}
			\begin{aligned}
				\tilde S_n^-(\mathbf x,\mathbf y)+B_n^-(\mathbf y)-O_{K,k}(n^{-1/3})
				&\leq S_n^{\hor,\hor}(\mathbf x,\mathbf y)\\
				&\leq\tilde S_n^+(\mathbf x,\mathbf y)-B_n^+(\mathbf y)+O_{K,k}(n^{-1/3}).
			\end{aligned}
		\end{equation}
		We claim that, for every $\epsilon>0$,
		\begin{equation}\label{eq:hor_sheet_connector_error}
			\lim_{n\to\infty}\prob\left(\max_{\pm}\sup_{\mathbf y\in K_y}|B_n^\pm(\mathbf y)|>\epsilon\right)=0.
		\end{equation}
		We prove this for $B_n^-$; reversing the entrance and exit roles gives the same argument for $B_n^+$. Put
		\begin{align*}
			a_{n,i}&=y_{n,i}^-+e_1+(i-1)e_2,&
			b_{n,i}&=y_{n,i}-(i-1)e_1.
		\end{align*}
		The clusters $a_{n,i}^{k\downarrow}$ and $b_{n,i}^{k\rightarrow}$ have $i$-th entries $y_{n,i}^-+e_1$ and $y_{n,i}$, respectively. Lemma~\ref{lemma:melon_comparison} gives
		\begin{align*}
			C_n^-(\mathbf y)
			&\geq\sum_{i=1}^k\Bigl[L_M(a_{n,i}^{k\downarrow};b_{n,i}^{k\rightarrow})
			-L_M((a_{n,i}-e_2)^{(k-1)\downarrow};(b_{n,i}+e_1)^{(k-1)\rightarrow})\Bigr],\\
			C_n^-(\mathbf y)&\leq\sum_{i=1}^k L_M(y_{n,i}^-+e_1;y_{n,i}).
		\end{align*}
		Put $d_{n,i}=y_{n,i}-y_{n,i}^--e_1$. The distance between the endpoints is of order $n^\alpha$, with direction tending to $(1,1)$. Applying the fixed-rank estimate in Lemma~\ref{lemma:iid_melon_weights} to the single-path and melon values above gives, for each fixed $\mathbf y$,
		\begin{align*}
			\prob \left(  \left|C_n^-(\mathbf y)-\sum_{i=1}^k g(d_{n,i})\right|>\tfrac12\epsilon\sigma n^{1/3}  \right) \leq c e^{-d n^{(1 - \alpha)/ 2}}.
		\end{align*}
		Since $K_y$ is compact, there are only $O_{K,k}(n^{2k/3})$ possible staggered endpoint tuples, so a union bound gives the same estimate uniformly on $K_y$, with failure probability at most $c n^{2k/3}e^{-d n^{(1-\alpha)/2}}=o(1)$. Moreover, uniformly on $K_y$,
		\begin{align*}
			\sum_{i=1}^k g(d_{n,i})
			&=\frac{kr_n}{m}g(m,n)+\frac{\kappa n^{2/3}}m g(m,n)\sum_{i=1}^k y_i+O_k(1).
		\end{align*}
		This proves \eqref{eq:hor_sheet_connector_error}. Projecting $\mathbf y_n$ along the same characteristics to the original edge $x=m$ gives $q_{n,m}^{\mathrm{ver}}(\delta_n^{-1}(n/m)\mathbf y)$ up to $O_k(1)$ rounding and staggering. Concatenating through these exits gives connectors of displacement $(r_n,nr_n/m)+O_k(1)$ on either side. Thus the same connector estimate places $\tilde S_n(\mathbf x,(n/m)\mathbf y)$ between $\tilde S_n^-(\mathbf x,\mathbf y)$ and $\tilde S_n^+(\mathbf x,\mathbf y)$ up to $o_{\prob}(1)$ uniformly on $K$. Since $n/m\to1$ and the limit in Lemma~\ref{lemma:conv_rect_sheet_iid} is continuous, the same bounds hold for $\tilde S_n(\mathbf x,\mathbf y)$.
		
		Applying Lemma~\ref{lemma:conv_rect_sheet_iid} to the two rectangles after changes of scale tending to $1$ gives $\tilde S_n^\pm\Rightarrow\tilde S$. The bounds are ordered in every joint subsequential limit by \eqref{eq:hor_vertical_boundary_sandwich} and have the same law, so they agree almost surely. Both the horizontal field and the original corner field lie between them. Therefore,
		\begin{align*}
			\max_{p,q}\sup_{(\mathbf x,\mathbf y)\in K}
			\bigl|S_n^{p,q}(\mathbf x,\mathbf y)-\tilde S_n(\mathbf x,\mathbf y)\bigr|
			&\xrightarrow{\mathbb P}0.
		\end{align*}
	\end{proof}
	
	\begin{proof}[Proof of Theorem~\ref{thm:ESheet_hor_boundary}]
		For horizontal entrance and exit boundaries, translation invariance of the iid environment gives, for every $c\in\delta_n\Z$,
		\begin{align*}
			S_n^{\hor,\hor}(\mathbf x+c,\mathbf y+c)
			&\stackrel d=S_n^{\hor,\hor}(\mathbf x,\mathbf y)
		\end{align*}
		jointly in $(\mathbf x,\mathbf y)$. Any compact subset of $\mathfrak X$ can be translated into $\mathfrak X_+$ by a common positive shift of all coordinates. Lemma~\ref{lemma:ESheet_diag_boundary}, using lattice shifts converging to that shift, therefore gives tightness of $S_n^{\hor,\hor}$ on all of $\mathfrak X$. Every subsequential limit $S^{\hor,\hor}$ is continuous and spatially stationary.
		
		By Lemmas~\ref{lemma:conv_rect_sheet_iid} and \ref{lemma:ESheet_diag_boundary}, $S^{\hor,\hor}|_{\mathfrak X_+}\stackrel d=\mathcal S|_{\mathfrak X_+}$. Since both $S^{\hor,\hor}$ and $\mathcal S$ are spatially stationary, their laws agree on every compact subset of $\mathfrak X$. Thus $S_n^{\hor,\hor}\Rightarrow\mathcal S$.
		
		Fix a compact set $K\subset\mathfrak X$. Repeat the comparison of Lemma~\ref{lemma:ESheet_diag_boundary} at both ends, projecting along $(m,n)$ onto the horizontal lines obtained by moving $y=1$ and $y=n$ inward and outward by $r_n=\lfloor n^\alpha\rfloor$, $2/3<\alpha<1$. Since $m/n\to1$, the rescaled projections differ from $(\mathbf x,\mathbf y)$ by $o(1)$ uniformly on $K$. Both horizontal fields converge in law to $\mathcal S$ by the first part of the proof, so continuity of the limit makes this change negligible.

		Concatenating short connectors at both ends bounds each $S_n^{p,q}$ from below by the inner field and from above by the outer field, up to $o_{\prob}(1)$ uniformly on $K$ by the connector estimates of Lemma~\ref{lemma:ESheet_diag_boundary}. The same argument applies to corner boundaries, since endpoint monotonicity holds for arbitrary down-right boundaries and our staggering convention ensures that the endpoint clusters used in the proof of Lemma~\ref{lemma:melon_comparison} do not cross the corner. As in Lemma~\ref{lemma:ESheet_diag_boundary}, the two bounding fields are ordered in every joint subsequential limit and have the same law, hence agree almost surely. Thus
		\begin{align*}
			\max_{p,q}\sup_{(\mathbf x,\mathbf y)\in K}
			\bigl|S_n^{p,q}(\mathbf x,\mathbf y)-S_n^{\hor,\hor}(\mathbf x,\mathbf y)\bigr|
			&\xrightarrow{\mathbb P}0.
		\end{align*}
		All the fields therefore converge jointly to the same spatially stationary extended Airy sheet $\mathcal S$.
	\end{proof}

	\section{Proof of the Main Results} \label{sec:geom_LPP}
	
	On $[[1,n]]^2$, consider the symmetric and persymmetric laws from Subsections~\ref{subsec:symmetric_geodesic_estimates} and \ref{subsec:persymmetric_geodesic_estimates}. We start by computing their pushforward measures under the maps $\RSK_n$ and $\RSK_n^{\sh}$ from Definition~\ref{defn:RSK_defn}. 
	
	\begin{lemma}\label{lemma:geom_LE_distrib}
		Fix $p\in(0,1)$ and $\alpha>0$ with $\alpha p<1$, or $\lambda,\eta>0$.
		\begin{enumerate}
			\item \textbf{Symmetric environments.} If $M$ has law $\prob^{sym}_{n,\alpha,p}$ (geometric) or $\prob^{sym}_{n,\eta,\lambda}$ (exponential), then
			\begin{align*}
				\RSK_n(M)&=(\mu,\mu),&
				\RSK_n^{\sh}(M)&=(\mu^s,\mu).
			\end{align*}
			Moreover, $\mu\stackrel d=\mu^s$.
			\item \textbf{Persymmetric environments.} If $M$ has law $\prob^{ps}_{n,p}$ (geometric) or $\prob^{ps}_{n,\lambda}$ (exponential), then
			\begin{align*}
				\RSK_n(M)&=(\nu^s,\nu),&
				\RSK_n^{\sh}(M)&=(\nu,\nu).
			\end{align*}
			Moreover, $\nu\stackrel d=\nu^s$.
		\end{enumerate}
		For a nonnegative Gelfand--Tsetlin pattern $\xi$ with shape $\boldsymbol\lambda=(\lambda_1,\ldots,\lambda_n)$, write $|\boldsymbol\lambda|=\sum_{i=1}^n\lambda_i$. In the geometric case, $\xi$ has integer entries and
		\begin{align*}
			\prob(\mu=\xi)
			&=(1-\alpha p)^n(1-p^2)^{\binom n2}p^{|\boldsymbol\lambda|}
			\alpha^{\sum_{i=1}^n(-1)^{i-1}\lambda_i},\\
			\prob(\nu=\xi)
			&=(1-p)^n(1-p^2)^{\binom n2}p^{|\boldsymbol\lambda|}.
		\end{align*}
		In the exponential case, the laws have densities
		\begin{align*}
			\prob(\mu\in d\xi)
			&=\eta^n\lambda^{\binom n2}
			\exp\left(-\dfrac{\lambda}{2}|\boldsymbol\lambda|
			-\left(\eta-\dfrac{\lambda}{2}\right)\sum_{i=1}^n(-1)^{i-1}\lambda_i\right)\,d\xi,\\
			\prob(\nu\in d\xi)
			&=\left(\dfrac{\lambda}{2}\right)^n\lambda^{\binom n2}
			\exp\left(-\dfrac{\lambda}{2}|\boldsymbol\lambda|\right)\,d\xi,
		\end{align*}
		where $d\xi=\prod_{(i,j)\in\Gamma_{n,n}}d\xi_{ij}$ is Lebesgue measure on the $n(n+1)/2$ pattern coordinates.
	\end{lemma}
	
	\begin{proof}
		First consider the symmetric geometric case. The RSK identities follow from the
		symmetry of $M$, which implies $P=Q$. For a fixed symmetric matrix
		$A=(a_{ij})_{i,j=1}^n$, we have
		\begin{align*}
			\prob^{sym}_{n,\alpha,p}(M=A)
			&=
			(1-\alpha p)^n(1-p^2)^{\binom{n}{2}}
			p^{\sum_{i,j=1}^n a_{ij}}
			\alpha^{\sum_{i=1}^n a_{i,i}}.
		\end{align*}
		The formula follows from the RSK bijection, using
		$\sum_{i,j=1}^n a_{ij}=|\boldsymbol\lambda|$ and the following identity for symmetric matrices $A = (a_{i, j})_{i, j = 1, \ldots, n}$ from \cite[Section~4]{ForresterRains2007},
		\begin{align*}
			\sum_{i=1}^n a_{i,i}
			=\sum_{i=1}^n(-1)^{i-1}\lambda_i,
		\end{align*}
		The persymmetric geometric case follows by a similar calculation with $\alpha=1$. The exponential formulas follow by taking $p=e^{-\lambda\epsilon/2}$ and $\alpha=e^{-(\eta-\lambda/2)\epsilon}$, multiplying the weights and patterns by $\epsilon$, and letting $\epsilon\downarrow0$.
	\end{proof}
	
	The key observation to make is that the laws of $\mu$ and $\nu$ above match when $\alpha=1$ in the geometric case, or $\eta=\lambda/2$ in the exponential case. This gives the prelimiting version of Theorem~\ref{thm:criticality}.
	
	\begin{lemma}\label{lemma:discrete_criticality}
		Define the map
		$\Phi:\R_{\geq0}^{[[1,n]]^2}\to\R_{\geq0}^{[[1,n]]^2}$ by $\Phi(M)=N$, where
		\begin{align*}
			M \stackrel{\RSK_n^{\sh}}{\mapsto} (\mu,\nu)
			\mapsto (\mu^s,\nu)
			\stackrel{(\RSK_n^{\sh})^{-1}}{\mapsto} N.
		\end{align*}
		If $M \sim \prob^{ps}_{n, p}$, then $\Phi(M) \sim \prob^{sym}_{n, 1, p}$. Similarly, if $M\sim\prob^{ps}_{n,\lambda}$, then $\Phi(M)\sim\prob^{sym}_{n,\lambda/2,\lambda}$.
	\end{lemma}
	
	The rest of the section is devoted to passing this coupling to the scaling limit. For the scaling argument, we work in either the geometric or exponential case. Use the constants $v,\mu,\sigma,\kappa$ and the scale $\delta_n$ from Subsection~\ref{subsec:scaling_limits}. For $\rho\in\R$, in the geometric case let $M^{ps}_n\sim\prob^{ps}_{n,p}$ and $M_n^{sym,\rho}\sim\prob^{sym}_{n,\alpha_n,p}$, where $\alpha_n=1+\rho/(\sigma n^{1/3})$. In the exponential case, let $M^{ps}_n\sim\prob^{ps}_{n,\lambda}$ and $M_n^{sym,\rho}\sim\prob^{sym}_{n,\eta_n,\lambda}$, where $\eta_n=\lambda/2-\rho/(\sigma n^{1/3})$. 
	Write $(\mu^s,\mu)=\RSK_n^{\sh}(M_n^{sym,\rho})$ and reverse the lattice row indexing: $\mu_i(r)=\mu_{r,n+1-i}$ and $\mu_i^s(r)=\mu^s_{r,n+1-i}$ for integers $i\leq r\leq n$. Define the scaled line ensembles, for $0\le t\le \frac{n-i}{\kappa n^{2/3}}$, by
	\begin{align*}
		A^{n,\rho}_i(t)
		&=\frac{\mu_i(n-\lfloor\kappa n^{2/3}t\rfloor)-2vn+v\kappa n^{2/3}t}{\sigma n^{1/3}},\\
		\tilde A^{n,\rho}_i(t)
		&=\frac{\mu_i^s(n-\lfloor\kappa n^{2/3}t\rfloor)-2vn+v\kappa n^{2/3}t}{\sigma n^{1/3}}.
	\end{align*}
	For $\mathbf x,\mathbf y\in\R^k_{\leq}$ whose rounded and staggered endpoints are admissible, with $\mathbf x,\mathbf y\geq0$ in the symmetric case, recalling the definitions of $p_n^{\bent}$ and $q_n^{\bent}$ from \eqref{E:input_bdary} and \eqref{E:exist_bdary}, define 
	\begin{align}
		\mathcal S^{ps}_n(\mathbf x,\mathbf y)
		&=\frac{L_{M^{ps}_n}\bigl(p_n^{\bent}(\delta_n^{-1}\bx);q_n^{\bent}(\delta_n^{-1}\by)\bigr)
			-2kvn+v\kappa n^{2/3}\sum_{i=1}^k(|x_i|+|y_i|)}{\sigma n^{1/3}},
		\label{E:ps_sheet_defn}\\
		\mathcal S^{sym,\rho}_n(\mathbf x,\mathbf y)
		&=\frac{L_{M_n^{sym,\rho}}\bigl(p_n^{\bent}(\delta_n^{-1}\bx);q_n^{\bent}(\delta_n^{-1}\by)\bigr)
			-2kvn+v\kappa n^{2/3}\sum_{i=1}^k(x_i+y_i)}{\sigma n^{1/3}}. \label{E:sym_shet_defn}
	\end{align}
	Theorem \ref{thm:criticality} is now a weaker version of the following theorem.
	
	\begin{thm}\label{thm:critical_scaling}
		Let $M_n^{ps}$ have either of the persymmetric laws above and let $M^{sym, 0}_n = \Phi(M_n^{ps})$. Then, as $n\to\infty$,
		the associated sheets and line ensembles converge jointly in distribution in the topology of uniform convergence on compact sets, with the persymmetric sheet defined on $\mathfrak X$ and the symmetric sheet on $\mathfrak X_+$,
		\begin{align*}
			(\mathcal S^{ps}_n,  \mathcal{S}^{sym, 0}_n  , \tilde A^{n,0},A^{n,0})
			\Rightarrow
			(\mathcal S^{ps}, \mathcal{S}^{sym, 0} , \tilde{\mathcal A},\mathcal A).
		\end{align*}
		Furthermore, the limiting distributions satisfy the following properties:
		\begin{enumerate}
			\item $\mathcal{S}^{ps}$ is an extended persymmetric Airy sheet from Definition \ref{defn:persymm_sheet}. 
			\item The line ensembles are measurable functions of the extended sheets through the $\RSK$ and $\RSK^{\sh}$ maps of Definition \ref{defn:RSK_cts},
			\begin{align*}
				\RSK(\mathcal S^{ps})
				&= (\tilde{\mathcal A},\mathcal A), & \RSK^{\sh} (\mathcal{S}^{sym, 0}) &= (\tilde{\mathcal{A}} , \mathcal{A})
			\end{align*}
			\item The following identities hold for the $\DtM$ map of Definition \ref{defn:DtM_cts},
			\begin{align*}
				\DtM(\mathcal A,\mathcal A)
				&=\mathcal S^{ps}|_{\mathfrak X_+},\\
				\DtM(\tilde{\mathcal A},\tilde{\mathcal A})
				&=\mathcal S^{ps}(r\cdot,r\cdot)|_{\mathfrak X_+},\\
				\DtM(\tilde{\mathcal A},\mathcal A)
				&=\mathcal S^{sym,0},
			\end{align*}
			where $r(x_1,\ldots,x_k)=(-x_k,\ldots,-x_1)$.
			\item If $\Lag^{\rho}$ is the half-space directed landscape at boundary parameter $\rho$ from \cite{dauvergne_halfspace}, then the $k=1$ sector of $\mathcal{S}^{sym, 0}$ is equal in distribution to the following time-marginal of $\Lag^{0}$,
			\begin{align*}
				\mathcal{S}^{sym, 0}|_{[0,\infty)\times[0,\infty)} \stackrel{d}{=} \Lag^{0} (\cdot, 0 ; \cdot, 1).  
			\end{align*}
			\item $\tilde{\mathcal{A}} \stackrel{d}{=} \mathcal{A}$. Furthermore, if $\mathcal{A}^{\rho}$ is the half-space Airy line ensemble from \cite{Dimitrov2026} with their parameter $\varpi=-\rho$, then
			\begin{align*}
				\{\mathcal{A}_n(x) + x^2 \}_{n \in \N, \, x \geq 0}  \stackrel{d}{=} \{ \mathcal{A}^{0}_n (x)\}_{n \in  \N , \, x \geq 0}. 
			\end{align*}
		\end{enumerate}
	\end{thm}
	
	\begin{proof}
		We first show that $\mathcal S_n^{ps}\Rightarrow\mathcal S^{ps}$.
		Split each path at its unique intersection with the anti-diagonal $a+b=n+1$. Calling these distinct cut vertices $\mathbf{z}=(z_1,\ldots,z_k)$, listed in down-right order, and taking a maximum yields the following metric composition:
		\begin{equation}\label{eq:ps_metric_composition}
			\begin{aligned}
				\mathcal S_n^{ps}(\mathbf x,\mathbf y)
				&=\max_{\mathbf z}\Biggl\{
				\frac{L_{M_n^{ps}}\bigl(p_n^{\bent}(\delta_n^{-1}\mathbf x);\mathbf z\bigr)-kvn
					+v\kappa n^{2/3}\sum_{i=1}^k|x_i|}{\sigma n^{1/3}}\\
				&\qquad+\frac{L_{M_n^{ps}}\bigl(p_n^{\bent}(\delta_n^{-1}\mathbf y);\mathbf z\bigr)-kvn
					+v\kappa n^{2/3}\sum_{i=1}^k|y_i|}{\sigma n^{1/3}}\\
				&\qquad-\frac{1}{\sigma n^{1/3}}\sum_{i=1}^k M_n^{ps}(z_i)\Biggr\}.
			\end{aligned}
		\end{equation}
		With probability tending to $1$, the last term has absolute value $\mathcal{O}_k(\log n/n^{1/3})=o(1)$, uniformly over $\bz$. Replacing the anti-diagonal weights in the first two terms by the same iid bulk weights changes each term by at most the same order. Hence, Theorem~\ref{thm:ESheet_hor_boundary}, applied at longitudinal scale $n/2$, gives joint convergence of the first two terms to $\mathcal S(\mathbf x,\tilde{\mathbf z})$ and $\mathcal S(\mathbf y,\tilde{\mathbf z})$ when the transverse coordinates $\tilde{\bz} = \delta_n\bigl((z_i)_1-(z_i)_2\bigr)_{i=1}^k$ are restricted to a compact set $K$. Here $\mathcal S$ is the same time-$1/2$ extended Airy sheet in both terms, as in Definition \ref{defn:persymm_sheet}.
		
		Write $H_n(\bx,\by;\bz)$ for the expression inside the maximum in \eqref{eq:ps_metric_composition}, and fix a compact endpoint set $K$. Choosing a fixed staggered cut tuple $\bz^0$ with $\tilde{\bz}^0\to0^k$ gives a lower bound on the \eqref{eq:ps_metric_composition}. For a tuple with a far cut coordinate, Lemma~\ref{lemma:shape_estimate} bounds the corresponding path, while the point-to-line upper bound in \cite[Proposition~3.6]{basu_interlacing} controls the remaining paths. Together with endpoint monotonicity and Lemma~\ref{lemma:melon_comparison}, these give, for every $\epsilon>0$, a constant $C$ and then $R$ sufficiently large such that, with probability at least $1-\epsilon$ for all sufficiently large $n$,
		\begin{align*}
			\inf_{(\bx,\by)\in K}H_n(\bx,\by;\bz^0)&\geq-C,\\
			\sup_{\substack{(\bx,\by)\in K,\ \bz:\max_i|\tilde z_i|>R}}
			H_n(\bx,\by;\bz)&\leq C-cR^2.
		\end{align*}
		Taking $cR^2>2C$ localizes all maximizing tuples simultaneously on $K$. Letting $\epsilon\downarrow0$ proves $\mathcal S_n^{ps}\Rightarrow\mathcal S^{ps}$.
		
		By the discrete RSK identities and the coupling $M_n^{sym,0}=\Phi(M_n^{ps})$, each finite collection of lines of $(\tilde A^{n,0},A^{n,0})$ consists of differences of rescaled persymmetric sheet values. For admissible lattice points $x\geq0$,
		\begin{align*}
			\tilde A^{n,0}_i(x)
			&=\mathcal S_n^{ps}(0^i,(-x)^i)-\mathcal S_n^{ps}(0^{i-1},(-x)^{i-1}),\\
			A^{n,0}_i(x)
			&=\mathcal S_n^{ps}(0^i,x^i)-\mathcal S_n^{ps}(0^{i-1},x^{i-1}).
		\end{align*}
		Thus uniform convergence on compact sets of $\mathcal S_n^{ps}$ gives joint convergence of the persymmetric sheet and the line ensembles, with
		\begin{align*}
			\RSK(\mathcal S^{ps})&=(\tilde{\mathcal A},\mathcal A).
		\end{align*}
		By Lemma \ref{lemma:geom_LE_distrib}, $\tilde A^{n,0}\stackrel d=A^{n,0}$, and consequently $\tilde{\mathcal A}\stackrel d=\mathcal A$.
		Since the limiting pair is determined by $\mathcal S^{ps}$, its law is the same in both models. We identify its geometric marginals with the half-space Airy line ensemble at the end of the proof.
		
		Now we prove convergence of the symmetric sheets $\mathcal S_n^{sym,0}$ through the $\DtM$ maps. By Lemma~\ref{lemma:discrete_RSK_DtM}, the unscaled sheet is $\DtM_{n,n}(\mu^s,\mu)$. Define $\mathcal S_{n,\leq r}^{sym,0}$ by truncating this map and applying the same centering and scaling as in \eqref{E:sym_shet_defn}, following \eqref{E:truncated_DtM_map}.
		For each fixed $r$, convergence of the line ensembles and continuity of last passage across finitely many lines give
		\begin{align*}
			\mathcal S_{n,\leq r}^{sym,0}
			&\Rightarrow\mathcal S_{\leq r}^{sym,0}
			\defeq\DtM_{\leq r}(\tilde{\mathcal A},\mathcal A),
		\end{align*}
		jointly with the persymmetric sheet and the line ensembles. It therefore suffices to show that, for every compact set $K\subset\mathfrak X_+$,
		\begin{align}\label{E:symm_trunc}
			\lim_{r\to\infty}\limsup_{n\to\infty}
			\prob\left(\mathcal S_n^{sym,0}|_K\neq\mathcal S_{n,\leq r}^{sym,0}|_K\right)&=0.
		\end{align}
		The proof of \eqref{E:symm_trunc} follows by applying Lemma~\ref{lemma:DtM_truncation} as in the iid case of Lemma~\ref{lemma:conv_rect_sheet_iid}. For the first probability, use Lemmas~\ref{lemma:geod_upper_symm} and~\ref{lemma:symm_geod_fluctuations}. The remaining probabilities are bounded by Lemma~\ref{lemma:geod_centering_symm} and Lemma~\ref{lemma:symm_geod_fluctuations}. Together with the fixed-$r$ convergence, this gives joint tightness, and every joint subsequential limit satisfies, almost surely,
		\begin{align*}
			\mathcal{S}^{sym,0} &= \lim_{r \to \infty} \mathcal{S}^{sym, 0}_{\leq r} = \lim_{r \to \infty} \DtM_{\leq r} ( \tilde{\mathcal{A}}, \mathcal{A}) = \DtM( \tilde{\mathcal{A}}   , \mathcal{A}). 
		\end{align*}
		The two $\DtM$ identities for $\mathcal S^{ps}$ follow by the same application of Lemma~\ref{lemma:DtM_truncation}, with the shifted upper melon bound supplied by Lemma~\ref{lemma:geod_upper_ps} and the unshifted lower bound supplied by Lemma~\ref{lemma:geod_centering_ps}. The translation statement in Lemma~\ref{lemma:ps_geod_trans_fluct} makes the first probability small as $z\to\infty$, and its tail bound makes the last probability small as $r\to\infty$ for fixed $z$. Passing to the limit in the discrete $\RSK^{\sh}$ identities also gives the remaining $\RSK$ identity for the symmetric sheet,
		\begin{align*}
			\RSK^{\sh} (\mathcal{S}^{sym, 0}) = (\tilde{\mathcal{A}} , \mathcal{A}). 
		\end{align*}
		Since the limiting line ensembles are determined by $\mathcal S^{ps}$, these identities identify the joint law and prove convergence of the full sequence.
		
		The fact that $\mathcal S^{sym,0}|_{\R_{\geq0}\times\R_{\geq0}}$ is a critical half-space Airy sheet follows from \cite[Theorem~1.1]{dauvergne_halfspace} in the exponential case. Since the limiting sheet is the same function of the same limiting pair of line ensembles in both models, the identification also holds in the geometric case.
		
		Finally, in the geometric case, Dimitrov and Yang prove convergence for the RSK shapes of the growing rectangles $[[1,n+d]]\times[[1,n]]$, $d\geq0$, in a symmetric environment; see \cite[Definitions~5.16 and~5.20 and Section~5.4]{Dimitrov2026}. In our endpoint notation, their first $k$ line sums run from $o^{k\rightarrow}$ to $(n+d,n)^{k\leftarrow}$, whereas ours run from $o^{k\rightarrow}$ to $(n,n-d)^{k\downarrow}$, with $d=\lfloor\delta_n^{-1}t\rfloor$. A short triangle-inequality sandwich between growing rectangles based at $n-r_n$ and $n+r_n$, where $n^{2/3}\ll r_n\ll n$, shows that the two conventions have the same scaling limit; the precise comparison is Lemma~\ref{lemma:DY_boundary_comparison} in Appendix~\ref{app:DY_boundary_comparison}. At $\rho=0$, this identifies the geometric marginals, and the exponential assertion follows from the common limiting law of the pair.
	\end{proof}

	In the proof of the previous theorem, we were able to conclude tightness of the tuple through the convergence of the persymmetric sheet. For $\rho \neq 0$, the connection between the symmetric and persymmetric sheets no longer holds. However, tightness of the prelimiting line ensembles in the geometric case follows from Lemma~\ref{lemma:DY_boundary_comparison}. This leads to the following slight extension for all boundary parameters $\rho \in \R$.
	
	\begin{lemma}\label{lemma:hs_tightness}
		Fix $\rho\in\R$, and let $M_n^{sym,\rho}\sim\prob^{sym}_{n,\alpha_n,p}$, with $\alpha_n=1+\rho/(\sigma n^{1/3})$. Consider the associated triplet
		$(\mathcal S_n^{sym,\rho},\tilde A^{n,\rho},A^{n,\rho})$
		defined above.
		Then this sequence of triplets is tight in the topology of uniform convergence on compact sets. Moreover,
		for any subsequential distributional limit $(\mathcal{S}^{\rho},
		\tilde{\mathcal{A}}^{\rho},\mathcal{A}^{\rho})$, the following conditions hold:
		\begin{enumerate}
			\item  $\tilde{\mathcal{A}}^{\rho}$ and
			$\mathcal{A}^{\rho}$ are parabolic half-space Airy line ensembles with boundary parameter $\rho$, in the normalization $\mathcal A^{hs,\rho}_i(x)-x^2$ of Theorem~\ref{thm:criticality}.
			\item The following relations hold:
			\begin{align*}
				\DtM (\tilde{\mathcal{A}}^{\rho}, \mathcal{A}^{\rho}) = \mathcal{S}^{\rho} , \qquad \RSK^{\sh} (\mathcal{S}^{\rho}) = (\tilde{\mathcal{A}}^{\rho} , \mathcal{A}^{\rho}). 
			\end{align*}
		\end{enumerate}
	\end{lemma}
	
	\begin{proof}
		Lemma~\ref{lemma:DY_boundary_comparison} and $\tilde A^{n,\rho}\stackrel d=A^{n,\rho}$ give tightness of the pair and identify each marginal. The turnaround indices are controlled in the same way as in Theorem \ref{thm:critical_scaling}. This gives tightness of the tuple $(\mathcal S_n^{sym,\rho},\tilde A^{n,\rho},A^{n,\rho})$ as well as the $\DtM$ and $\RSK^{\sh}$ identities in the limit.
	\end{proof}
	
	\begin{remark}\label{remark:hs_model_extensions}
		The same statement holds for exponential weights, provided that the corresponding half-space line ensembles converge to $(\mathcal A_i^{hs,\rho}(t)-t^2)_{i\in\N}$ uniformly on compact sets. Dimitrov and Yang note in \cite[Remark~1.7]{Dimitrov2026} that their line-ensemble argument should extend to exponential LPP. Furthermore, extending the result of \cite{dauvergne_halfspace} to half-space geometric LPP would show that $\mathcal{S}^{\rho} \, |_{\R_{\geq 0} \times \R_{\geq 0}}$ has the law of the time-marginal $(x,y)\mapsto\Lag^{\rho}(x,0;y,1)$, using the boundary-parameter convention of that paper.
	\end{remark}
	
	\appendix
	\section{The geometric half-space upper-tail bound}\label{app:geom_halfspace_tail}
	
	We prove the geometric case of Lemma~\ref{lemma:halfspace_geodesic_weight} by adapting the argument from \cite[Theorem~3.13]{dauvergne_halfspace}. We first bound the passage value for $((1,1);(N,N))$ from above and below. For the upper bound, a one-step extension and the Baik--Rains identity reduce the problem to full-space line-to-point LPP with random initial weights. For the lower bound, we construct a high-weight path as in the one-sided melon argument of Lemma~\ref{lemma:onesided_melon_lwrbound}. The path-crossing comparison of \cite[Corollary~3.12]{dauvergne_halfspace} shows that the full-space and half-space LPP values differ the most when both endpoints lie on the diagonal. Thus, the bound for off-diagonal endpoints follows from the diagonal endpoint case and a full-space upper-tail estimate.

	Fix $p\in(0,1)$ and use the geometric environments $M^{sym}$ and $M$ from Subsection~\ref{subsec:symmetric_geodesic_estimates}, coupled to agree on $U_+$, with independent $\Geom(\alpha p)$ diagonal weights in $M^{sym}$. Folding across the diagonal preserves weight, so rightmost $M^{sym}$-geodesics with endpoints in $\{x\geq y\}$ stay in this closed half-space. Set
	\begin{align*}
		g(u,v)&=\frac{p^2(u+v)+2p\sqrt{uv}}{1-p^2},
		&\mu&=\frac{2p}{1-p},&v&=\frac{p}{1-p}.
	\end{align*}
	
	\paragraph{Step 1. Upper bound for the diagonal endpoint pair $((1,1);(N,N))$.}
	Let $A(j)=G_1+\cdots+G_j$, where the $G_i$ are iid $\Geom(\alpha p)$ and independent of $M$. The geometric point-to-line identity from \cite[Corollary~7.6, equation~(7.59)]{BaikRains2001Algebraic} gives
	\begin{align}\label{eq:geom_halfspace_ptl_identity}
		\max_{0\leq i\leq N-1}L_{M^{sym}}((1,1);(N+1+i,N-i))
		&\deq\max_{1\leq j\leq N}\{A(j)+L_M((2,j);(N+1,N))\}.
	\end{align}
	Put $a_\alpha=\alpha p/(1-\alpha p)$. For $|\alpha-1|\leq BN^{-1/3}$ and $N$ sufficiently large, the formula for $g$ gives 
	\begin{align*}
		a_\alpha j+g(N,N-j+1)\leq\mu N+C_BN^{1/3}-c_0j^2/N , \qquad 1\leq j\leq N
	\end{align*}
	with $c_0>0$. Now set
	\begin{align*}
		\overline A(j)&=A(j)-a_\alpha j , \\
		\overline L(j)&=L_M((2,j);(N+1,N))-g(N,N-j+1).
	\end{align*}
	For $s_0\leq s\leq c_1N^{1/3}$, we have
	\begin{align}\label{eq:geom_halfspace_profile_bounds}
		\prob\left(\max_{1\leq j\leq N}
		\left\{\overline A(j)-\frac{c_0j^2}{2N}\right\}>sN^{1/3}\right)
		&\leq Ce^{-cs^{3/2}},\notag\\
		\prob\left(\max_{1\leq j\leq N}
		\left\{\overline L(j)-\frac{c_0j^2}{2N}\right\}>sN^{1/3}\right)
		&\leq Ce^{-cs^{3/2}}.
	\end{align}
	The first bound follows from Bernstein's maximal inequality on dyadic blocks. The second follows from \cite[Proposition~3.5 and Theorem~A.2]{basu_interlacing}, applied on intervals of length $N^{2/3}$ and summed against the quadratic penalty as in \cite[Corollary~3.6]{dauvergne_halfspace}. The proof of Proposition~3.5 applies unchanged to vertical endpoint intervals with local shape centering; endpoints near the axis are handled by monotonicity and a fixed-aspect-ratio rectangle.
	
	Combining this with the preceding shape bound and \eqref{eq:geom_halfspace_ptl_identity}, and increasing $s_0$ to absorb $C_B$, gives
	\begin{align}\label{eq:geom_halfspace_diagonal_upper}
		\prob\left(L_{M^{sym}}((1,1);(N,N))>\mu N+sN^{1/3}\right)
		&\leq Ce^{-cs^{3/2}},
	\end{align}
	uniformly for $|\alpha-1|\leq BN^{-1/3}$.
	
	\paragraph{Step 2. Lower bound for the diagonal endpoint pair $((1,1);(N,N))$.}
	In $L_M^{U_+}$, allow diagonal endpoints with their weights omitted. This is the half-space passage value with zero diagonal weights, since interior diagonal visits can be pushed right without decreasing the weight. We only need the following weaker lower-tail estimate:
	\begin{align}\label{eq:geom_halfspace_zero_lower}
		\prob\left(L_M^{U_+}((1,1);(N,N))<\mu N-sN^{1/3}\right)
		&\leq Ce^{-cs^{3/2}},
		\qquad s_0\leq s\leq c_1N^{1/3}.
	\end{align}
	We use the concatenation argument for $\gamma$ in the proof of Theorem~\ref{thm:discrete_melon_width}, with tubes narrowing towards the diagonal endpoints. Fix $a>0$ sufficiently small, put
	\begin{align*}
		r_j&=\lfloor 2^{-j-2}N\rfloor,&
		d_j&=\lfloor a\sqrt{s+j+1}\,r_j^{2/3}\rfloor,
	\end{align*}
	and let $J$ be the largest index with $r_J\geq asN^{1/3}$. Join the points $(r_j+d_j,r_j-d_j)$ and $(N+1-r_j+d_j,N+1-r_j-d_j)$, $0\leq j\leq J$, in increasing longitudinal order by geodesics in $M$. Start each new segment one right step after its joining vertex to avoid double counting. Attach the resulting path to $(1,1)$ and $(N,N)$ by upright paths below the diagonal, discarding the weights of these attachments.
	
	At scale $r_j$, the chord is at distance comparable to $a\sqrt{s+j+1}\,r_j^{2/3}$ from the diagonal, and its shape loss relative to the affine centering is at most $Ca^2(s+j+1)r_j^{1/3}+C$. All segment directions lie in a fixed compact set for $N$ sufficiently large in the stated range of $s$. Lemma~\ref{lemma:iid_geod_fluctuations} and \cite[Theorem~A.2]{basu_interlacing}, with a weight allowance $a(s+j+1)r_j^{1/3}$ per segment, therefore show that the concatenated path stays strictly below the diagonal and meets these weight bounds except with probability
	\begin{align*}
		C\sum_{j=0}^J\left(e^{-c(s+j+1)^{3/2}}+e^{-c(s+j+1)^3}\right)
		&\leq Ce^{-cs^{3/2}}.
	\end{align*}
	Since $r_J\leq 2asN^{1/3}+1$ and $\sum_{j=0}^J(s+j+1)r_j^{1/3}\leq CsN^{1/3}$, the discarded attachments, shape losses and weight allowances cost at most $C(a+a^2)sN^{1/3}+C(J+1)$. Choosing $a$ small and then increasing $s_0$ makes this at most $sN^{1/3}$, proving \eqref{eq:geom_halfspace_zero_lower}.
	
	\paragraph{Step 3. Off-diagonal endpoints.}
	For $N,M\geq1$ and $t\geq0$ with $t+N\geq M$, set
	\begin{align*}
		u_1&=(1,1),&v_1&=(M,M),&u_2&=(t+1,1),&v_2&=(t+N,M).
	\end{align*}
	The deterministic path-crossing comparison in \cite[Corollary~3.12 and the proof of Theorem~3.13]{dauvergne_halfspace} gives
	\begin{align*}
		L_{M^{sym}}(u_2;v_2)
		&\leq L_{M^{sym}}(u_1;v_1)+L_M^{U_+}(u_2;v_2)-L_M^{U_+}(u_1;v_1)\\
		&\leq L_{M^{sym}}(u_1;v_1)+L_M(u_2;v_2)-L_M^{U_+}(u_1;v_1).
	\end{align*}
	Thus \eqref{eq:geom_halfspace_diagonal_upper}, \eqref{eq:geom_halfspace_zero_lower}, and the geometric full-space upper tail in \cite[Theorem~A.2]{basu_interlacing} imply
	\begin{align}\label{eq:geom_halfspace_rect_upper}
		\prob\left(L_{M^{sym}}(u_2;v_2)>g(N,M)+sn^{1/3}\right)
		&\leq Ce^{-cs^{3/2}}
	\end{align}
	whenever $n/2\leq N,M\leq2n$, $\alpha=\alpha_n=1+\rho/(\sigma n^{1/3})$, and $s_0\leq s\leq c_1n^{1/3}$. The constants are uniform for $\rho$ in compact sets.
	
	\section{Comparing Endpoint Conventions for the Half-Space Airy Line Ensemble}\label{app:DY_boundary_comparison}
	
	\begin{lemma}\label{lemma:DY_boundary_comparison}
		Fix $p\in(0,1)$ and $\rho\in\R$. For the geometric line ensemble $A^{n,\rho}$ defined in Section~\ref{sec:geom_LPP},
		\begin{align*}
			A^{n,\rho}\Rightarrow\bigl(\mathcal A_i^{hs,\rho}(t)-t^2\bigr)_{i\in\N,\,t\geq0}
		\end{align*}
		in the topology of uniform convergence on compact sets in $[0,\infty)\times\N$, where $\mathcal A^{hs,\rho}$ denotes the half-space Airy line ensemble of \cite{Dimitrov2026} with parameter $\varpi=-\rho$.
	\end{lemma}
	
	\begin{proof}
		Let $M$ and $M^{sym}$ be the coupled geometric environments of Subsection~\ref{subsec:symmetric_geodesic_estimates}, and take $M_n^{sym,\rho}$ to be the restriction of $M^{sym}$ to $[[1,n]]^2$. For integers $n\geq1$ and $d\geq0$, let $\lambda^{n,d}$ be the RSK shape of $M^{sym}$ restricted to $[[1,n+d]]\times[[1,n]]$. Then, for $1\leq k\leq n$,
		\begin{align*}
			\sum_{i=1}^k\lambda_i^{n,d}
			&=L_{M^{sym}}\bigl(o^{k\rightarrow};(n+d,n)^{k\leftarrow}\bigr).
		\end{align*}
		By \cite[Definition~5.20 and the proof of Theorem~1.4 in Section~5.4]{Dimitrov2026} we have
		\begin{align}\label{eq:DY_growing_profile_convergence}
			\widehat A_i^{n}(t)
			&=\frac{\lambda_i^{n,d}-2vn-vd}{\sigma n^{1/3}},
			\qquad d=\lfloor\kappa n^{2/3}t\rfloor,\quad t\geq0,\nonumber\\
			\widehat A^{n}&\Rightarrow\bigl(\mathcal A_i^{hs,\rho}(t)-t^2\bigr)_{i\in\N,\,t\geq0}.
		\end{align}
		The ensembles $\widehat A^n$ and $A^{n,\rho}$ use different right endpoints. For the same displacement $d$, the former uses $(n+d,n)$ on the horizontal line $y=n$, while the latter uses $(n,n-d)$ on the vertical line $x=n$. These endpoints differ by a shift of $(d,d)$ along the diagonal, with $d=O(n^{2/3})$ uniformly for $t$ in compact intervals. To show that this shift does not affect the limit after centering and scaling, we adapt the short-connector argument from the proof of Lemma~\ref{lemma:ESheet_diag_boundary}.

		Fix $k\in\N$ and $T>0$, put $r_n=\lfloor n^a\rfloor$ with $2/3<a<1$, and set $n^\pm=n\pm r_n$. The convergence in \eqref{eq:DY_growing_profile_convergence} also holds with $n$ replaced by $n^\pm$ and the boundary parameter kept at $\alpha_n$, since $\sigma(n^\pm)^{1/3}(\alpha_n-1)=\rho(n^\pm/n)^{1/3}\to\rho$. For $t\in[0,T]$, put $d=\lfloor\delta_n^{-1}t\rfloor$ and
		\begin{align*}
			q_n&=(n,n-d),\qquad q_n^\pm=(n^\pm+d,n^\pm),\\
			F_{n,k}(q)&=L_{M^{sym}}(o^{k\rightarrow};q^{k\downarrow})
			=L_{M^{sym}}(o^{k\rightarrow};q^{k\leftarrow}).
		\end{align*}
		With $e_1=(1,0)$ and $e_2=(0,1)$, define the short connectors
		\begin{align*}
			C_{n,k}^-(t)&=L_{M^{sym}}((q_n^-+e_2)^{k\leftarrow};q_n^{k\downarrow}),\\
			C_{n,k}^+(t)&=L_{M^{sym}}((q_n+e_1)^{k\downarrow};(q_n^+)^{k\leftarrow}).
		\end{align*}
		Concatenating across $y=n^-$ for the lower bound and $x=n$ for the upper bound gives
		\begin{align*}
			F_{n,k}(q_n^-)+C_{n,k}^-(t)
			&\leq F_{n,k}(q_n)
			\leq F_{n,k}(q_n^+)-C_{n,k}^+(t).
		\end{align*}
		The connector argument of Lemma~\ref{lemma:ESheet_diag_boundary} applies with the one-sided melon construction of Lemma~\ref{lemma:onesided_melon_lwrbound} for the lower bound. For the upper bound, fold as in Lemma~\ref{lemma:symmetric_folding} and apply the full-space and symmetric geodesic estimates of Lemmas~\ref{lemma:iid_melon_weights} and~\ref{lemma:halfspace_geodesic_weight} (see Appendix~\ref{app:geom_halfspace_tail}). As in the proof of Lemma~\ref{lemma:sym_airpt_lwrbnd}, use decreasing increments with $j=\lceil(\log n)^2\rceil\ll r_n$ to bound the error by $O_k(j^{2/3}r_n^{1/3})=o(n^{1/3})$, with failure probability at most $Ce^{-cj}$ for each $d$. A union bound over the $O_T(n^{2/3})$ possible values of $d$ yields
		\begin{align*}
			\max_{\pm}\sup_{0\leq t\leq T}
			\frac{|C_{n,k}^\pm(t)-2vk(r_n\pm d)|}{\sigma n^{1/3}}
			&\xrightarrow{\prob}0.
		\end{align*}
		After subtracting $2vkn-vkd$ and dividing by $\sigma n^{1/3}$, symmetry and the corner endpoint identities identify the middle term with $\sum_{i=1}^k A_i^{n,\rho}(t)$ up to an $O_k(n^{-1/3})$ rounding error. Up to the vanishing connector errors, the outer terms are the first $k$ line sums of the growing profiles based at $n^\pm$, centered by $2vkn^\pm+vkd$. Since $n^\pm/n\to1$, their spatial and vertical rescalings tend to $1$. Thus \eqref{eq:DY_growing_profile_convergence} gives convergence of both to $\sum_{i=1}^k\mathcal A_i^{hs,\rho}(t)-kt^2$. The ordered-bounds argument in Lemma~\ref{lemma:ESheet_diag_boundary} makes their difference vanish uniformly in probability. Taking successive differences of the line sums proves the asserted joint convergence of the lines.
	\end{proof}
	
	\printbibliography

\end{document}